\documentclass[11pt,reqno]{amsart}

\usepackage[T1]{fontenc}
\usepackage[utf8]{inputenc}
\usepackage{mathpazo}
\usepackage[scaled=.95]{helvet}
\usepackage{microtype}
\usepackage[margin=1.10in]{geometry}
\usepackage{amsmath,amssymb,mathtools,mathrsfs}
\usepackage{xcolor}
\usepackage{enumitem}
\usepackage{hyperref}
\usepackage[nameinlink,noabbrev]{cleveref}
\usepackage{tikz}
\usetikzlibrary{decorations.pathreplacing,arrows.meta}
\usepackage{float}
\usepackage[
backend=biber,
style=alphabetic,
sorting=nty
]{biblatex}
\newtheorem{theorem}{Theorem}
\newtheorem{proposition}{Proposition}
\newtheorem{lemma}{Lemma}
\newtheorem{corollary}{Corollary}
\theoremstyle{definition}
\newtheorem{definition}{Definition}
\newtheorem{example}{Example}
\theoremstyle{remark}
\newtheorem{remark}{Remark}

\newcommand{\R}{\mathbb{R}}
\newcommand{\N}{\mathbb{N}}

\title[The obstacle problem on the infinite regular tree]{The obstacle problem on the infinite regular tree}
\author{Mariana Smit Vega Garcia}

\address{Department of Mathematics, Western Washington University, Bellingham, WA 98225}
\email{\textcolor{blue}{\href{mailto:smitvem@wwu.edu}{smitvem@wwu.edu}}}

\begin{document}
\begin{abstract}
We study the obstacle problem for the Dirichlet energy on the infinite $d$-regular tree, for $d\ge3$. We show that the problem is well-posed and that the minimizer is the Green potential of its nonnegative Laplacian. Our main results are an Almgren-type almost monotonicity formula and the study of a family of Weiss-type energies $W_\theta$, inspired by the one of Atwood-Smit Vega Garcia-Wang. For every $d\ge3$, we determine the optimal parameter range $0<\theta\le\theta_d$ for which $W_\theta$ is nondecreasing for every minimizer. In particular, $W_{(d-2)/2}$ is nondecreasing for every minimizer if and only if $3\le d\le5$. We also establish quantitative lower bounds for the Weiss differences at scales $k\ge2$, characterize their vanishing, and identify the asymptotic growth of each Weiss energy
in terms of the squared $L^2$ norm of a blow-down profile,
allowing infinite growth rates. Additionally, we show that every nonempty vertex set occurs as the coincidence set for a choice of obstacle, and establish discrete counterparts of classical regularity properties of minimizers. In our setting, the Lipschitz bound for the minimizer is controlled by the height of the obstacle, rather than its Lipschitz constant. 
\end{abstract}
\maketitle

\section{Introduction}

We work with the infinite $d$-regular tree $T_d=(V,E)$ where $d\ge 3$, the unique infinite tree in which every vertex has exactly $d$ neighbors. Given $x,y\in V$, we denote by $d(x,y)$ the graph distance between $x$ and $y$, that is, the number of edges in the shortest path joining them. We fix a root $x_0$ and denote $V_k=\{x\in V \ : \ d(x_0,x)=k\}$. Given $x\neq x_0$, we call the unique neighbor of $x$ that is closer to $x_0$ the \emph{parent} of $x$, denoted $p(x)$, and the remaining $d-1$ neighbors of $x$ its \emph{children}. Consequently,
\[
|V_0|=1, \qquad \text{ and } \qquad |V_k|=d(d-1)^{k-1}\quad\text{for } k\ge 1.
\]
Given $u:V\rightarrow\R$, we define its (graph) Laplacian as
\[
\Delta u(x)=\sum_{(x,y)\in E}(u(x)-u(y)).
\]
We say that $u$ is harmonic if $\Delta u\equiv 0$, and superharmonic if $\Delta u\ge 0$, that is, if $u(x)\ge\frac{1}{d}\sum_{(x,y)\in E}u(y)$ for every $x\in V$. Notice that with this sign convention, $\Delta$ is a nonnegative operator. The Dirichlet energy of $u$ is
\begin{equation}\label{energy}
E(u)=\frac{1}{2}\sum_{(x,y)\in E}(u(x)-u(y))^2=\frac{1}{2}\sum_{k=0}^{\infty}\sum_{\substack{x\in V_k,\ y\in V_{k+1}\\(x,y)\in E}}(u(x)-u(y))^2,
\end{equation}
where the sum on the left-hand side of \eqref{energy} is over unordered edges, each counted once. We let
\[
H=\left\{u:V\rightarrow\R \ : \ E(u)<\infty \ \text{ and }\ \lim_{d(x_0,x)\rightarrow\infty}u(x)=0\right\}.
\]
Given a function $\phi\in H$ (the so-called \emph{obstacle}), the \emph{obstacle problem} on $T_d$ consists of minimizing $E$ over
\[
\mathcal{K}=\{v\in H \ : \ v\ge\phi\}.
\]
Notice that $\mathcal{K}\neq\emptyset$, as $\phi\in\mathcal{K}$. If $u$ is the minimizer, we define its \emph{coincidence set} as
\[
\Lambda=\{x\in V \ : \ u(x)=\phi(x)\}
\]
and the \emph{free boundary} as
\[
\Gamma=\{x\in\Lambda \ : \ x \text{ has a neighbor in } V\setminus\Lambda\}.
\]
Thus $\Gamma$ plays the role of $\partial\{u>\phi\}$ in the continuous setting.
As will be explained in Remark \ref{R:positivepart}, we can assume, without loss of generality, that $\phi\ge 0$.

In $\R^n$, the obstacle problem is perhaps the most celebrated free boundary problem. Its study, and that of its variations, relies heavily on monotonicity formulas of Almgren and Weiss type, see for example \cite{Caf98}, \cite{PSU12}, \cite{Wei98}, \cite{Wei99}, \cite{GP09}. Obstacle problems also arise in the study of scaling limits of aggregation models on $\mathbb{Z}^n$, see \cite{LP10}. Obstacle problems on trees have been studied for operators defined through mean value formulas, where solutions are prescribed at the ends of the tree through continuous functions on $[0,1]$. In \cite{DFR20}, Del Pezzo, Frevenza and Rossi showed that convex envelopes on  infinite regular trees solve an obstacle problem. In \cite{GMR26}, Gonz\'alvez, Miranda and Rossi studied the two membranes problem, a system of two obstacle problems, and proved the existence of solutions and the finiteness of the coincidence set when the boundary data are strictly separated. We also refer the interested reader to \cite{AFS25} for variational obstacle problems on graphs and to \cite{GS04} for the study of reduced functions and boundary behavior of potentials on trees.

Discrete harmonic functions and monotonicity formulas on graphs have recently received renewed attention. In \cite{SS23}, the author and Steinerberger proved a version of the Almgren monotonicity formula (see \cite{Alm79}, \cite{Alm00}) for discrete harmonic functions. In \cite{ASW26}, this program was extended to $T_d$ by the author and collaborators, where the monotonicity of a weighted Dirichlet energy, a Weiss-type monotonicity formula, and a generalization of the formula of \cite{SS23} were obtained for harmonic functions. The interested reader is pointed to \cite{Soa94}, \cite{Woe00}, \cite{Gri18}, \cite{KLW21} and references therein for potential theory on graphs.

 Here, we consider the Dirichlet energy on $T_d$ with decay at infinity, and our focus is on monotonicity formulas, which, to our knowledge, have not been studied for obstacle problems on trees.

Our first result proves the well-posedness of the obstacle problem, and characterizes its solution.

\begin{theorem}\label{T:posedness}
Let $d\ge 3$ and $\phi\in H$ with $\phi\ge 0$. There exists a unique minimizer $u$ of $E$ over $\mathcal{K}$. Moreover, $u\in\mathcal{K}$ is the minimizer if and only if
\begin{equation}\label{EL}
\Delta u=0 \ \text{ on } V\setminus\Lambda \qquad\text{and}\qquad \Delta u\ge 0 \ \text{ on } \Lambda.
\end{equation}
\end{theorem}

When $d=2$, a minimizer might not exist: if we think of $T_2$ as $\mathbb{Z}$, let $\phi=\mathbf{1}_{\{0\}}$, and $x_0=0$. Given $v_n(x)=\max\left(1-\frac{|x|}{n},0\right)\in\mathcal{K}$, we have $E(v_n)=\frac{1}{n}$. Since $E(v)>0$ for every $v\in\mathcal{K}$, no minimizer exists. 

Our second result is a Riesz-type representation theorem, showing that the minimizer is the Green potential of its Laplacian, which is a nonnegative measure supported in $\Lambda$.

\begin{theorem}\label{T:riesz}
Let $u$ be the minimizer from Theorem \ref{T:posedness}, and set $\mu=\Delta u$. Then $\mu\ge 0$, $\mu=0$ on $V\setminus\Lambda$, and for every $x\in V$,
\[
u(x)=\sum_{y\in\Lambda}G(x,y)\,\mu(y), \qquad\text{where}\qquad G(x,y)=\frac{d-1}{d(d-2)}\,\frac{1}{(d-1)^{d(x,y)}}.
\]

In particular, either $\phi\equiv 0$ and $u\equiv 0$, or $u>0$ everywhere.
\end{theorem}

Theorems \ref{T:posedness} and \ref{T:riesz} are discrete counterparts of classical results. The Green function of $T_d$ is classical (see \cite{Car73}, \cite{Woe00}, \cite{Woe09}), as is the study of the Hilbert space of finite energy functions on a transient network (see \cite{Soa94}, \cite{KLW21}). The existence and uniqueness of the minimizer is standard, following from the projection theorem in Hilbert spaces, as in the theory of variational inequalities (see \cite{KS80}). The representation of $u$ as the Green potential of $\Delta u$ is a special case of the Riesz decomposition of nonnegative superharmonic functions for transient Markov chains, in which the harmonic part vanishes because $u$ decays at infinity (see \cite{Woe09}). We also prove a characterization of the minimizer as the least superharmonic majorant of the obstacle (Proposition \ref{P:majorant}), which is the discrete version of a classical fact from optimal stopping (see \cite{Sne52}, \cite{Dyn63}, \cite{Shi78}). We include in \S\ref{S:riesz} and Appendix \ref{A:standard} short proofs of the precise forms of these statements that we need, adapted to the energy space $H$, to keep the paper self-contained. Our new results start with Theorem \ref{T:almgren}.

We now describe our first main result, an Almgren-type identity. As in classical free boundary problems, it is useful to be able to center our formulas at any vertex. Thus, given $z\in V$ we let $V_k^z=\{x\in V \ : \ d(z,x)=k\}$, and we refer to parents and children with respect to $z$. With the notation of \cite{SS23} and \cite{ASW26}, given $u:V\rightarrow\R$ we set
\begin{align*}
N_z(k)&=\sum_{x\in V_{k+1}^z}u(x)^2-\sum_{x\in V^z_k}d_{\mathrm{out}}(x)\,u(x)^2,\\
D_z(k)&=\sum_{x\in V_k^z}\ \sum_{y \text{ child of } x}(u(x)-u(y))^2,\\
C_z(k)&=2\sum_{x\in V_k^z}u(x)\,\Delta u(x),
\end{align*}
where $d_{\mathrm{out}}(z)=d$ and $d_{\mathrm{out}}(x)=d-1$ for $x\neq z$. Notice that each $x\in V^z_{k+1}$ has exactly one neighbor in $V^z_k$, so $N_z(k)$ is exactly the frequency of \cite{SS23} centered at $z$. Moreover, $D_z(k)$ is twice the Dirichlet energy of the edges between $V^z_k$ and $V^z_{k+1}$, and $C_z(k)$ vanishes whenever $u$ is harmonic on $V^z_k$.

\begin{theorem}\label{T:almgren}
Let $u:V\rightarrow\R$ be a function and $z\in V$. Then $N_z(0)=D_z(0)-C_z(0)$ and, for every $k\ge 1$,
\begin{equation}\label{identity}
N_z(k)-N_z(k-1)=D_z(k)+D_z(k-1)-C_z(k).
\end{equation}
\end{theorem}

When $u$ is harmonic, $C_z\equiv 0$ and \eqref{identity} recovers the identities (14) and (17) in \cite{ASW26}, which in turn imply the monotonicity of $N_z$ proved in \cite{SS23}. For the minimizer of the obstacle problem, $C_z(k)\ge 0$, and \eqref{identity} becomes an almost monotonicity formula. In the continuous setting, monotonicity formulas for obstacle-type problems with variable coefficients or lower order terms often hold only up to error terms (see, for example, \cite{GPS16}, \cite{GPPS17}). A nice feature of our setting is that the errors can be computed: we show that
\[
\sum_{k=0}^\infty C_z(k)=4E(u)=2\sum_{k=0}^{\infty}D_z(k).
\]
As a consequence (see Corollary \ref{C:almgren}), $N_z$ has bounded variation, $N_z(k)\rightarrow 0$ as $k\rightarrow\infty$, and $N_z(k)$ can be written explicitly in terms of the tails of $(C_z(j))_j$ and $(D_z(j))_j$. Combining this with a Hardy inequality (Proposition \ref{P:hardy}), we express the $\ell^2$-mass of $u$ on spheres in terms of the frequencies (see Corollary \ref{C:spheres}).

Our next main result shows that there is no restriction on the shape of coincidence sets.

\begin{theorem}\label{T:contact}
Let $d\ge 3$ and $\emptyset\neq\Lambda_0\subset V$. Then there exists an obstacle $\phi\in H$, $\phi\ge 0$, whose minimizer has coincidence set $\Lambda=\Lambda_0$ and satisfies $\{\Delta u>0\}=\Lambda_0$. If $\Lambda_0$ is finite, the obstacle can be chosen to be finitely supported.
\end{theorem}

In particular, coincidence sets may be disconnected, infinite, or consist of isolated vertices. In Example \ref{Ex:ray}, we construct a minimizer whose coincidence set is an infinite geodesic ray. Consequently, the quantitative information provided by our monotonicity results concerns the weighted quantity $\phi\,\Delta u$ on $\Lambda$, rather than the geometry of $\Lambda$ itself (see Corollary \ref{C:counting}).

We next turn to the regularity of the minimizer. Given $x\in V$ and $k\ge 0$, we write $B_k(x)=\{y\in V \ : \ d(x,y)\le k\}$ and $B_k=B_k(x_0)$ (notice these are closed balls). For convenience, set $\rho=\frac{1}{d-1}$ and
\begin{equation}\label{eq:radial-growth}
 b_k=\sum_{j=0}^{k-1}\frac{|B_j|}{|V_{j+1}|}
 =\frac{1}{d-2}\left(k-\frac{2(d-1)}{d(d-2)}(1-\rho^k)\right),\qquad k\ge0.
\end{equation}
In particular, $k/d\le b_k\le k/(d-2)$. The following result proves discrete analogues of regularity properties of the classical obstacle problem (see \cite{Caf98}, \cite{PSU12}).

\begin{theorem}\label{T:regularity}
Let $u$ be the minimizer from Theorem \ref{T:posedness}. Assume that $\phi\not\equiv 0$, and let $w=u-\phi\ge 0$.
\begin{enumerate}
\item[(i)] We have $0\le\Delta u\le(\Delta\phi)^+\,\mathbf{1}_\Lambda$ on $V$. In particular, $\Lambda\subseteq\{\Delta\phi\ge 0\}$, and $\Delta u(x)=\Delta\phi(x)$ if $\{x\}\cup V_1^x\subseteq \Lambda$. 
\item[(ii)] We have $\max_V u=\max_V\phi$, and the maximum of $u$ is attained on $\Lambda$. 
\item[(iii)] The following Harnack-type inequality holds: $u(y)\ge\rho^{d(x,y)}u(x)$ for every $x,y\in V$.
\item[(iv)] If $x\in\Lambda$, $k\ge 1$ and $M=\max_{B_{k-1}(x)}(\Delta\phi)^+$, then
\[
\frac{1}{|V^x_k|}\sum_{y\in V^x_k}w(y)\le M b_k\le\frac{kM}{d-2}.
\] 
\item[(v)] (Nondegeneracy) If $x\notin\Lambda$, $k\ge 1$, $c>0$, and $\Delta\phi\ge c$ on $B_{k-1}(x)\setminus\Lambda$, then
\[
\max_{B_k(x)}w\ge w(x)+c b_k\ge w(x)+\frac{kc}{d}.
\]
\item[(vi)] (Stability) If $u'$ is the minimizer corresponding to obstacle $\phi'\in H$ with $\phi'\ge 0$, then $\sup_V|u-u'|\le\sup_V|\phi-\phi'|$, and $\phi\le\phi'$ implies $u\le u'$.
\end{enumerate}
\end{theorem}

Part (i) is the discrete counterpart of the optimal $C^{1,1}$ regularity of the minimizer. Parts (iv) and (v) are the counterparts of the quadratic growth and of the nondegeneracy of the minimizer at the free boundary. On our tree, the natural rate is linear in the distance, and the constant in the lemma on which (iv) is based is sharp (see Lemma \ref{L:growth} and Remark \ref{R:growthsharp}). The constant in (iii) is also sharp, as seen in the one-point obstacle of Example \ref{Ex:point}.

Our next main result, Theorem \ref{T:lipschitz} below, addresses Lipschitz bounds of minimizers.
In the classical obstacle problem on $\R^n$, a Lipschitz
obstacle gives rise to a Lipschitz minimizer with the same
Lipschitz bound.
We show that the analogous statement fails on $T_d$.
Given $f:V\rightarrow\R$, let $\operatorname{Lip}(f)=\sup_{(x,y)\in E}|f(x)-f(y)|$.

\begin{theorem}\label{T:lipschitz} Let $u$ be the minimizer from Theorem \ref{T:posedness}.
\begin{enumerate}
\item[(i)]  We have $\operatorname{Lip}(u)\le\frac{d-2}{d-1}\max_V\phi$, and this constant is optimal.
\item[(ii)] For every $m\ge 1$, there exists a finitely supported obstacle $\phi_m\ge 0$ with $\operatorname{Lip}(\phi_m)=1$ and $\max_V\phi_m=m+1$, whose minimizer $u_m$ satisfies
\[
\frac{(d-2)(m+1)}{d}<\operatorname{Lip}(u_m)\le\frac{(d-2)(m+1)}{d-1}.
\]
In particular, there is no estimate of the form $\operatorname{Lip}(u)\le C\operatorname{Lip}(\phi)$.
\end{enumerate}
\end{theorem}

We also show that the coincidence set does not have to be ``thick'':
it may intersect $B_R$ in a single vertex even when
$\Delta\phi\ge c>0$ on $B_{R-1}$. Moreover, we determine
the infimum of the obstacle heights for which this is
possible (Proposition \ref{P:thin}).

Our last main result, Theorem \ref{T:weiss}, concerns Weiss-type formulas. Given $\theta>0$ and $u:V\rightarrow\R$, let
\[
W_\theta(k)=\sum_{j=0}^{k-1}(d-1)^jD(j)-\theta\,\frac{H(k)}{(d-1)^{k-1}},\qquad k\ge 1,
\]
where $D(j)=D_{x_0}(j)$ and $H(k)=\sum_{x\in V_k}u(x)^2$. In \cite[Theorem 2]{ASW26}, the authors show that $W_{(d-2)/2}$ is nondecreasing for every harmonic function on $T_d$. For the obstacle problem, we prove that the optimal parameter for $W_\theta$ to be nondecreasing for every minimizer is given by
\begin{equation}\label{thetad}
\theta_d=\frac{(d-1)^2(d-2)\big((d-1)\sqrt{(d-1)^3+1}+1\big)}{(d-1)^5+(d-1)^2-1}.
\end{equation}
Notice that $\theta_d\sim\sqrt{d}$ as $d\to\infty$.

\begin{theorem}\label{T:weiss}
Let $u$ be the minimizer from Theorem \ref{T:posedness}, let $\theta>0$, and define $\theta_*=(d-2)/2$ and $\Theta_d=(d-1)^2/(2d-1)$.
\begin{enumerate}
\item[(i)] Given $d\ge3$, $W_\theta(2)\ge W_\theta(1)$ holds for every minimizer if and only if $0<\theta\le\theta_d$. Given $\theta>\theta_d$, there exists a finitely supported obstacle whose minimizer violates this inequality.
\item[(ii)] Given $d\ge3$ and $0<\theta\le\Theta_d$, we have, for every minimizer and every $k\ge2$,
\[
W_\theta(k+1)\ge W_\theta(k).
\]
In particular, this holds for $\theta=\theta_*$.
\item[(iii)] Given $d\ge3$, $W_\theta$ is nondecreasing for $k\ge1$ for every minimizer if and only if $0<\theta\le\theta_d$.
\item[(iv)] The function $W_{\theta_*}$ is nondecreasing for $k\ge 1$ for every minimizer if and only if $3\le d\le5$. If $d\ge6$, the minimizer corresponding to a finitely supported obstacle gives $W_{\theta_*}(2)<W_{\theta_*}(1)$.
\end{enumerate}
\end{theorem}

To prove part (i), we first use the Green representation to
reduce the problem to nonnegative sources supported on $B_2$
(Lemma \ref{L:balayage}). We then reduce the study of the
sign of $W_{\theta}(2)-W_{\theta}(1)$ to that of a quadratic form and
show that the optimal parameter is attained by considering
sources supported on a single branch (Lemma
\ref{L:weissfirststep}).

For the remaining parts, we express the flux across an interior edge in terms of the fluxes across its descendant edges and the Laplacian mass between them. This gives a quantitative lower bound for each increment at $k\ge2$ (Proposition \ref{P:universalweiss}), from which we obtain a rigidity result and a harmonic approximation (Proposition \ref{P:universalweiss} and Corollary \ref{C:weiss-rigidity}). The outward flux identity also gives sharp asymptotic Weiss-growth bounds.

We also identify a blow-down profile for every minimizer that determines the asymptotic slope and the limit of the individual increments of each Weiss functional, possibly infinite, as well as the limiting normalized frequency when the profile has finite nonzero $L^2$ norm (\S\ref{S:quantitative}).

\subsection*{Organization of the paper}
We collect preliminary results in \S\ref{S:prelim}, with proofs in Appendix \ref{A:standard}, where we also prove Theorem \ref{T:posedness}. The Riesz representation and the least superharmonic majorant characterization are established in \S\ref{S:riesz}. Sections \ref{S:almgren}, \ref{S:contact} and \ref{S:regularity} concern the Almgren identity, coincidence sets and regularity, respectively. We prove the Weiss-type results in \S\ref{S:weiss}, and study quantitative estimates and asymptotic behavior in \S\ref{S:quantitative}. We conclude with examples in \S\ref{S:examples}.

\section{Preliminaries}\label{S:prelim}

The results of this section are standard in the potential theory of transient networks (see \cite{Soa94}, \cite{KLW21}). The Green function of $T_d$ goes back at least to \cite{Car73} (see also \cite{Woe00}, \cite{Woe09}). To keep the paper self-contained, we include proofs done in our specific setting in Appendix \ref{A:standard}, together with the proof of Theorem \ref{T:posedness}, which follows the classical approach to variational inequalities in Hilbert spaces (see \cite{KS80}, \cite[Section 5.1]{Bre11}).

Given $y\in V_\ell$ and $0\le j\le\ell$, let $a_j(y)$ denote the unique vertex in $V_j$ on the geodesic joining $x_0$ to $y$. In particular, $a_0(y)=x_0$, $a_\ell(y)=y$, and $a_{\ell-1}(y)=p(y)$ if $\ell\ge1$.

Given $M\ge 0$, recall that $B_M=B_M(x_0)=\bigcup_{k=0}^M V_k$, and denote by $E_M$ the set of edges with both endpoints in $B_M$. Given $u,g:V\rightarrow\R$, we write
\[
\langle u,g\rangle=\sum_{(x,y)\in E}(u(x)-u(y))(g(x)-g(y)), \qquad \|u\|^2=\langle u,u\rangle=2E(u),
\]
whenever the series converges absolutely. By Cauchy-Schwarz, this is the case whenever $\|u\|,\|g\|<\infty$, and then $|\langle u,g\rangle|\le\|u\|\,\|g\|$.

\begin{lemma}\label{L:sbp}
Let $u,g:V\rightarrow\R$ and $M\ge 0$. Then
\[
\sum_{(x,y)\in E_M}(u(x)-u(y))(g(x)-g(y))=\sum_{x\in B_M}u(x)\Delta g(x)-\sum_{x\in V_M}u(x)\sum_{y \text{ child of } x}(g(x)-g(y)).
\]
\end{lemma}

Write $\mu=\Delta u$ and, for any $z\in V$, let $M_z(k)=\sum_{x\in B_k(z)}\mu(x)$. Summing $\Delta u$ over $B_k(z)$, we obtain
\begin{equation}\label{eq:outward-flux}
 M_z(k)=\sum_{y\in V_{k+1}^z}(u(p(y))-u(y)),\qquad k\ge0.
\end{equation}
This holds for any $u:V\to\R$ with $\mu=\Delta u$, and will be used in the regularity and Weiss estimates.

\begin{lemma}\label{L:green}
Given $d\ge 3$ and $x,y\in V$, let $c_d=\frac{d-1}{d(d-2)}$ and
\[
G(x,y)=\frac{c_d}{(d-1)^{d(x,y)}}.
\]
Given $y\in V$, the function $G_y=G(\cdot,y)$ is positive, satisfies $\lim_{d(x_0,x)\rightarrow\infty}G_y(x)=0$, and
\[
\Delta G_y=\mathbf{1}_{\{y\}}, \qquad \|G_y\|^2=c_d.
\]
\end{lemma}

We denote by $C_0(V)$ the set of finitely supported functions on $V$. Notice that $C_0(V)\subset H$.

\begin{lemma}\label{L:point}
Let $d\ge 3$ and let $u:V\rightarrow\R$ be such that $\|u\|<\infty$ and $\lim_{d(x_0,x)\rightarrow\infty}u(x)=0$. Then, for every $y\in V$,
\begin{equation}\label{reproducing}
\langle u,G_y\rangle=u(y),
\end{equation}
and consequently
\begin{equation}\label{pointbound}
|u(y)|\le\sqrt{c_d}\,\|u\|.
\end{equation}
\end{lemma}

\begin{remark}
Equality holds in \eqref{pointbound} for $u=G_y$, so the constant is sharp. 
\end{remark}

\begin{proposition}\label{P:hilbert}
Let $d\ge 3$. Then $(H,\langle\cdot,\cdot\rangle)$ is a Hilbert space, and convergence in $H$ implies uniform convergence on $V$.
\end{proposition}

The next lemma provides finitely supported approximations that preserve signs. Given $N\in\N$, let
\[
\tau_N(t)=\operatorname{sign}(t)\left(|t|-\tfrac{1}{N}\right)_+, \qquad t\in\R.
\]

\begin{lemma}\label{L:density}
Let $d\ge 3$, $f\in H$ and $f_N=\tau_N\circ f$. Then $f_N\in C_0(V)$, $f_N(x)f(x)\ge 0$, $|f_N(x)|\le|f(x)|$ for every $x\in V$, and $\|f-f_N\|\rightarrow 0$ as $N\rightarrow\infty$. If $f\ge 0$, then $f_N(x)$ increases to $f(x)$ for every $x\in V$. In particular, $C_0(V)$ is dense in $H$.
\end{lemma}

We close this section with a Hardy inequality. Let $\lambda_d=d-2\sqrt{d-1}=\left(\sqrt{d-1}-1\right)^2>0.$

\begin{proposition}\label{P:hardy}
Let $d\ge 3$. For every $u\in H$,
\[
\lambda_d\sum_{x\in V}u(x)^2\le 2E(u).
\]
\end{proposition}

The constant $\lambda_d$ is optimal (see Appendix \ref{A:standard}). Notice that $\lambda_d=d(1-\varrho_d)$, where $\varrho_d=\frac{2\sqrt{d-1}}{d}$ is the spectral radius of the simple random walk on $T_d$ computed in \cite{Kes59}, so $\lambda_d$ is the bottom of the $\ell^2$-spectrum of $\Delta$.

\begin{remark}\label{R:ell2}
Since $T_d$ has degree $d$, every $f\in\ell^2(V)$ vanishes at infinity and satisfies
\[
 \|f\|^2=\sum_{(x,y)\in E}(f(x)-f(y))^2
 \le 2d\sum_{x\in V}f(x)^2.
\]
Together with Proposition \ref{P:hardy}, this shows that $H=\ell^2(V)$ as sets, with equivalent norms:
\[
 \lambda_d\|f\|_{\ell^2(V)}^2\le\|f\|^2\le2d\|f\|_{\ell^2(V)}^2,
 \qquad f\in H.
\]
\end{remark}

\begin{remark}\label{R:positivepart}
The existence and uniqueness part of the proof of Theorem \ref{T:posedness} (in Appendix \ref{A:standard}) does not use the assumption $\phi\ge 0$. Moreover, for a general obstacle $\phi\in H$, the first paragraph of the proof of Theorem \ref{T:riesz} below (which does not use $\phi\ge 0$) shows that the minimizer is the Green potential of a nonnegative measure, and in particular it is nonnegative. Hence the minimizer for $\phi$ also belongs to $\{v\in H \ : \ v\ge\max(\phi,0)\}$, and it is the minimizer for the obstacle $\max(\phi,0)\in H$. For this reason, there is no loss of generality
in assuming $\phi\ge0$ when studying the minimizer. We notice, however, that replacing $\phi$ by $\phi^+$ may change the coincidence set.
\end{remark}

\section{The Riesz representation of the minimizer}\label{S:riesz}

We give a direct proof of Theorem \ref{T:riesz}, using Lemma \ref{L:green} and the minimum principle. In general, Theorem \ref{T:riesz} is a special case of the Riesz decomposition of nonnegative superharmonic functions for transient Markov chains (see \cite{Woe09}).

We use the following minimum principle: if $g:V\to\R$ satisfies $\liminf_{d(x_0,x)\to\infty}g(x)\ge0$ and $\Delta g\ge0$ on $\{g<0\}$, then $g\ge0$. Indeed, assume by contradiction that $g$ takes a negative value. Since $\liminf_{d(x_0,x)\to\infty}g(x)\ge0$, the infimum of $g$ is attained at some $w\in V$, with $g(w)=\min_{x\in V}g(x)<0$.  Since $\Delta g\ge 0$ on $\{g<0\}$, we conclude that $g(x)=g(w)<0$ for all $(x,w)\in E$. By connectedness, $g\equiv g(w)<0$, which is a contradiction.

\begin{proof}[Proof of Theorem \ref{T:riesz}]
By \eqref{EL}, $\mu=\Delta u\ge0$ and $\mu=0$ on $V\setminus\Lambda$. Given a finite $F\subset\Lambda$, let $G\mu_F=\sum_{y\in F}\mu(y)G_y$. By Lemma \ref{L:green}, $u-G\mu_F\in H$ and $\Delta(u-G\mu_F)=\mu\mathbf{1}_{V\setminus F}\ge0$. The minimum principle gives $0\le G\mu_F\le u$. Letting $F$ increase to $\Lambda$, we obtain $G\mu\le u$. By local finiteness, $\Delta(G\mu)=\mu$, hence $h=u-G\mu$ is harmonic. Moreover, we have $0\le h\le u$, hence $\lim\limits_{d(x_0,x)\rightarrow\infty}h(x)=0$. Applying the minimum principle to $-h$ leads to the conclusion that $h=0$. Now, if $\mu\not\equiv0$, then $u>0$, since $G>0$. If $\mu\equiv0$, then $u=0$ and hence $\phi=0$. Conversely, if $\phi=0$, the zero function is admissible and minimizes the energy.
\end{proof}

\begin{corollary}\label{C:energy}
Let $u$ be the minimizer from Theorem \ref{T:posedness}. Then
\[
2E(u)=\sum_{x\in V}u(x)\Delta u(x)=\sum_{x\in\Lambda}\phi(x)\Delta u(x).
\]
\end{corollary}

\begin{proof}
By Theorem \ref{T:riesz} and \eqref{EL}, $u\ge 0$ and $\Delta u\ge 0$. Let $u_N=\tau_N\circ u$. By Lemmas \ref{L:pairing} and \ref{L:density},
\[
\langle u,u_N\rangle=\sum_{x\in V}u_N(x)\Delta u(x),
\]
and $u_N\rightarrow u$ in $H$. The left-hand side converges to $\|u\|^2=2E(u)$. Since $u_N(x)\Delta u(x)$ increases to $u(x)\Delta u(x)$ for every $x$, the right-hand side converges to $\sum_x u(x)\Delta u(x)$.
The second equality follows from $\Delta u=0$ on $V\setminus\Lambda$ and $u=\phi$ on $\Lambda$.
\end{proof}

The argument in the proof of Theorem \ref{T:riesz} also identifies the minimizer as the least superharmonic majorant of the obstacle:

\begin{proposition}\label{P:majorant}
Let $u$ be the minimizer from Theorem \ref{T:posedness}, and let $v:V\rightarrow[0,\infty)$ satisfy $\Delta v\ge 0$ on $V$ and $v\ge\phi$. Then $v\ge u$. Consequently,
\[
u(x)=\min\big\{v(x) \ : \ v:V\rightarrow[0,\infty),\ \Delta v\ge 0 \text{ on } V,\ v\ge\phi\big\}\qquad\text{for every } x\in V.
\]
\end{proposition}

\begin{proof}
Let $g=v-u$. Since $v\ge0$ and $u$ tends to zero at infinity, $\liminf_{d(x_0,x)\to\infty}g(x)\ge0$. On $\Lambda$, $g\ge\phi-u=0$. Hence $\{g<0\}\subset V\setminus\Lambda$, where $\Delta g=\Delta v\ge0$ by \eqref{EL}. The minimum principle leads to $g\ge0$. The last claim follows from the fact that $u$ is a nonnegative superharmonic majorant.
\end{proof}

Theorem \ref{T:riesz} also gives a maximum principle on subtrees that do not intersect $\Lambda$. Given $z\in V$, let
$T(z)=\{x\in V \ : \ d(x_0,x)=d(x_0,z)+d(z,x)\}.$
\begin{proposition}\label{P:subtree}
Let $u$ be the minimizer from Theorem \ref{T:posedness}, and let $z\in V$ be such that $\Delta u=0$ on $T(z)\setminus\{z\}$. Then
\[
u(x)=\rho^{d(z,x)}u(z)\quad(x\in T(z)),\qquad \max_{x\in T(z)}u(x)=u(z).
\]
In particular, if $\Lambda\subset B_{k_0}$ for some $k_0\in\N$, then $\max_{V_k}u\le\max_{V_{k_0}}u$ for every $k\ge k_0$.
\end{proposition}

\begin{proof}
Given $x\in T(z)$ and $y\in\text{supp}\Delta u$, the geodesic from $x$ to $y$ passes through $z$ (with the endpoint case $y=z$ included). Hence $G(x,y)=\rho^{d(x,z)}G(z,y)$, and the Green representation yields the identity. Applying it to each $z\in V_{k_0}$ proves the last claim.
\end{proof}

\section{An Almgren-type almost monotonicity formula}\label{S:almgren}

\begin{proof}[Proof of Theorem \ref{T:almgren}]
Fix $z$, and consider parents with respect to $z$. For simplicity, we will omit the subscript $z$ from $N$, $D$ and $C$. By Lemma
\ref{L:sbp}, applied with $g=u$, for every $k\ge0$,
\begin{equation}\label{step1}
 \sum_{x\in B_k(z)}u(x)\Delta u(x)
 =\sum_{j=0}^{k-1}D(j)
 +\sum_{y\in V_{k+1}^z}u(p(y))(u(p(y))-u(y)).
\end{equation}
Using $2a(a-b)=a^2-b^2+(a-b)^2$, we obtain
\begin{equation}\label{step2}
 2\sum_{y\in V_{k+1}^z}u(p(y))(u(p(y))-u(y))=D(k)-N(k).
\end{equation}
Substituting \eqref{step2} into \eqref{step1} yields
\begin{equation}\label{closedform}
 N(k)=D(k)+2\sum_{j=0}^{k-1}D(j)-\sum_{j=0}^kC(j).
\end{equation}
For $k=0$, this gives $N(0)=D(0)-C(0)$. For $k\ge1$, subtracting the identities at levels $k$ and $k-1$ gives \eqref{identity}.
\end{proof}

\begin{remark}
Theorem \ref{T:almgren} does not assume harmonicity.
If $u$ is harmonic, \eqref{identity} and $N_z(0)=D_z(0)$ give $N_z(1)=D_z(1)+2D_z(0)$ and $N_z(k)=D_z(k)+D_z(k-1)+N_z(k-1)$ for $k\ge 2$, which are (17) and (14) in \cite{ASW26}.
\end{remark}

We now focus on minimizers:

\begin{corollary}\label{C:almgren}
Let $u$ be the minimizer from Theorem \ref{T:posedness} and let $z\in V$. Then the following hold.
\begin{enumerate}
\item[(i)] $C_z(k)\ge 0$ and $D_z(k)\ge 0$ for every $k\ge 0$, and
\[
\sum_{k=0}^{\infty}D_z(k)=2E(u), \qquad \sum_{k=0}^{\infty}C_z(k)=4E(u).
\]
\item[(ii)] For every $k\ge 1$,
\[
N_z(k-1)-C_z(k)\le N_z(k)\le N_z(k-1)+D_z(k)+D_z(k-1).
\]
In particular, $N_z(k)\ge N_z(k-1)$ whenever $V^z_k\cap\Lambda=\emptyset$.
\item[(iii)] The frequency $N_z$ has bounded variation:
\[
\sum_{k=1}^{\infty}|N_z(k)-N_z(k-1)|\le 8E(u)\le 8E(\phi).
\]
\item[(iv)] For every $k\ge 0$,
\begin{equation}\label{tail}
N_z(k)=\sum_{j>k}C_z(j)-D_z(k)-2\sum_{j>k}D_z(j).
\end{equation}
Consequently,
\[
-2\sum_{j\ge k}D_z(j)\le N_z(k)\le\sum_{j>k}C_z(j),
\]
and $N_z(k)\rightarrow 0$ as $k\rightarrow\infty$.
\end{enumerate}
\end{corollary}

\begin{proof}
We start by proving (i). By Theorem \ref{T:riesz} and \eqref{EL}, $u\ge 0$ and $\Delta u\ge 0$, so $C_z(k)\ge 0$. We have $\sum_k D_z(k)=\|u\|^2=2E(u)$. Since the levels $V^z_k$ partition $V$ and all the terms are nonnegative, Corollary \ref{C:energy} gives $\sum_kC_z(k)=2\sum_{x\in V}u(x)\Delta u(x)=4E(u)$. 

Part (ii) follows from \eqref{identity} and (i), and the last claim in (ii) holds because $\Delta u=0$ on $V\setminus\Lambda$ by \eqref{EL}, so $C_z(k)=0$ whenever $V^z_k\cap\Lambda=\emptyset$.

By \eqref{identity} and (i), $|N_z(k)-N_z(k-1)|\le D_z(k)+D_z(k-1)+C_z(k)$. Summing over $k\ge 1$ and using (i),
\[
\sum_{k=1}^\infty|N_z(k)-N_z(k-1)|\le 2\sum_{k=0}^{\infty}D_z(k)+\sum_{k=0}^\infty C_z(k)=8E(u),
\]
and $E(u)\le E(\phi)$ since $\phi\in\mathcal{K}$. This proves (iii).

Finally, by (i),
\[
2\sum_{j=0}^{k-1}D_z(j)=4E(u)-2\sum_{j\ge k}D_z(j), \qquad \sum_{j=0}^{k}C_z(j)=4E(u)-\sum_{j>k}C_z(j).
\]
Substituting these expressions into \eqref{closedform} gives \eqref{tail}. The two inequalities follow from \eqref{tail} since all the terms are nonnegative, and both bounds tend to $0$ as $k\rightarrow\infty$.
\end{proof}

\begin{remark}
Corollary \ref{C:almgren} shows that the failure of monotonicity of $N_z$ for minimizers is controlled by the Dirichlet energy. 
In the continuous setting, one considers the frequency centered at a free boundary point and lets $r\rightarrow 0^+$. On the tree, it makes sense to consider the limit as $k\rightarrow \infty$. Here, the large-scale behavior is rigid: $\lim_{k\rightarrow\infty}N_z(k)=0$ for every center $z$. This means that one should try to extract information from the values of $N_z(k)$ for small $k$, and from the rate at which $N_z(k)$ approaches $0$, which is quantified by \eqref{tail}.
\end{remark}

\begin{remark}\label{R:frequency-contact-detection}  Let $u$ be the minimizer, $\mu=\Delta u$ and $z\in V$. Since $C_z(j)=2\sum_{x\in V^z_j}u(x)\mu(x)$ and $u=\phi$ on the support of $\mu$, \eqref{tail} can be written as
\begin{equation}\label{eq:frequency-exterior-contact}
2\sum_{x\notin B_k(z)}\phi(x)\mu(x)=N_z(k)+D_z(k)+2\sum_{j>k}D_z(j),\qquad k\ge 0.
\end{equation}
In particular, if $N_z(k)>0$, then $\sum_{x\notin B_k(z)}\phi(x)\mu(x)\ge\frac{N_z(k)}{2}>0$, so some vertex outside $B_k(z)$ has positive Laplacian mass and belongs to $\Lambda$. Conversely, if $\mu$ is supported on $B_R(z)$, then $N_z(k)\le-D_z(k)\le 0$ for every $k\ge R$.
\end{remark}

We now express the $\ell^2$-mass of $u$ on spheres in terms of the frequencies. Following \cite{ASW26}, let
\[
H_z(k)=\sum_{x\in V^z_k}u(x)^2.
\]

\begin{corollary}\label{C:spheres}
Let $u$ be the minimizer from Theorem \ref{T:posedness} and let $z\in V$. Then
\[
\sum_{k=0}^\infty H_z(k)\le\frac{2E(u)}{\lambda_d}.
\]
Moreover, given $k\ge 1$,
\begin{equation}\label{massformula}
H_z(k)=-\sum_{j=k}^{\infty}\frac{N_z(j)}{(d-1)^{j-k+1}}.
\end{equation}
\end{corollary}

\begin{proof}
The first claim is Proposition \ref{P:hardy}, since the $V^z_k$'s partition $V$. Given $j\ge 1$,
\[
H_z(j+1)=(d-1)H_z(j)+N_z(j), \qquad\text{that is,}\qquad \frac{H_z(j+1)}{(d-1)^{j+1}}-\frac{H_z(j)}{(d-1)^j}=\frac{N_z(j)}{(d-1)^{j+1}}.
\]
Summing from $j=k$ to $j=m-1$,
\[
\frac{H_z(m)}{(d-1)^m}-\frac{H_z(k)}{(d-1)^k}=\sum_{j=k}^{m-1}\frac{N_z(j)}{(d-1)^{j+1}}.
\]
By the first claim, $H_z(m)\rightarrow 0$ as $m\rightarrow\infty$. By Corollary \ref{C:almgren} (iii), $(N_z(j))_j$ is bounded, so the series on the right converges absolutely as $m\rightarrow\infty$. Letting $m\rightarrow\infty$ and multiplying by $-(d-1)^k$ gives \eqref{massformula}.
\end{proof}

\section{Coincidence sets}\label{S:contact}
In this section, we prove that coincidence sets can be arbitrary.

\begin{proof}[Proof of Theorem \ref{T:contact}]
Let $\emptyset\neq\Lambda_0\subset V$, and choose $\mu:\Lambda_0\rightarrow(0,\infty)$ with $\sum_{y\in\Lambda_0}\mu(y)<\infty$. Extend $\mu$ by zero to $V\setminus\Lambda_0$. For instance, write $\Lambda_0=\{y_n:n\in I\}$, where $I\subseteq\N$ is a finite or infinite initial segment, and define $\mu(y_n)=2^{-n}$ for $n\in I$. By Lemma \ref{L:green}, $||G_y||=\sqrt{c_d}$, so the series
\[
u=\sum_{y\in\Lambda_0}\mu(y)G_y
\]
converges in $H$ and pointwise. Additionally, $u>0$ and $\Delta u=\mu$. Let $\phi=u\mathbf{1}_{\Lambda_0}$. By Proposition \ref{P:hardy}, $u\in\ell^2(V)$, hence $\phi\in\ell^2(V)\subset H$ by Remark \ref{R:ell2}. We have $0\le\phi\le u$, $\{u=\phi\}=\Lambda_0$ and $\Delta u=\mu$. Therefore Theorem \ref{T:posedness} shows that $u$ is the minimizer. If $\Lambda_0$ is finite, $\phi$ is finitely supported.
\end{proof} 

\begin{remark}
Notice that this construction works for any prescribed positive summable weights on $\Lambda_0$, hence for arbitrary positive weights when $\Lambda_0$ is finite. Conversely, by Theorem \ref{T:riesz}, every minimizer is a Green potential with nonnegative Laplacian supported on its coincidence set. Also notice that if $\Lambda=\emptyset$, then $\Delta u=0$, so $u=0$ by Theorem \ref{T:riesz}, forcing $\phi=0$ and $\Lambda=V$.
\end{remark}

Although the geometry of $\Lambda$ is unconstrained, the energy controls a portion of $\Lambda$:

\begin{corollary}\label{C:counting}
Let $u$ be the minimizer from Theorem \ref{T:posedness}, and let $c_1,c_2>0$. Then
\[
|\{x\in\Lambda \ : \ \phi(x)\ge c_1,\ \Delta u(x)\ge c_2\}|\le\frac{2E(u)}{c_1c_2}\le\frac{2E(\phi)}{c_1c_2}.
\]
\end{corollary}

\begin{proof}
Each vertex in the set on the left contributes at least $c_1c_2$ to $\sum_{x\in\Lambda}\phi(x)\Delta u(x)$, which equals $2E(u)$ by Corollary \ref{C:energy}.
\end{proof}

\section{Regularity of minimizers}\label{S:regularity}

Throughout this section, let $u$ be the minimizer from Theorem \ref{T:posedness}, $\phi\not\equiv0$, and $w=u-\phi$. 
\begin{lemma}\label{L:growth}
Let $x\in V$, $k\ge1$ and $M\in\R$. If $f:V\to\R$ satisfies $\Delta f\ge-M$ on $B_{k-1}(x)$, then, for every $1\le j\le k$, with $b_j$ as in \eqref{eq:radial-growth},

\[
\frac{1}{|V_j^{x}|}\sum_{y\in V_j^{x}}f(y)\le f(x)+M b_j.
\]
\end{lemma}

\begin{proof}
Given $j$, let $m_j:=\frac{1}{|V_j^x|}\sum_{y\in V_j^x}f(y).$ By \eqref{eq:outward-flux}, applied to $f$ with center $x$,
\[
|V_{j+1}^{x}|(m_j-m_{j+1})=\sum_{z\in B_j(x)}\Delta f(z)\ge-M|B_j(x)|,
\qquad 0\le j<k.
\]
Hence $m_{j+1}-m_j\le M(b_{j+1}-b_j)$ for $0\le j<k$. Summing leads to the claim, since $b_0=0$.
\end{proof}

\begin{remark}\label{R:growthsharp}
The estimate is sharp for each $j$, as $f(y)=M b_{d(x_0,y)}$ satisfies $f(x_0)=0$ and $\Delta f=-M$ on $V$. In particular, $b_j/j\rightarrow 1/(d-2)$.
\end{remark}

\begin{lemma}\label{L:nondegeneracy}
Let $k\ge1$, $c>0$ and $f:V\to[0,\infty)$ be such that $f(x)>0$ for some $x\in V$. If $\Delta f\le-c$ on $B_{k-1}(x)\cap\{f>0\}$, then
\[
\max_{B_k(x)}f\ge f(x)+c b_k.
\]
\end{lemma}

\begin{proof}
Say the tree is rooted at $x$. Since $f(x)>0$, we have $\Delta f(x)\le-c$, that is, $\sum_{(x,y)\in E}(f(y)-f(x))\ge c$. Consequently,  $x$ has a child $y_1$ with $f(y_1)-f(x)\ge \frac{c}{d}=c(b_1-b_0)$. If $k>1$, assume we chose $y_j\in V_j^x$ with $f(y_j)-f(y_{j-1})\ge c(b_j-b_{j-1})>0$, where $j<k$ and $y_0=x$. Since $f(y_j)>f(x)>0$ and $y_j\in B_{k-1}(x)$, we have $\Delta f(y_j)\le-c$. Dividing the neighbors of $y_j$ into its parent $y_{j-1}$ and its children (with respect to $x$), we obtain
\[
-c\ge\Delta f(y_j)=\big(f(y_j)-f(y_{j-1})\big)-\sum_{z \text{ child of } y_j}\big(f(z)-f(y_j)\big),
\]
that is,
\[
\sum_{z \text{ child of } y_j}\big(f(z)-f(y_j)\big)\ge c+f(y_j)-f(y_{j-1})\ge c+c\,(b_j-b_{j-1}).
\]
Since $y_j$ has $d-1$ children, one of them, which we call $y_{j+1}$, satisfies
\[
f(y_{j+1})-f(y_j)\ge\frac{c+c\,(b_j-b_{j-1})}{d-1}=c\,(b_{j+1}-b_j),
\]
where the last equality follows from \eqref{eq:radial-growth}. Proceeding inductively, we obtain a path $x=y_0,y_1,\ldots,y_k$ with $y_j\in V^x_j$ and $f(y_j)-f(y_{j-1})\ge c\,(b_j-b_{j-1})$ for $1\le j\le k$. Since $y_k\in B_k(x)$ and $b_0=0$,
\[
\max_{B_k(x)}f\ge f(y_k)=f(x)+\sum_{j=1}^{k}\big(f(y_j)-f(y_{j-1})\big)\ge f(x)+c\sum_{j=1}^{k}(b_j-b_{j-1})=f(x)+c\,b_k.
\]
\end{proof}

\begin{proof}[Proof of Theorem \ref{T:regularity}]
Since $\phi\ge 0$ and $\phi\not\equiv 0$, we have $u\not\equiv 0$. By Theorem \ref{T:riesz}, we know $u>0$ and $\mu=\Delta u\not\equiv 0$. In particular, $\Lambda\supseteq\{\mu>0\}$, hence $\Lambda\neq\emptyset$.

(i) By \eqref{EL}, $\Delta u\ge 0$ on $V$ and $\Delta u=0$ on $V\setminus\Lambda$. If $x\in\Lambda$, then $u(x)=\phi(x)$ and $u(y)\ge\phi(y)$ for every $y$ with $(y,x)\in E$, so
\[
\Delta u(x)=\sum_{(x,y)\in E}\big(\phi(x)-u(y)\big)\le\sum_{(x,y)\in E}\big(\phi(x)-\phi(y)\big)=\Delta\phi(x),
\]
with $\Delta u(x)=\Delta \phi(x)$ if and only if $u(y)=\phi(y)$ for every $y$ with $(y,x)\in E$. Since $\Delta u(x)\ge 0$, we also get $\Delta\phi(x)\ge 0$.

(ii) The constant $\max_V\phi$ is a nonnegative superharmonic majorant, so Proposition \ref{P:majorant} gives $u\le\max_V\phi$. At any vertex where $\phi$ attains its maximum, $u\ge\phi$ gives equality and hence coincidence.

(iii) Let $x,y,z\in V$. Since $d(y,z)\le d(x,y)+d(x,z)$, we have $G(y,z)\ge\rho^{d(x,y)}G(x,z)$. Moreover, since $\mu\ge 0$, Theorem \ref{T:riesz} gives
\[
u(y)=\sum_{z\in\Lambda}G(y,z)\mu(z)\ge\rho^{d(x,y)}\sum_{z\in\Lambda}G(x,z)\mu(z)=\rho^{d(x,y)}u(x).
\]

(iv) Since $\Delta u\ge0$, we have $\Delta w\ge-(\Delta\phi)^+$. Then Lemma \ref{L:growth}, applied at $x\in\Lambda$, where $w(x)=0$, finalizes the proof of this part.

(v) On $\{w>0\}$ we have $\Delta w=-\Delta\phi$, so Lemma \ref{L:nondegeneracy} applies.

(vi) Set $c=\sup_V(\phi-\phi')^+$. Then $u'+c\ge 0$ is a superharmonic majorant of $\phi$, so Proposition \ref{P:majorant} gives $u\le u'+c$. Swapping $\phi$ and $\phi'$ proves stability. Assuming $\phi\le\phi'$ and taking $c=0$ gives $u\le u'$.
\end{proof}

The estimates involving $b_k$ in Theorem
\ref{T:regularity}(iv)-(v) are sharp for every $k\ge1$, as can be seen by fixing $k\ge1$, $c>0$ and $a\ge0$. Given $y\in V$, write $r(y)=d(x_0,y)$ and let
\[
 U(y)=(a+cb_k)\rho^{\max\{r(y)-k-1,0\}},
 \qquad
 w(y)=(a+cb_{r(y)})\mathbf1_{B_k}(y).
\]
Let $\phi=U-w$. Then $U,w,\phi\in H$, $\phi\ge0$ and $\Delta U\ge0$ is supported on
$V_{k+1}$, where $w=0$, so Theorem \ref{T:posedness}
implies that $U$ is the minimizer. On $B_{k-1}$,
$\Delta\phi=c$. When $a=0$, equality holds in (iv) at
$x_0$, and when $a>0$, equality holds in (v) at $x_0$.

\begin{remark}\label{R:greendecay}
Theorem \ref{T:regularity} (iii) applied to $x=x_0$ gives $u(y)\ge u(x_0)(d-1)^{-d(x_0,y)}$ for every $y\in V$, showing that every nonzero minimizer decays at most like the Green function. Conversely, if $C=c_d\sum_{z\in\Lambda}\mu(z)(d-1)^{d(x_0,z)}<\infty$ (for example, if $\Lambda$ is finite), then, since $d(y,z)\ge d(x_0,y)-d(x_0,z)$, Theorem \ref{T:riesz} gives $u(y)\le C(d-1)^{-d(x_0,y)}$. Example \ref{Ex:ray} shows that minimizers with infinite coincidence sets may decay more slowly. Sharp versions of these bounds, centered at any vertex, are given in \S\ref{S:quantitative} (Propositions \ref{P:sharp-nonvanishing} and \ref{P:geometric-decay}), where we also show that the decay may be only polynomial (Remark \ref{R:no-universal-decay}).
\end{remark}

We next consider the ``thickness'' of the coincidence set. For the classical obstacle problem in $\R^n$, under the usual smoothness and nondegeneracy hypotheses, free boundary points at which the coincidence set has positive Lebesgue density are regular, while at singular points the coincidence set has zero density. Near a regular point, the free boundary is a $C^{1,\alpha}$ hypersurface (see \cite{Caf98}, \cite{PSU12}). On $T_d$, the coincidence set can be as thin as possible: it may meet a ball on which $\Delta\phi\ge c>0$ in a single vertex. Moreover, every connected component of the non-coincidence set contains a vertex where $\Delta\phi<0$:

\begin{proposition}\label{P:thin}
Let $u$ be the minimizer from Theorem \ref{T:posedness}, and assume that $\phi\not\equiv 0$.
\begin{enumerate}
\item[(i)] If $x\in V$, $R\ge 0$, $c>0$, and $\Delta\phi\ge c$ on $B_R(x)$, then $\phi(x)\ge c b_{R+1}$.
\item[(ii)] Every connected component of $V\setminus\Lambda$ contains a vertex $y$ with $\Delta\phi(y)<0$. In particular, if $x\notin\Lambda$ and $\Delta\phi\ge 0$ on $B_R(x)$, then the connected component of $V\setminus\Lambda$ that contains $x$ intersects $V\setminus B_R(x)$.
\item[(iii)] Given $R\ge 1$, $c>0$ and $a>0$, there exists an obstacle $\phi\in H$ with $\phi\ge 0$, $\max_V\phi=c b_R+a$, and $\Delta\phi\ge c$ on $B_{R-1}$, whose minimizer satisfies $\Delta u(x_0)>0$ and $\Lambda\cap B_R=\{x_0\}$.
\end{enumerate}
\end{proposition}
By (i) and (iii), the infimum of the heights of nonnegative obstacles satisfying $\Delta\phi\ge c$ on $B_{R-1}$ and $\Delta u(x_0)>0$, $\Lambda\cap B_R=\{x_0\}$ is exactly $c b_R$.

For the obstacle in (iii), we have $\Lambda\cap B_r=\{x_0\}$ for $1\le r\le R$, so
\[
\frac{|\Lambda\cap B_r|}{|B_r|}=\frac{1}{|B_r|}\qquad\text{for } 1\le r\le R.
\]
Since every ball centered at a point of $\Lambda$ contains at least one point of $\Lambda$, this is the smallest possible proportion. Moreover, since $R\ge1$, every neighbor of $x_0$ lies outside $\Lambda$, so $x_0\in\Gamma$ and $x_0$ is an isolated point of $\Lambda$. Taking $R=r+1$ in (iii), we see that there is no estimate of the form $|\Lambda\cap B_r(x)|\ge\kappa\,|B_r(x)|$ for $x\in\Gamma$, with $\kappa>0$ independent of $r$, even when $\Delta\phi$ is bounded below by a positive constant on $B_r(x)$. Finally, part (ii) shows that the non-coincidence set has no connected components on which $\Delta\phi\ge 0$, that is, on which $\phi$ is superharmonic.

\begin{figure}[ht]
\centering
\begin{tikzpicture}[
  every node/.style={font=\small},
  ud/.style={circle,fill=black,inner sep=0pt,minimum size=4pt},
  pd/.style={circle,draw=black!60,fill=white,inner sep=0pt,minimum size=4pt}]
\fill[black!6] (-0.345,0.000) rectangle (4.945,4.830);
\node[black!60,anchor=north] at (2.300,4.800) {$B_R$};
\draw[-{Stealth[length=5pt]}] (-0.690,0.000) -- (10.005,0.000) node[below right] {$r$};
\draw[-{Stealth[length=5pt]}] (-0.690,0.000) -- (-0.690,4.620);
\draw (0.000,0.000) -- ++(0,-0.08) node[below,font=\footnotesize] {0};
\draw (1.150,0.000) -- ++(0,-0.08) node[below,font=\footnotesize] {1};
\draw (2.300,0.000) -- ++(0,-0.08) node[below,font=\footnotesize] {2};
\draw (3.450,0.000) -- ++(0,-0.08) node[below,font=\footnotesize] {3};
\draw (4.600,0.000) -- ++(0,-0.08) node[below,font=\footnotesize] {4};
\draw (5.750,0.000) -- ++(0,-0.08) node[below,font=\footnotesize] {5};
\draw (6.900,0.000) -- ++(0,-0.08) node[below,font=\footnotesize] {6};
\draw (8.050,0.000) -- ++(0,-0.08) node[below,font=\footnotesize] {7};
\draw (9.200,0.000) -- ++(0,-0.08) node[below,font=\footnotesize] {8};
\draw (-0.690,1.050) -- ++(-0.08,0) node[left,font=\footnotesize] {1};
\draw (-0.690,2.100) -- ++(-0.08,0) node[left,font=\footnotesize] {2};
\draw (-0.690,3.150) -- ++(-0.08,0) node[left,font=\footnotesize] {3};
\draw (-0.690,4.200) -- ++(-0.08,0) node[left,font=\footnotesize] {4};
\draw[thick] (0.000,3.938) -- (1.150,3.413) -- (2.300,3.150) -- (3.450,3.019) -- (4.600,2.953) -- (5.750,2.920) -- (6.900,1.460) -- (8.050,0.730) -- (9.200,0.365);
\draw[thick,dashed,black!60] (0.000,3.938) -- (1.150,3.062) -- (2.300,2.100) -- (3.450,1.094) -- (4.600,0.066) -- (5.750,2.920) -- (6.900,1.460) -- (8.050,0.730) -- (9.200,0.365);
\node[ud] at (0.000,3.938) {};
\draw (0.000,3.938) circle (4.5pt);
\node[ud] at (1.150,3.413) {};
\node[pd] at (1.150,3.062) {};
\node[ud] at (2.300,3.150) {};
\node[pd] at (2.300,2.100) {};
\node[ud] at (3.450,3.019) {};
\node[pd] at (3.450,1.094) {};
\node[ud] at (4.600,2.953) {};
\node[pd] at (4.600,0.066) {};
\node[ud] at (5.750,2.920) {};
\draw (5.750,2.920) circle (4.5pt);
\node[ud] at (6.900,1.460) {};
\draw (6.900,1.460) circle (4.5pt);
\node[ud] at (8.050,0.730) {};
\draw (8.050,0.730) circle (4.5pt);
\node[ud] at (9.200,0.365) {};
\draw (9.200,0.365) circle (4.5pt);
\draw[decorate,decoration={brace,amplitude=3pt}] (3.588,1.094) -- (3.588,3.019) node[midway,right=4pt,font=\footnotesize] {$w=c\,b_r$};
\draw[black!50,densely dotted] (0.000,3.938) -- (1.150,3.938) node[right,black,font=\footnotesize] {$\max_V\phi=c\,b_R+a$};
\draw[thick] (6.440,4.200) -- ++(0.6,0) node[right] {minimizer $u$};
\draw[thick,dashed,black!60] (6.440,3.675) -- ++(0.6,0) node[right,black] {obstacle $\phi$};
\end{tikzpicture}
\caption{The obstacle and the minimizer in Proposition \ref{P:thin}(iii), as functions of $r=d(x_0,\cdot)$, for $d=3$, $R=4$, $c=1$ and $a=1$. The minimizer is $u=U+a\rho^r$, where $U\equiv c\,b_R$ on $B_{R+1}$, and the obstacle is $\phi=u-c\,b_r$ on $B_R$ (shaded), so that $\Delta\phi\ge c$ on $B_{R-1}$. Circled values lie in the coincidence set: inside $B_R$, the obstacle touches $u$ only at $x_0$.}
\label{fig:thin}
\end{figure}
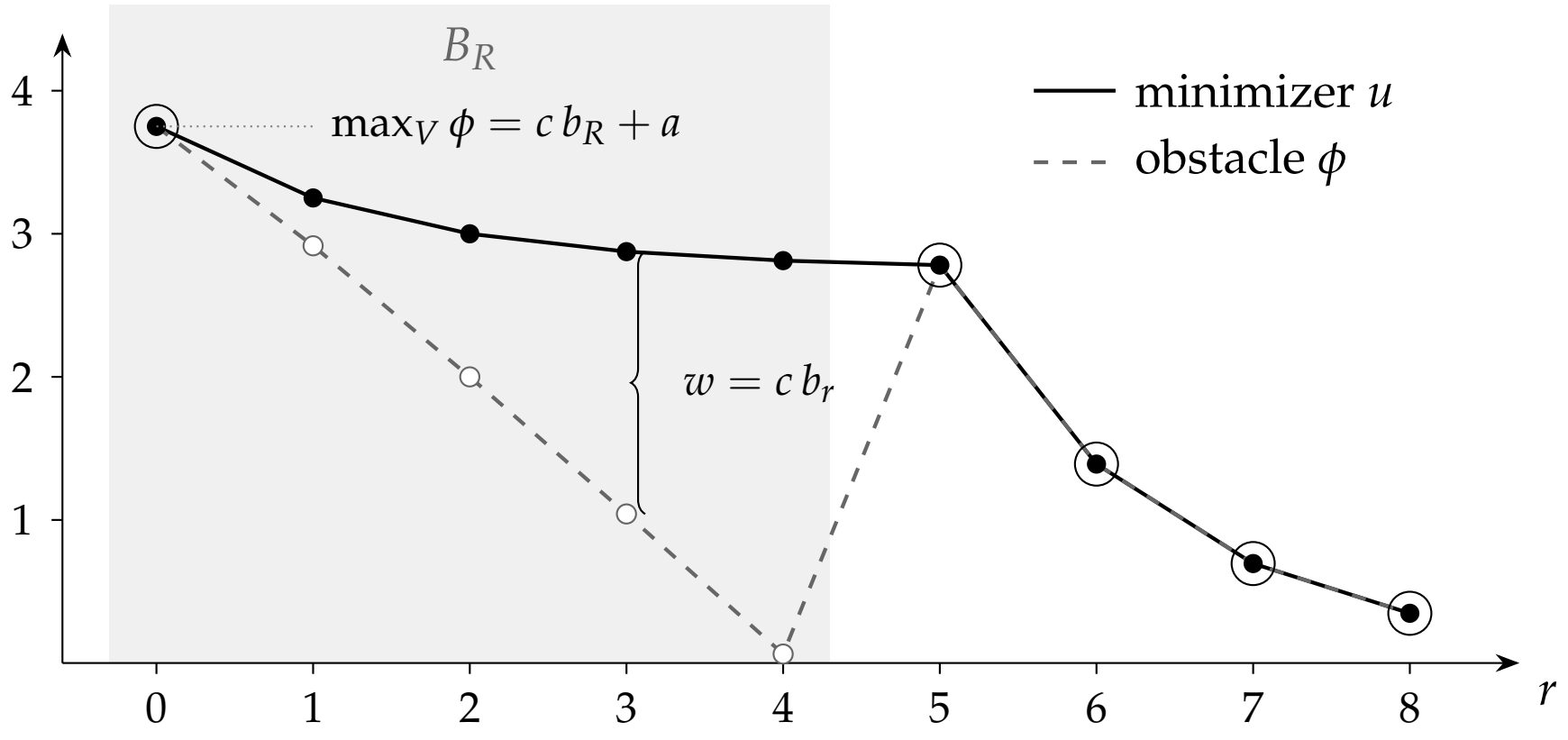

\begin{proof}

(i) Apply Lemma \ref{L:growth} to $f=\phi$, centered at $x$, with $M=-c$ and $k=R+1$. Since $\phi\ge0$,
\[
0\le\frac{1}{|V^x_{R+1}|}\sum_{y\in V^x_{R+1}}\phi(y)\le\phi(x)-c b_{R+1}.
\]

(ii) Let $A$ be a component of $V\setminus\Lambda$ with $\Delta\phi\ge0$ on $A$ and define $g=-w\mathbf{1}_A$. Then $\lim\limits_{d(x_0,x)\rightarrow\infty}g(x)=0$. Given $x\in A$ and $(x,y)\in E$,  either $y\in A$ or
$y\in\Lambda$. Since $w=0$ on $\Lambda$, we have
$g(y)=-w(y)$ in either case.
Consequently, using that $\Delta u(x)=0$,
\[
\Delta g(x)=\sum_{(x,y)\in E}\big(w(y)-w(x)\big)=-\Delta w(x)=\Delta\phi(x)-\Delta u(x)=\Delta\phi(x)\ge0.
\]
The minimum principle from \S\ref{S:riesz} gives $g\ge0$, which is a contradiction. The last claim follows since $A\cap\{\Delta\phi<0\}\neq\emptyset$.

(iii) Set $r(y)=d(x_0,y)$ and $M=c b_R$. Define
\[
U(y)=M\rho^{\max\{r(y)-R-1,0\}},\qquad
u(y)=U(y)+a\rho^{r(y)},\qquad
w(y)=c b_{r(y)}\mathbf{1}_{B_R}(y),\qquad \phi=u-w.
\]
The function $U\in H$ is constant on $B_{R+1}$ and harmonic outside $B_{R+1}$, with $\Delta U=(d-2)M$ on $V_{R+1}$. The term $a\rho^r$ is a positive multiple of $G_{x_0}$. Thus $\Delta u\ge0$ is supported on $\{x_0\}\cup V_{R+1}$ and $\Delta u(x_0)>0$. Since $0\le w\le M$ on $B_R$, $\phi\in H$ and $0\le\phi\le u$. Moreover $\{w=0\}=\{x_0\}\cup(V\setminus B_R)$, so Theorem \ref{T:posedness} shows that $u$ is the minimizer. By Remark \ref{R:growthsharp}, $\Delta w=-c$ on $B_{R-1}$, whence $\Delta\phi\ge c$ there. Finally $\phi\le u\le M+a=\phi(x_0)$, as required. See Figure \ref{fig:thin}.
\end{proof}

\begin{remark}\label{R:ucp}
Notice that harmonic functions on $T_d$ do not satisfy the unique continuation property. Indeed, let $x\in V_R$, and $a,b$ be two children of $x$. Recall that $T(z)$ denotes the set of vertices $v$ such that the geodesic from $x_0$ to $v$ passes through $z$. Define $g(m)=\sum_{i=0}^m\rho^i$ and 
\[
f(y)=\begin{cases}
g(d(a,y)) \text{ if } y\in T(a),\\
-g(d(b,y)) \text{ if } y\in T(b),\\
0 \text{ otherwise}.
\end{cases}
\]
Then $f$ is bounded, $\Delta f=0$ on $V$, and  $f=0$ on $B_R$. For a minimizer $u$,  Theorem \ref{T:regularity}(iii) gives a quantitative positivity estimate: if $u(z)>0$ for some $z\in V$, then
\[
\min_{V^z_k}u\ge\rho^k u(z)\qquad\text{and}\qquad\frac{1}{|V^z_k|}\sum_{x\in V^z_k}u(x)^2\ge\rho^{2k}u(z)^2\qquad\text{for every } k\ge 0,
\]
so if $u(z)=0$ at some $z\in V$, then $u\equiv 0$, and no nonzero minimizer decays faster than the Green function. Both bounds are attained in Example \ref{Ex:point} with $z=x_0$. 
\end{remark}

We now focus on Lipschitz bounds. 

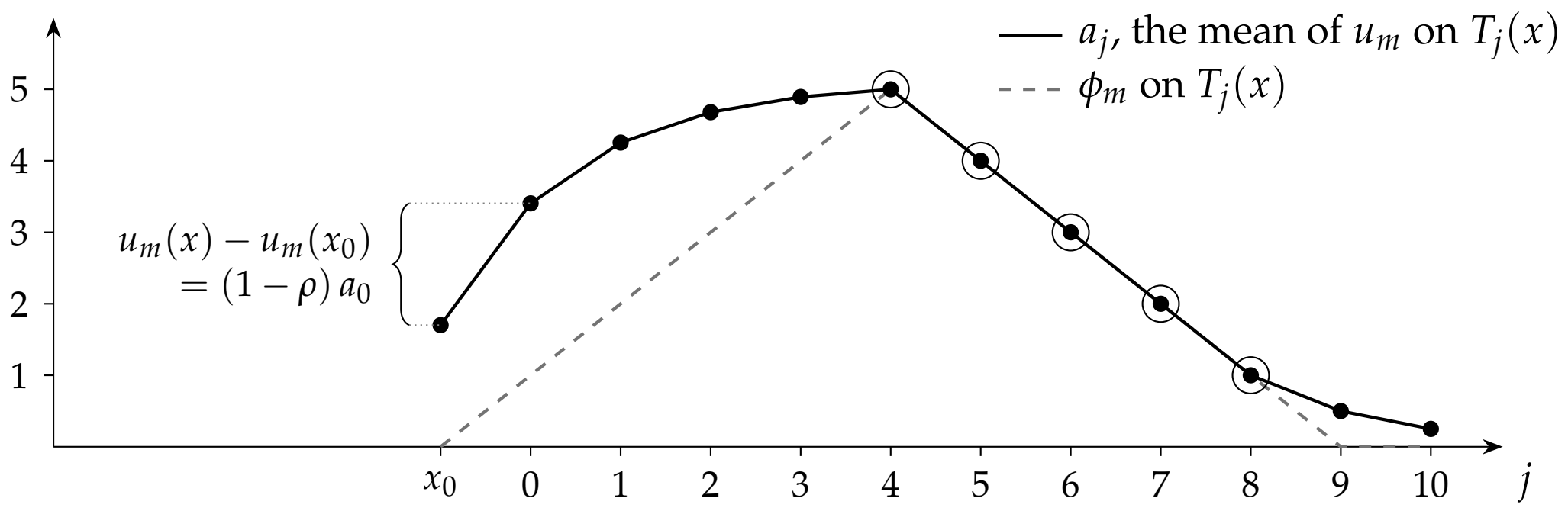
\begin{figure}[ht]
\centering
\begin{tikzpicture}[
  every node/.style={font=\small},
  ud/.style={circle,fill=black,inner sep=0pt,minimum size=4pt}]
\draw[-{Stealth[length=5pt]}] (-4.134,0.000) -- (8.424,0.000) node[below right] {$j$};
\draw[-{Stealth[length=5pt]}] (-4.134,0.000) -- (-4.134,3.720);
\draw (-0.780,0.000) -- ++(0,-0.08) node[below,font=\footnotesize] {$x_0$};
\draw (0.000,0.000) -- ++(0,-0.08) node[below,font=\footnotesize] {0};
\draw (0.780,0.000) -- ++(0,-0.08) node[below,font=\footnotesize] {1};
\draw (1.560,0.000) -- ++(0,-0.08) node[below,font=\footnotesize] {2};
\draw (2.340,0.000) -- ++(0,-0.08) node[below,font=\footnotesize] {3};
\draw (3.120,0.000) -- ++(0,-0.08) node[below,font=\footnotesize] {4};
\draw (3.900,0.000) -- ++(0,-0.08) node[below,font=\footnotesize] {5};
\draw (4.680,0.000) -- ++(0,-0.08) node[below,font=\footnotesize] {6};
\draw (5.460,0.000) -- ++(0,-0.08) node[below,font=\footnotesize] {7};
\draw (6.240,0.000) -- ++(0,-0.08) node[below,font=\footnotesize] {8};
\draw (7.020,0.000) -- ++(0,-0.08) node[below,font=\footnotesize] {9};
\draw (7.800,0.000) -- ++(0,-0.08) node[below,font=\footnotesize] {10};
\draw (-4.134,0.620) -- ++(-0.08,0) node[left,font=\footnotesize] {1};
\draw (-4.134,1.240) -- ++(-0.08,0) node[left,font=\footnotesize] {2};
\draw (-4.134,1.860) -- ++(-0.08,0) node[left,font=\footnotesize] {3};
\draw (-4.134,2.480) -- ++(-0.08,0) node[left,font=\footnotesize] {4};
\draw (-4.134,3.100) -- ++(-0.08,0) node[left,font=\footnotesize] {5};
\draw[black!55,thick,dashed] (-0.780,0.000) -- (0.000,0.620) -- (0.780,1.240) -- (1.560,1.860) -- (2.340,2.480) -- (3.120,3.100) -- (3.900,2.480) -- (4.680,1.860) -- (5.460,1.240) -- (6.240,0.620) -- (7.020,0.000) -- (7.800,0.000);
\draw[thick] (-0.780,1.055) -- (0.000,2.111) -- (0.780,2.638) -- (1.560,2.902) -- (2.340,3.034) -- (3.120,3.100) -- (3.900,2.480) -- (4.680,1.860) -- (5.460,1.240) -- (6.240,0.620) -- (7.020,0.310) -- (7.800,0.155);
\node[ud] at (-0.780,1.055) {};
\node[ud] at (0.000,2.111) {};
\node[ud] at (0.780,2.638) {};
\node[ud] at (1.560,2.902) {};
\node[ud] at (2.340,3.034) {};
\node[ud] at (3.120,3.100) {};
\draw (3.120,3.100) circle (4.5pt);
\node[ud] at (3.900,2.480) {};
\draw (3.900,2.480) circle (4.5pt);
\node[ud] at (4.680,1.860) {};
\draw (4.680,1.860) circle (4.5pt);
\node[ud] at (5.460,1.240) {};
\draw (5.460,1.240) circle (4.5pt);
\node[ud] at (6.240,0.620) {};
\draw (6.240,0.620) circle (4.5pt);
\node[ud] at (7.020,0.310) {};
\node[ud] at (7.800,0.155) {};
\draw[black!50,densely dotted] (-1.053,2.111) -- (0.000,2.111);
\draw[black!50,densely dotted] (-1.053,1.055) -- (-0.780,1.055);
\draw[decorate,decoration={brace,amplitude=4pt}] (-1.053,1.055) -- (-1.053,2.111) node[midway,left=5pt,font=\footnotesize,align=right] {$u_m(x)-u_m(x_0)$\\$=(1-\rho)\,a_0$};
\draw[thick] (4.056,3.565) -- ++(0.55,0) node[right] {$a_j$, the mean of $u_m$ on $T_j(x)$};
\draw[black!55,thick,dashed] (4.056,3.100) -- ++(0.55,0) node[right,black] {$\phi_m$ on $T_j(x)$};
\end{tikzpicture}
\caption{The construction in the proof of Theorem \ref{T:lipschitz}(ii) for $d=3$ and $m=4$. The dashed line is the obstacle $\phi_m$ on the levels $T_j(x)$ of the branch $T(x)$, and the solid line shows the means $a_j$ of the minimizer $u_m$, together with $u_m(x_0)=\rho\,a_0$. Circled values correspond to levels contained in the coincidence set.}
\label{fig:tent}
\end{figure}

\begin{proof}[Proof of Theorem \ref{T:lipschitz}]
(i) If $\phi\equiv 0$, then $u\equiv 0$ and there is nothing to prove. If $\phi\not\equiv 0$,  let $(x,y)\in E$. Without loss of generality, assume $u(x)\ge u(y)$. Since $d(x,y)=1$, Theorem \ref{T:regularity} (iii) gives $u(y)\ge\rho\,u(x)$, and Theorem \ref{T:regularity} (ii) gives $u(x)\le\max_V\phi$. Hence
\[
0\le u(x)-u(y)\le(1-\rho) u(x)\le\frac{d-2}{d-1}\max_V\phi.
\]

The constant is attained by the minimizer corresponding to
the obstacle $\phi=a\mathbf1_{\{x_0\}}$, $a>0$
(see Example \ref{Ex:point}).

To prove (ii), fix a child $x$ of $x_0$, and let $T_j(x)=\{z\in T(x) \ : \ d(x,z)=j\}$.
Given $m\ge1$, let
\[
\phi_m(z)=\begin{cases}m+1-|j-m| & \text{if } z\in T_j(x) \text{ with } j\le 2m+1,\\ 0 & \text{otherwise.}\end{cases}
\]
Then $\phi_m\ge 0$ is finitely supported, $\phi_m(x)=1$, $\phi_m=m+1$ on $T_m(x)$, and $|\phi_m(z)-\phi_m(z')|\le 1$ for every $(z,z')\in E$, with equality on $(x_0,x)$. This shows that $\operatorname{Lip}(\phi_m)=1$ and $\max_V\phi_m=m+1$. Let $u=u_m$ be the corresponding minimizer.

Since $\phi_m=0$ on $V\setminus T(x)$ and $u>0$, $\mu$ is supported in $T(x)$. The Green representation  gives $u(x_0)=\rho u(x)$. Given  $j \ge0$, let $a_j:=\frac{1}{|T_j(x)|}\sum_{y\in T_j(x)}u(y),$ so $a_0=u(x)$ and $a_m\ge m+1$. Summing $\Delta u\ge0$ on $T_j(x)$ gives
\[
a_{j+1}-a_j\le\rho(a_j-a_{j-1}),\qquad j\ge1,
\]
while superharmonicity at $x$ gives $a_1-a_0\le\rho(1-\rho)a_0$. Summing gives
\[
m+1\le a_m\le(1+\rho-\rho^{m+1})a_0<(1+\rho)a_0.
\]
Consequently
\[
\operatorname{Lip}(u)\ge u(x)-u(x_0)=(1-\rho)a_0>\frac{1-\rho}{1+\rho}(m+1)=\frac{(d-2)(m+1)}{d}.
\]
The upper bound follows from (i). See Figure \ref{fig:tent}.
\end{proof}

\section{A Weiss-type formula}\label{S:weiss}

Throughout this section, fix a root $x_0\in V$. For convenience, we omit the
subscript $x_0$ from $N_{x_0}$, $D_{x_0}$, $C_{x_0}$ and $H_{x_0}$.
Given $k\ge1$, 
$N(k)=H(k+1)-(d-1)H(k)$, and 
\begin{equation}\label{weissincrement}
\begin{split}
 J_\theta(k,u)&:=W_\theta(k+1)-W_\theta(k)=(d-1)^kD(k)-\theta\,\frac{N(k)}{(d-1)^k},\qquad k\ge1.
\end{split}
\end{equation}
When the function $u$ is understood, we write $J_\theta(k)$.
As before, we write $\mu=\Delta u$ and use the outward flux identity
\eqref{eq:outward-flux}. In particular, 
\[
 M_{x_0}(k)=\sum_{x\in B_k}\mu(x)
 =\sum_{y\in V_{k+1}}\big(u(p(y))-u(y)\big),\qquad k\ge0.
\]
We also recall the subtrees $T(x)$ from \S\ref{S:riesz}.

In estimating the Weiss differences, we will repeatedly use the
orthogonal decomposition of a function on a finite set into its
constant and mean-zero components. Given a finite set $S\neq\emptyset$
and functions $f,g:S\to\R$, let
\[
 \bar f=\frac{1}{|S|}\sum_{x\in S}f(x),\qquad
 f^\perp(x)=f(x)-\bar f.
\]
With respect to the counting measure on $S$, we have
\begin{equation}\label{eq:weiss-orthogonal}
 \|f\|_2^2=|S|\bar f^2+\|f^\perp\|_2^2,\qquad
 \langle f,g\rangle=|S|\bar f\bar g+\langle f^\perp,g^\perp\rangle.
\end{equation}
Notice that $\sum_{x\in S}f^\perp(x)=0$. 

Since $J_{\theta}(k)$ depends only on
$u|_{B_{k+1}}$, Lemma \ref{L:balayage} below allows us to reduce
to nonnegative sources supported on $B_{k+1}$. We  then study $J_{\theta}(1)$.
To address $J_{\theta}(k)$ with $k\ge2$, we work directly with the flux across the edges of the tree.

\begin{lemma}\label{L:balayage}
Let $u$ be the minimizer from Theorem \ref{T:posedness}, let
$\mu=\Delta u$, and let $k\ge1$. Define $\nu$ on $V$ by
\[
 \nu(x)=
 \begin{cases}
  \mu(x),&x\in B_k,\\
  (d-1)u(x)-u(p(x)),&x\in V_{k+1},\\
  0,&x\in V\setminus B_{k+1}.
 \end{cases}
\]
Then $\nu\ge0$, $G\nu=u$ on $B_{k+1}$, and for $x\in V_{k+1},$
\begin{equation}\label{eq:balayage-boundary-mass}
 \nu(x)=\sum_{y\in T(x)}(d-1)^{-d(x,y)}\mu(y).
\end{equation}
In particular, $J_\theta(k,u)=J_\theta(k,G\nu)$ for every $\theta>0$.
\end{lemma}

\begin{proof}
The idea is to extend $u|_{B_{k+1}}$ harmonically along each of the
exterior subtrees. More precisely, define
\[
 v(y)=\begin{cases}
  u(y),&y\in B_{k+1},\\
  (d-1)^{-d(x,y)}u(x),&y\in T(x)\setminus\{x\},\ x\in V_{k+1}.
 \end{cases}
\]

We have $v\in\ell^2(V)\subset H$ by Remark \ref{R:ell2}. By construction, $\Delta v=\mu$ on
$B_k$ and $\Delta v=0$ on $V\setminus B_{k+1}$. Moreover,
\[
 \Delta v(x)=(d-1)u(x)-u(p(x))\ge0,
 \qquad x\in V_{k+1},
\]
where the inequality follows from Theorem \ref{T:regularity}(iii)
(and is clear if $u\equiv0$). Hence $\Delta v=\nu\ge0$.
Since $v-G\nu\in H$ is harmonic, the maximum principle gives
$v=G\nu$. In particular, $G\nu=u$ on $B_{k+1}$.

To prove \eqref{eq:balayage-boundary-mass}, observe that for
$x\in V_{k+1}$ the Green function satisfies
\begin{equation}\label{eq:green-descendant}
 (d-1)G(x,y)-G(p(x),y)
 =
 \begin{cases}
  (d-1)^{-d(x,y)}, & y\in T(x),\\
  0, & y\notin T(x).
 \end{cases}
\end{equation}
We then obtain \eqref{eq:balayage-boundary-mass} from the Green representation of $u$.
Finally, since $D(k)$, $H(k)$ and $H(k+1)$ depend only on the values
of the function on $B_{k+1}$, the assertion about the Weiss increments
follows from \eqref{weissincrement}.
\end{proof}

We are ready to tackle the first main goal of this section, determining the optimal range of parameters for which
$J_\theta(1)\ge0$ for every minimizer.

\begin{figure}[ht]
\centering
\begin{tikzpicture}[
  every node/.style={font=\small},
  m/.style={circle,fill=black,inner sep=0pt,minimum size=5.5pt},
  zv/.style={circle,draw=black!50,fill=white,inner sep=0pt,minimum size=4pt}]
\fill[black!7,rounded corners=4pt] (-3.510,-1.200) -- (-4.740,-3.500) -- (-2.280,-3.500) -- cycle;
\draw[black!45] (0,0) -- (-3.510,-1.600);
\draw[black,thick,-{Stealth[length=4pt]}] (-3.510,-1.600) -- (-4.290,-3.200);
\draw[black,thick,-{Stealth[length=4pt]}] (-3.510,-1.600) -- (-3.510,-3.200);
\draw[black,thick,-{Stealth[length=4pt]}] (-3.510,-1.600) -- (-2.730,-3.200);
\draw[black!45] (0,0) -- (-1.170,-1.600);
\draw[black!45] (-1.170,-1.600) -- (-1.950,-3.200);
\draw[black!45] (-1.170,-1.600) -- (-1.170,-3.200);
\draw[black!45] (-1.170,-1.600) -- (-0.390,-3.200);
\draw[black!45] (0,0) -- (1.170,-1.600);
\draw[black!45] (1.170,-1.600) -- (0.390,-3.200);
\draw[black!45] (1.170,-1.600) -- (1.170,-3.200);
\draw[black!45] (1.170,-1.600) -- (1.950,-3.200);
\draw[black!45] (0,0) -- (3.510,-1.600);
\draw[black!45] (3.510,-1.600) -- (2.730,-3.200);
\draw[black!45] (3.510,-1.600) -- (3.510,-3.200);
\draw[black!45] (3.510,-1.600) -- (4.290,-3.200);
\node[zv,label={above:$x_0$}] at (0,0) {};
\node[m,label={left:$a_1$}] at (-3.510,-1.600) {};
\node[m] at (-4.290,-3.200) {};
\node[m] at (-3.510,-3.200) {};
\node[m] at (-2.730,-3.200) {};
\node[zv,label={left:$a_{2}$}] at (-1.170,-1.600) {};
\node[zv] at (-1.950,-3.200) {};
\node[zv] at (-1.170,-3.200) {};
\node[zv] at (-0.390,-3.200) {};
\node[zv,label={right:$a_{3}$}] at (1.170,-1.600) {};
\node[zv] at (0.390,-3.200) {};
\node[zv] at (1.170,-3.200) {};
\node[zv] at (1.950,-3.200) {};
\node[zv,label={right:$a_{4}$}] at (3.510,-1.600) {};
\node[zv] at (2.730,-3.200) {};
\node[zv] at (3.510,-3.200) {};
\node[zv] at (4.290,-3.200) {};
\node[below=1pt,font=\footnotesize] at (-4.290,-3.200) {$y_{11}$};
\node[below=1pt,font=\footnotesize] at (-2.730,-3.200) {$y_{1,d-1}$};
\node[anchor=east,align=right,font=\footnotesize] at (-4.260,-1.550) {$\nu(a_1)=p_1=\lambda$};
\draw[decorate,decoration={brace,amplitude=4pt,mirror}] (-4.490,-3.650) -- (-2.530,-3.650) node[midway,below=5pt,font=\footnotesize,align=center] {$\nu(y_{1j})=Q/(d-1)$\\[1pt] $q_1=Q$};
\draw[decorate,decoration={brace,amplitude=4pt,mirror}] (-2.150,-3.650) -- (4.490,-3.650) node[midway,below=5pt,font=\footnotesize,align=center] {$\nu=0$ on the other branches,\\[1pt] so $p_i=q_i=0$ for $i\ge2$};
\node[anchor=west,black!60] at (4.890,0.000) {$V_0$};
\node[anchor=west,black!60] at (4.890,-1.600) {$V_1$};
\node[anchor=west,black!60] at (4.890,-3.200) {$V_2$};
\node[font=\footnotesize] at (-4.230,-2.450) {$f_1$};
\end{tikzpicture}
\caption{The sources in the proof of Lemma \ref{L:weissfirststep} for $d=4$. Each $a_i\in V_1$ carries the mass $p_i=\nu(a_i)$, its children carry the total mass $q_i$, and $f_i$ is the mean flux across the edges joining $a_i$ to its children. The source in part (b) is concentrated on the branch $T(a_1)\cap B_2$ (shaded), and the filled vertices carry positive mass. For this source, $p^\perp$, $q^\perp$ and $f^\perp$ are multiples of the same vector $e$, and $J_\theta(1)=(\alpha\gamma-\beta^2)/\alpha<0$ when $\theta>\theta_d$.}
\label{fig:branch}
\end{figure}
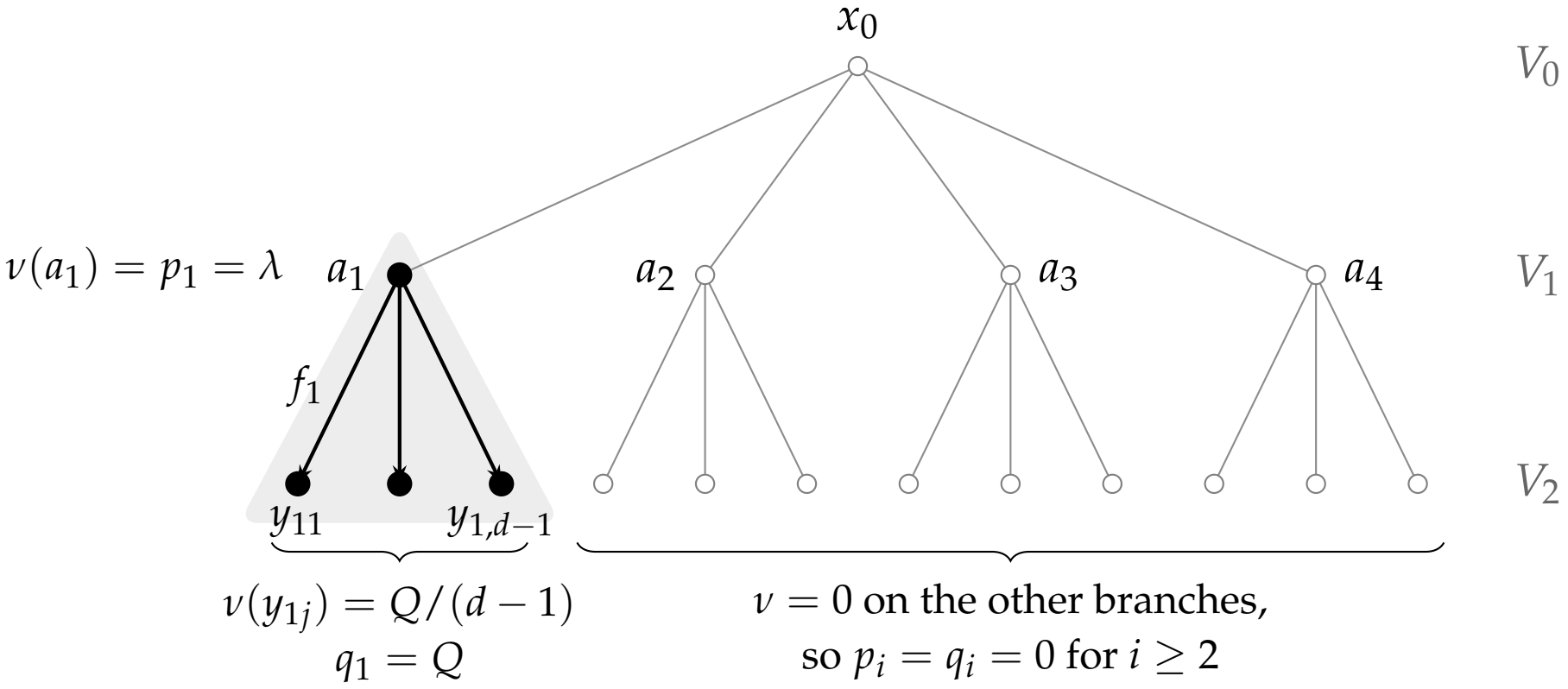

\begin{lemma}\label{L:weissfirststep}
Let $d\ge 3$, and let $\theta_d$ be as in \eqref{thetad}.
\begin{enumerate}
\item[(a)] If $0<\theta\le\theta_d$, then $W_\theta(2)\ge W_\theta(1)$ for every minimizer.
\item[(b)] If $\theta>\theta_d$, then there is a finitely supported obstacle $\phi\ge0$ whose minimizer satisfies $W_\theta(2)<W_\theta(1)$.
\end{enumerate}
\end{lemma}

\begin{proof}
By Lemma \ref{L:balayage}, we may assume that $u=G\nu$,
where $\nu\ge0$ is supported on $B_2$. Moreover, by the
construction in the proof of Theorem \ref{T:contact},
every such $u$ is the minimizer corresponding to the
obstacle $\phi=u\mathbf1_{\{\nu>0\}}$.

Index the vertices of $V_1$ by $a_1,\ldots,a_d$ and, for each
$1\le i\le d$, the children of $a_i$ by $y_{ij}$, $1\le j\le d-1$.
Write
\[
 p_i=\nu(a_i),\quad q_i=\sum_{j=1}^{d-1}\nu(y_{ij}),\quad
 M=\sum_{x\in B_1}\nu(x),\quad Q=\sum_{i=1}^d q_i
\]
(see Figure \ref{fig:branch}), and let
\[
 \bar u_i=\frac{1}{d-1}\sum_{j=1}^{d-1}u(y_{ij}),\qquad f_i=u(a_i)-\bar u_i,
\]
so that $f_i$ is the mean flux across the edges joining $a_i$ to its children.
Since $\nu$ is supported on $B_2$, \eqref{eq:green-descendant} gives $(d-1)u(y_{ij})-u(a_i)=\nu(y_{ij})$, and therefore
\[
 \bar u_i=\frac{u(a_i)}{d-1}+\frac{q_i}{(d-1)^2}.
\]
Moreover, using $\Delta u(a_i)=p_i$ and \eqref{eq:outward-flux}, we obtain $
 u(a_i)=u(x_0)+p_i-(d-1)f_i$ and $\sum_{i=1}^d f_i=\frac{M}{d-1}.$ Combining these, we get
\begin{equation}\label{eq:first-flux}
 f_i=\frac{d-2}{(d-1)^2}\big(u(x_0)+p_i\big)-\frac{q_i}{(d-1)^3},\qquad
 \sum_{i=1}^d u(a_i)=\frac{1}{d-2}\left(M+\frac{Q}{d-1}\right).
\end{equation}

Write $u(y_{ij})=\bar u_i+(u(y_{ij})-\bar u_i)$. Using that $\sum_{j=1}^{d-1}(u(y_{ij})-\bar u_i)=0$, \eqref{weissincrement} leads to
\begin{equation}\label{Iishard}
 J_\theta(1)=\big((d-1)^2-\theta\big)\sum_{i=1}^d f_i^2
 +2\theta\sum_{i=1}^d u(a_i)f_i+\Big(d-1-\frac{\theta}{d-1}\Big)
 \sum_{i=1}^d\sum_{j=1}^{d-1}\big(u(y_{ij})-\bar u_i\big)^2.
\end{equation}
We now separate the contribution of the total outward flux from that of
its distribution among the branches. 
If $0<\theta\le(d-1)^2$, the last term in \eqref{Iishard} is nonnegative, and
\eqref{eq:weiss-orthogonal} gives
\begin{equation}\label{yeapIishard}
 J_\theta(1)\ge d\big((d-1)^2-\theta\big)\bar f^2
 +2d\theta\,\overline{u(a)}\,\bar f+\big((d-1)^2-\theta\big)\|f^\perp\|_2^2
 +2\theta\langle u(a)^\perp,f^\perp\rangle.
\end{equation}
Notice that $u(a)^\perp=p^\perp-(d-1)f^\perp$ and $(d-1)^2-\theta-2(d-1)\theta=(2d-1)(\Theta_d-\theta)$. Using these identities, $\bar f=\frac{M}{d(d-1)}$ and \eqref{eq:first-flux} in \eqref{yeapIishard}, we obtain
\begin{equation}\label{weiss-first-decomposition}
 J_\theta(1)\ge\left(\frac1d+\frac{\theta}{(d-2)(d-1)^2}\right)M^2+\frac{2\theta MQ}{d(d-2)(d-1)^2}
 +(2d-1)(\Theta_d-\theta)\|f^\perp\|_2^2+2\theta\langle p^\perp,f^\perp\rangle.
\end{equation}
If $\nu$ is constant on the
children of each $a_i$, then the identity
$\nu(y_{ij})=(d-1)u(y_{ij})-u(a_i)$ implies that
$u(y_{ij})=\bar u_i$ for all $1\le i\le d$ and $1\le j\le d-1$.
Consequently, for such sources the two sides of
\eqref{weiss-first-decomposition} are equal for every $\theta>0$,
including $\theta>(d-1)^2$.

To estimate the mean-zero terms in \eqref{weiss-first-decomposition},
we reduce them to a quadratic form in two variables. By \eqref{eq:first-flux},
\[
 f^\perp=\frac{d-2}{(d-1)^2}\,p^\perp-\frac{1}{(d-1)^3}\,q^\perp.
\]
For the lower bound that follows, assume that $\theta\le\Theta_d$, and let $\kappa=\sqrt{\frac{d-1}{d}}$. If $p^\perp=0$, then \eqref{weiss-first-decomposition} gives
\[
 J_\theta(1)\ge\left(\frac1d+\frac{\theta}{(d-2)(d-1)^2}\right)M^2+\frac{2\theta MQ}{d(d-2)(d-1)^2}+(2d-1)(\Theta_d-\theta)\|f^\perp\|_2^2\ge0.
\]
If $p^\perp\ne0$, the assumption $\theta\le\Theta_d$ allows us to keep only
the orthogonal projection of $f^\perp$ onto the span of $p^\perp$, since by Cauchy-Schwarz, $ \|f^\perp\|_2^2\ge\frac{\langle p^\perp,f^\perp\rangle^2}{\|p^\perp\|_2^2}.$
Let
\[
 \lambda=\frac{\|p^\perp\|_2}{\kappa},\qquad
 v=\frac{\langle p^\perp,f^\perp\rangle}{\kappa^2\lambda},
\]
so that $\|f^\perp\|_2^2\ge\kappa^2v^2$ and $\langle p^\perp,f^\perp\rangle=\kappa^2\lambda v$. For every $z\in[0,\infty)^d$,
\[
 \|z^\perp\|_2^2=\sum_{i=1}^d z_i^2-\frac1d\Big(\sum_{i=1}^d z_i\Big)^2
 \le\kappa^2\Big(\sum_{i=1}^d z_i\Big)^2.
\]
Hence $\lambda\le\sum_{i=1}^d p_i\le M$ and $\|q^\perp\|_2\le\kappa Q$. By Cauchy-Schwarz,
\[
 v=\frac{(d-2)\lambda}{(d-1)^2}-\frac{\langle p^\perp,q^\perp\rangle}{(d-1)^3\kappa^2\lambda}
 \ge\frac{(d-2)\lambda}{(d-1)^2}-\frac{Q}{(d-1)^3},
\]
that is, $Q\ge(d-1)\big((d-2)\lambda-(d-1)^2v\big)$. Since $Q\ge0$ and $M\ge\lambda\ge0$, we have
\[
 MQ\ge\lambda Q\ge(d-1)\lambda\big((d-2)\lambda-(d-1)^2v\big).
\]
Using these inequalities in \eqref{weiss-first-decomposition}, we obtain
\begin{equation}\label{eq:first-reduction}
 J_\theta(1)\ge\alpha\lambda^2+2\beta\lambda v+\gamma v^2,
\end{equation}
where, for any $\theta>0$, we define
\[
 \alpha=\frac1d+\frac{\theta}{(d-2)(d-1)^2}+\frac{2\theta}{d(d-1)},\quad
 \beta=\frac{(d-1)(d-3)\theta}{d(d-2)},\quad
 \gamma=\frac{(d-1)(2d-1)(\Theta_d-\theta)}{d}.
\]
When $p^\perp=0$, set $\lambda=v=0$. In this case,
\eqref{eq:first-reduction} follows from the preceding estimate
for $J_\theta(1)$.

This concludes the reduction under the assumption $\theta\le\Theta_d$.
We now study the quadratic form itself, whose coefficients are
defined for all $\theta>0$. Since $\alpha>0$, completing the square yields
\begin{equation}\label{eq:first-completion}
 \alpha\lambda^2+2\beta\lambda v+\gamma v^2
 =\alpha\left(\lambda+\frac{\beta}{\alpha}v\right)^2
 +\frac{\alpha\gamma-\beta^2}{\alpha}v^2.
\end{equation}
Consequently, the sign of $\alpha\gamma-\beta^2$ determines whether the quadratic form is nonnegative on $\R^2$. A direct computation gives
\[
 \alpha\gamma-\beta^2=\frac{q_d(\theta)}{(d-1)\big((d-1)^2-1\big)^2},
\]
where
\[
 q_d(\theta)=(d-1)^4(d-2)^2+2(d-1)^2(d-2)\theta-\big((d-1)^5+(d-1)^2-1\big)\theta^2.
\]
Notice that $q_d$ is a strictly concave quadratic polynomial with $q_d(0)>0$, and its unique positive root is $\theta_d$ in \eqref{thetad}. At $\theta=\Theta_d$, we have $\gamma=0$, so $\alpha\gamma-\beta^2=-\beta^2\le0$. Consequently,
\begin{equation}\label{eq:thetad-upper-bound}
 \theta_d\le\Theta_d.
\end{equation}

Proof of (a): assume that $0<\theta\le\theta_d$. By \eqref{eq:thetad-upper-bound},
we have $\theta\le\Theta_d$, so \eqref{eq:first-reduction} applies. Moreover,
$q_d(\theta)\ge0$, hence $\alpha\gamma-\beta^2\ge0$, and \eqref{eq:first-completion} gives $J_\theta(1)\ge0$,
as desired.

Proof of (b): assume that $\theta>\theta_d$, so that $\alpha\gamma-\beta^2<0$.
To establish optimality, choose $v=-1$ and $\lambda=\beta/\alpha\ge0$,
so that the first square in \eqref{eq:first-completion}
vanishes (when $d=3$, we have $\beta=0$, and hence $\lambda=0$). Let
\[
 Q=(d-1)\big((d-2)\lambda+(d-1)^2\big)>0,
\]
and define $\nu$ by
\[
 \nu(a_1)=\lambda,\qquad
 \nu(y_{1j})=\frac{Q}{d-1},\quad 1\le j\le d-1,
\]
and $\nu=0$ elsewhere. Then $\nu\ge0$, $M=\lambda$, and $q_1=Q$.
Moreover, letting
\[
 e=\Big(1-\frac1d,-\frac1d,\ldots,-\frac1d\Big),
\]
we have $p^\perp=\lambda e$ and $q^\perp=Qe$, hence, by the choice of $Q$,
\[
 f^\perp=\left(\frac{(d-2)\lambda}{(d-1)^2}-\frac{Q}{(d-1)^3}\right)e=ve.
\]
Since $\|e\|_2^2=\kappa^2$, we obtain
\[
 \|f^\perp\|_2^2=\kappa^2v^2,\qquad
 \langle p^\perp,f^\perp\rangle=\kappa^2\lambda v.
\]
As $\nu$ is constant on the children of each $a_i$, the two sides of
\eqref{weiss-first-decomposition} are equal for every $\theta>0$. Substituting the values above, we obtain
\[
 J_\theta(1)=\alpha\lambda^2+2\beta\lambda v+\gamma v^2
 =\frac{\alpha\gamma-\beta^2}{\alpha}<0.
\]
Since $u=G\nu$ is the minimizer corresponding to the finitely supported obstacle $\phi=u\,\mathbf1_{\{\nu>0\}}$, the proof is complete.
\end{proof}

\begin{remark}\label{R:weiss-classical-parameter}
Evaluating $q_d$ at $\theta=\frac{d-2}{2}$, we obtain
\[
 q_d\Big(\frac{d-2}{2}\Big)
 =\frac{(d-2)^2}{4}
 \big((d-1)^4(5-d)+3(d-1)^2+1\big).
\]
The right-hand side is positive for $3\le d\le5$. For $d\ge6$,
we have $(d-1)^4(5-d)\le-(d-1)^4$ and
$(d-1)^4>3(d-1)^2+1$, so it is negative. Since $\theta_d$ is the
unique positive root of $q_d$, it follows that
\[
 \theta_d\ge\frac{d-2}{2}
 \quad\text{if and only if}\quad 3\le d\le5.
\]

We illustrate the failure of monotonicity for
$\theta=\frac{d-2}{2}$ in the case $d=6$.
Fix a vertex $a\in V_1$ and consider the measure
$\mu$ given by $\mu(a)=1$, $\mu(y)=12$ for every
child $y$ of $a$, and $\mu=0$ elsewhere.
The potential $u=G\mu$ is the minimizer corresponding
to the finitely supported obstacle
$\phi=u\,\mathbf1_{\{\mu>0\}}$.
A direct computation yields $W_2(1)=-\frac{2197}{240},$ $W_2(2)=-\frac{56269}{6000},$
and consequently, 
\[
 W_2(2)-W_2(1)=-\frac{28}{125}<0.
\]
\end{remark}

For the remaining $J_{\theta}(k)$, we again separate the constant
and mean-zero components of the outward flux. The contribution of
the constant components is estimated by the Harnack
inequality in Theorem \ref{T:regularity}(iii). To estimate the
mean-zero components, we express the flux across an interior edge
in terms of the flux across its descendant edges and the Laplacian
mass between them. This gives a quantitative lower bound for $J_{\theta}(k)$ for $k\ge2$.

\begin{proposition}\label{P:universalweiss}
Let $u$ be the minimizer from Theorem \ref{T:posedness}, let
$k\ge2$, and let
\[
 M=M_{x_0}(k)=\sum_{x\in B_k}\Delta u(x).
\]
If $0<\theta\le \Theta_d$, then
\begin{equation}\label{eq:flux-weiss-bound}
 W_\theta(k+1)-W_\theta(k)\ge\frac{1}{7d}M^2.
\end{equation}
Moreover, when $\theta=\theta_*=\frac{d-2}{2}$,
\begin{equation}\label{eq:universal-bound}
 W_{\theta_*}(k+1)-W_{\theta_*}(k)
 \ge\frac{3d-8}{4d(d-2)}M^2.
\end{equation}
Finally, if $0<\theta\le\Theta_d$, we have
$W_\theta(k+1)=W_\theta(k)$ if and only if
$u=c$ on $B_{k+1}$.
\end{proposition}

\begin{proof}
Let $\mu=\Delta u$. Given $y\in V_{k+1}$, write $ \mathcal{F}(y)=u(p(y))-u(y)$ and $U(y)=u(p(y))$.
All norms and inner products here will be taken on $V_{k+1}$ with respect to the counting measure, and we use the notation for constant
and mean-zero components from \eqref{eq:weiss-orthogonal}.
By \eqref{weissincrement},
\begin{equation}\label{eq:weiss-flux}
 J_\theta(k)
 =\left((d-1)^k-\frac{\theta}{(d-1)^k}\right)\|\mathcal{F}\|_2^2
 +\frac{2\theta}{(d-1)^k}\langle U,\mathcal{F}\rangle.
\end{equation}

We first estimate the contribution of the constant components of
$\mathcal{F}$ and $U$. By \eqref{eq:outward-flux},
\[
 \sum_{y\in V_{k+1}}\mathcal{F}(y)=M.
\]
Moreover, by Theorem \ref{T:regularity}(iii),
$u(y)\ge \frac{u(p(y))}{d-1}$ for every $y\in V_{k+1}$ (which also holds
if $u\equiv0$). Consequently,
\[
 \mathcal{F}(y)\le\frac{d-2}{d-1}U(y),\qquad
 \sum_{y\in V_{k+1}}U(y)\ge\frac{(d-1)M}{d-2}.
\]
Since $|V_{k+1}|=d(d-1)^k$, it follows that
\[
 \overline{\mathcal{F}}=\frac{M}{d(d-1)^k},\qquad
 \bar U\ge\frac{M}{d(d-2)(d-1)^{k-1}}.
\]
Using that $M\ge0$ and $\theta>0$, we then obtain
\begin{equation}\label{eq:flux-constant}
 d(d-1)^k\left(
 \left((d-1)^k-\frac{\theta}{(d-1)^k}\right)\overline{\mathcal{F}}^2
 +\frac{2\theta}{(d-1)^k}\bar U\overline{\mathcal{F}}
 \right)
 \ge\left(\frac1d+\frac{\theta}{(d-2)(d-1)^{2k}}\right)M^2.
\end{equation}

We next estimate the mean-zero components. To relate $U^\perp$
to $\mathcal{F}^\perp$, we first express $U$ in terms of the flux at level
$k+1$ and the mass $\mu$ on $B_k$. For $y\in V_{k+1}$ and $1\le j\le k$, define
\[
 (\mathcal{T}_jf)(y)=\sum_{z\in T(a_j(y))\cap V_{k+1}}f(z),
 \qquad
 R(y)=\sum_{j=1}^k\sum_{z\in T(a_j(y))\cap B_k}\mu(z).
\]
Summing $\Delta u$ over $T(a_j(y))\cap B_k$ yields
\begin{equation}\label{eq:descendant-flux}
 u(p(a_j(y)))-u(a_j(y))
 =(\mathcal{T}_j\mathcal{F})(y)-\sum_{z\in T(a_j(y))\cap B_k}\mu(z).
\end{equation}
Summing these equalities along the path from $x_0$ to $p(y)$,
we obtain
\begin{equation}\label{eq:flux-path}
 U(y)=u(x_0)-\sum_{j=1}^k(\mathcal{T}_j\mathcal{F})(y)+R(y).
\end{equation}
See Figure \ref{fig:flux}. 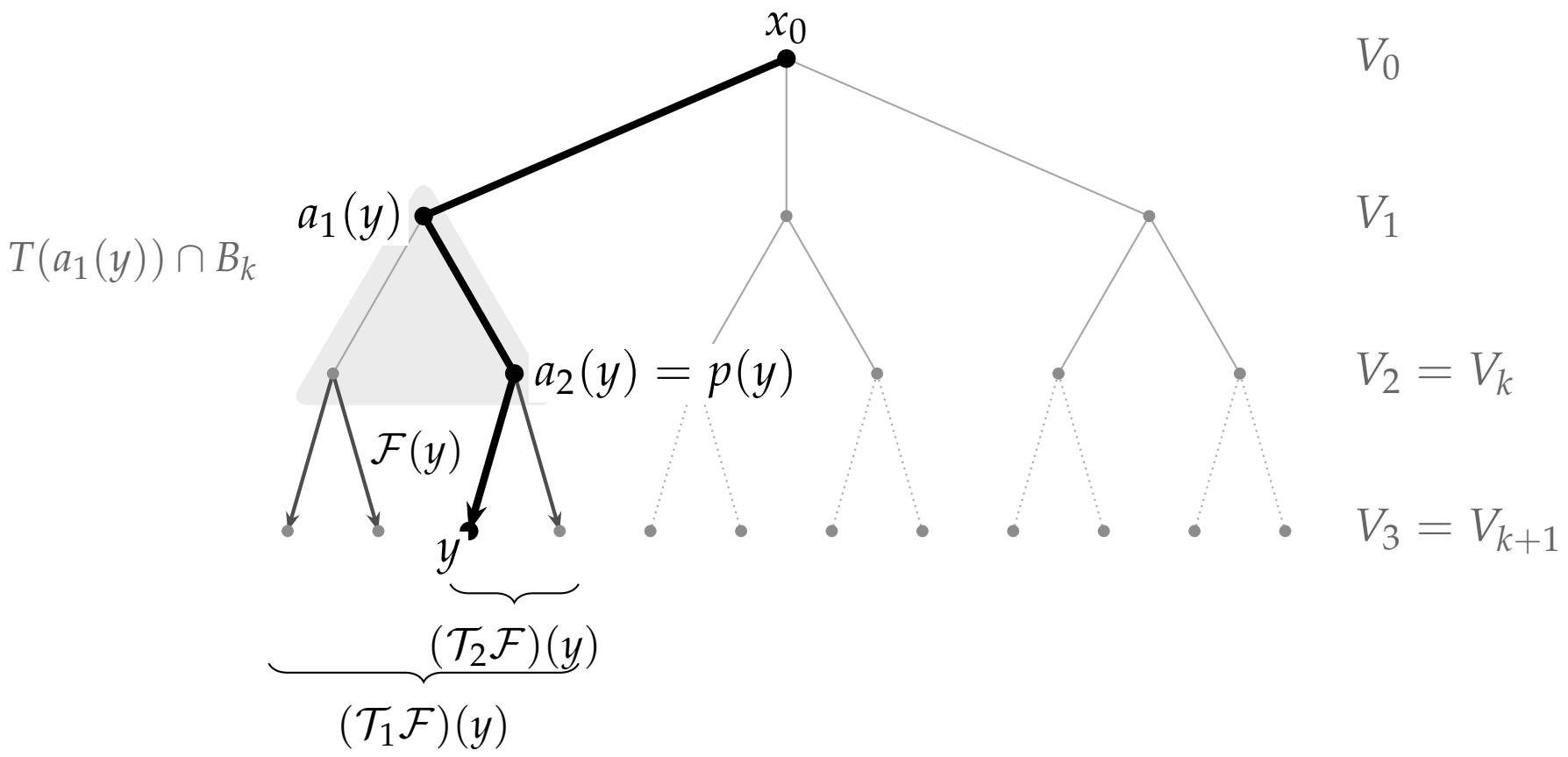
\begin{figure}[ht]
\centering
\begin{tikzpicture}[scale=0.95,
  v/.style={circle,fill=black!45,inner sep=0pt,minimum size=2.6pt},
  hv/.style={circle,fill=black,inner sep=0pt,minimum size=4pt},
  every node/.style={font=\small}]
\fill[black!8,rounded corners=4pt] (-2.880,-0.930) -- (-3.950,-2.750) -- (-1.810,-2.750) -- cycle;
\node[anchor=west,black!60] at (4.360,0.000) {$V_0$};
\node[anchor=west,black!60] at (4.360,-1.250) {$V_1$};
\node[anchor=west,black!60] at (4.360,-2.500) {$V_2=V_k$};
\node[anchor=west,black!60] at (4.360,-3.750) {$V_3=V_{k+1}$};
\draw[black!35] (0.000,0.000) -- (-2.880,-1.250);
\draw[black!35] (0.000,0.000) -- (0.000,-1.250);
\draw[black!35] (0.000,0.000) -- (2.880,-1.250);
\draw[black!35] (-2.880,-1.250) -- (-3.600,-2.500);
\draw[black!35] (-2.880,-1.250) -- (-2.160,-2.500);
\draw[black!35] (0.000,-1.250) -- (-0.720,-2.500);
\draw[black!35] (0.000,-1.250) -- (0.720,-2.500);
\draw[black!35] (2.880,-1.250) -- (2.160,-2.500);
\draw[black!35] (2.880,-1.250) -- (3.600,-2.500);
\draw[black!35,densely dotted] (-3.600,-2.500) -- (-3.960,-3.750);
\draw[black!35,densely dotted] (-3.600,-2.500) -- (-3.240,-3.750);
\draw[black!35,densely dotted] (-2.160,-2.500) -- (-2.520,-3.750);
\draw[black!35,densely dotted] (-2.160,-2.500) -- (-1.800,-3.750);
\draw[black!35,densely dotted] (-0.720,-2.500) -- (-1.080,-3.750);
\draw[black!35,densely dotted] (-0.720,-2.500) -- (-0.360,-3.750);
\draw[black!35,densely dotted] (0.720,-2.500) -- (0.360,-3.750);
\draw[black!35,densely dotted] (0.720,-2.500) -- (1.080,-3.750);
\draw[black!35,densely dotted] (2.160,-2.500) -- (1.800,-3.750);
\draw[black!35,densely dotted] (2.160,-2.500) -- (2.520,-3.750);
\draw[black!35,densely dotted] (3.600,-2.500) -- (3.240,-3.750);
\draw[black!35,densely dotted] (3.600,-2.500) -- (3.960,-3.750);
\draw[black!70,thick,-{Stealth[length=4pt]}] (-3.600,-2.500) -- (-3.960,-3.750);
\draw[black!70,thick,-{Stealth[length=4pt]}] (-3.600,-2.500) -- (-3.240,-3.750);
\draw[black!70,thick,-{Stealth[length=4pt]}] (-2.160,-2.500) -- (-2.520,-3.750);
\draw[black!70,thick,-{Stealth[length=4pt]}] (-2.160,-2.500) -- (-1.800,-3.750);
\draw[line width=1.6pt] (0.000,0.000) -- (-2.880,-1.250) -- (-2.160,-2.500);
\draw[line width=1.6pt,-{Stealth[length=6pt]}] (-2.160,-2.500) -- (-2.520,-3.750);
\node[v] at (-3.960,-3.750) {};
\node[v] at (-3.240,-3.750) {};
\node[v] at (-2.520,-3.750) {};
\node[v] at (-1.800,-3.750) {};
\node[v] at (-1.080,-3.750) {};
\node[v] at (-0.360,-3.750) {};
\node[v] at (0.360,-3.750) {};
\node[v] at (1.080,-3.750) {};
\node[v] at (1.800,-3.750) {};
\node[v] at (2.520,-3.750) {};
\node[v] at (3.240,-3.750) {};
\node[v] at (3.960,-3.750) {};
\node[v] at (-3.600,-2.500) {};
\node[v] at (-2.160,-2.500) {};
\node[v] at (-0.720,-2.500) {};
\node[v] at (0.720,-2.500) {};
\node[v] at (2.160,-2.500) {};
\node[v] at (3.600,-2.500) {};
\node[v] at (-2.880,-1.250) {};
\node[v] at (0.000,-1.250) {};
\node[v] at (2.880,-1.250) {};
\node[v] at (0.000,0.000) {};
\node[hv] at (0.000,0.000) {};
\node[hv] at (-2.880,-1.250) {};
\node[hv] at (-2.160,-2.500) {};
\node[hv] at (-2.520,-3.750) {};
\node[above=2pt,fill=white,inner sep=1pt] at (0.000,0.000) {$x_0$};
\node[left=3pt,fill=white,inner sep=1pt] at (-2.880,-1.250) {$a_1(y)$};
\node[right=3pt,fill=white,inner sep=1pt] at (-2.160,-2.500) {$a_2(y)=p(y)$};
\node[anchor=north east,fill=white,inner sep=1.5pt] at (-2.520,-3.750) {$y$};
\node[left=2pt,font=\footnotesize] at (-2.340,-3.125) {$\mathcal F(y)$};
\draw[decorate,decoration={brace,amplitude=4pt,mirror}] (-2.670,-4.170) -- (-1.650,-4.170) node[midway,below=5pt,font=\footnotesize] {$(\mathcal T_2\mathcal F)(y)$};
\draw[decorate,decoration={brace,amplitude=4pt,mirror}] (-4.110,-4.800) -- (-1.650,-4.800) node[midway,below=5pt,font=\footnotesize] {$(\mathcal T_1\mathcal F)(y)$};
\node[black!60,font=\footnotesize,anchor=east] at (-4.050,-1.600) {$T(a_1(y))\cap B_k$};
\end{tikzpicture}
\caption{The quantities in the proof of Proposition \ref{P:universalweiss} for $d=3$ and $k=2$. By \eqref{eq:descendant-flux}, the flux $u(p(a_j(y)))-u(a_j(y))$ across the edge entering $a_j(y)$ equals the total flux $(\mathcal T_j\mathcal F)(y)$ through the edges leaving $T(a_j(y))\cap B_k$ (arrows, for $j=1$), minus the Laplacian mass in $T(a_j(y))\cap B_k$ (shaded, for $j=1$). Summing along the path from $x_0$ to $p(y)$ gives \eqref{eq:flux-path}.}
\label{fig:flux}
\end{figure}

For each $1\le j\le k$, the sets $T(x)\cap V_{k+1}$,
$x\in V_j$, form a partition of $V_{k+1}$ into sets of
cardinality $(d-1)^{k+1-j}$. In particular,
\[
 \overline{\mathcal{T}_jf}=(d-1)^{k+1-j}\bar f,\qquad
 (\mathcal{T}_jf)^\perp=\mathcal{T}_j(f^\perp),
\]
and, by Cauchy-Schwarz,
\[
 \langle \mathcal{T}_jf,f\rangle
 =\sum_{x\in V_j}
 \left(\sum_{y\in T(x)\cap V_{k+1}}f(y)\right)^2\le (d-1)^{k+1-j}\|f\|_2^2.
\]
By \eqref{eq:flux-path},
$U^\perp=-\sum_{j=1}^k \mathcal{T}_j(\mathcal{F}^\perp)+R^\perp$. Since
\[
 \sum_{j=1}^k (d-1)^{k+1-j}=\frac{(d-1)((d-1)^k-1)}{d-2},
\]
we have
\[
 \langle U^\perp,\mathcal{F}^\perp\rangle
 =-\sum_{j=1}^k\langle \mathcal{T}_j(\mathcal{F}^\perp),\mathcal{F}^\perp\rangle
 +\langle R^\perp,\mathcal{F}^\perp\rangle\ge-\frac{(d-1)((d-1)^k-1)}{d-2}\|\mathcal{F}^\perp\|_2^2
 +\langle R^\perp,\mathcal{F}^\perp\rangle.
\]
Let
\[
 A_{k,\theta}=(d-1)^k-\frac{2(d-1)\theta}{d-2}
 +\frac{d\theta}{(d-2)(d-1)^k}.
\]
Combining the previous estimate with \eqref{eq:weiss-flux},
\eqref{eq:weiss-orthogonal} and \eqref{eq:flux-constant}, we obtain
\begin{equation}\label{eq:flux-mean-zero}
 J_\theta(k)
 \ge\left(\frac1d+\frac{\theta}{(d-2)(d-1)^{2k}}\right)M^2+A_{k,\theta}\|\mathcal{F}^\perp\|_2^2
 +\frac{2\theta}{(d-1)^k}\langle R^\perp,\mathcal{F}^\perp\rangle.
\end{equation}

We will control the mixed term in \eqref{eq:flux-mean-zero} by completing the square, which requires $A_{k,\theta}>0$ and a bound for $\|R^\perp\|_2$ in terms of $M$. We start with the latter. Let $z\in B_k$ and $1\le j\le k$. Then $z\in T(a_j(y))$ if and only if $j\le|z|$ and $y\in T(a_j(z))$, where $|z|=d(x_0,z)$. Exchanging the order of summation in the definition of $R$, we obtain
\[
 R=\sum_{z\in B_k}\mu(z)\sum_{j=1}^{|z|}\mathbf1_{T(a_j(z))\cap V_{k+1}}.
\]
For fixed $z$, the sets $T(a_j(z))\cap V_{k+1}$, $1\le j\le|z|$, are nested and decreasing in $j$, and have cardinality $(d-1)^{k+1-j}$. Hence each $y\in V_{k+1}$ belongs to the first $m(y)$ of these sets and to no others, for some $0\le m(y)\le|z|$. Using $m(y)^2=\sum_{j=1}^{m(y)}(2j-1)$, we obtain
\[
 \Big\|\sum_{j=1}^{|z|}\mathbf1_{T(a_j(z))\cap V_{k+1}}\Big\|_2^2
 =\sum_{j=1}^{|z|}(2j-1)(d-1)^{k+1-j}\le L_k,\qquad
 L_k=\sum_{j=1}^k(2j-1)(d-1)^{k+1-j}.
\]
Since $\mu\ge0$, the triangle inequality gives
\begin{equation}\label{eq:flux-R-bound}
 \|R^\perp\|_2\le\|R\|_2
 \le\sqrt{L_k}\,M.
\end{equation}

We now establish two estimates for the coefficients $A_{k,\theta}$
and $L_k$, which will give a lower bound uniform in $k$. For each $k\ge2$, $A_{k,\theta}$ is decreasing in $\theta$, since
\[
 -\frac{2(d-1)}{d-2}+\frac{d}{(d-2)(d-1)^k}<0.
\]
Moreover, for $0<\theta\le\Theta_d$, we have $ \frac{d\theta}{d-2}\le (d-1)^2.$
Consequently, for every $k\ge2$,
\begin{align*}
 A_{k+1,\theta}-A_{k,\theta}
 &=(d-2)(d-1)^k-\frac{d\theta}{(d-1)^{k+1}}=\frac{d-2}{(d-1)^{k+1}}
 \left((d-1)^{2k+1}-\frac{d\theta}{d-2}\right)\\
 &\ge\frac{d-2}{(d-1)^{k+1}}\left((d-1)^{2k+1}-(d-1)^2\right)>0.
\end{align*}
Thus, $A_{k,\theta}$ is increasing in $k$ and decreasing in
$\theta$, and hence
\begin{equation}\label{eq:flux-A-bound}
 \frac{A_{k,\theta}}{(d-1)^2}
 \ge\frac{A_{2,\Theta_d}}{(d-1)^2}
 =1-\frac{2+\frac{2}{d-1}+\frac{1}{(d-1)^2}}{2d-1}\ge\frac7{20},
\end{equation}
where the last inequality follows from $d\ge3$.
In particular, $A_{k,\theta}>0$. On the other hand, by the definition of $L_k$,
\[
 L_2=(d-1)(d+2),\qquad L_{k+1}=(d-1)L_k+(2k+1)(d-1).
\]
Since $L_k\ge(2k-1)(d-1)$, $d\ge3$, and $k\ge2$, we have
\[
 (2k+1)(d-1)\le2L_k\le (d-1)(d-2)L_k.
\]
Thus $L_{k+1}\le (d-1)^2L_k$ and, consequently,
\begin{equation}\label{eq:flux-C-bound}
 \frac{L_k}{(d-1)^{2k}}\le\frac{L_2}{(d-1)^4}=\frac{d+2}{(d-1)^3}.
\end{equation}

Returning to \eqref{eq:flux-mean-zero} and completing the square,
we obtain
\begin{align*}
 J_\theta(k)
 &\ge\left(\frac1d+\frac{\theta}{(d-2)(d-1)^{2k}}\right)M^2+A_{k,\theta}
 \left\|\mathcal{F}^\perp+\frac{\theta}{(d-1)^kA_{k,\theta}}R^\perp\right\|_2^2
 -\frac{\theta^2}{(d-1)^{2k}A_{k,\theta}}\|R^\perp\|_2^2,
\end{align*}
and therefore, by \eqref{eq:flux-R-bound},
\begin{equation}\label{eq:flux-sharp-bound}
 J_\theta(k)\ge\left(\frac1d+\frac{\theta}{(d-2)(d-1)^{2k}}
 -\frac{\theta^2 L_k}{(d-1)^{2k}A_{k,\theta}}\right)M^2.
\end{equation}
To prove \eqref{eq:flux-weiss-bound}, observe that
\eqref{eq:flux-A-bound} and \eqref{eq:flux-C-bound}, together with
$\theta\le\Theta_d$ and $d\ge3$, give
\[
 \frac{d\theta^2L_k}{(d-1)^{2k}A_{k,\theta}}
 \le\frac{20}{7}\frac{d}{d-1}\frac{d+2}{(2d-1)^2}
 \le\frac67,
\]
so the coefficient in \eqref{eq:flux-sharp-bound} is at least $\frac1d-\frac{6}{7d}=\frac{1}{7d}$.

For the parameter $\theta_*$, we use a separate estimate. Since
$\theta_*\le\Theta_d$, \eqref{eq:flux-sharp-bound} applies. Moreover,
\[
 A_{k,\theta_*}=(d-1)^k-(d-1)+\frac{d}{2(d-1)^k}\ge (d-1)(d-2).
\]
Using \eqref{eq:flux-C-bound}, we obtain
\[
 \frac{\theta_*^2L_k}{(d-1)^{2k}A_{k,\theta_*}}
 \le\frac{(d-2)(d+2)}{4(d-1)^4}
 \le\frac1{2(d-1)^2}\le\frac1{4(d-2)}.
\]
Consequently, by \eqref{eq:flux-sharp-bound},
\[
 J_{\theta_*}(k)
 \ge\left(\frac1d-\frac1{4(d-2)}\right)M^2
 =\frac{3d-8}{4d(d-2)}M^2,
\]
proving \eqref{eq:universal-bound}.

To characterize the vanishing of $J_\theta(k)$, assume that
$J_\theta(k)=0$ for some
$0<\theta\le\Theta_d$. By \eqref{eq:flux-weiss-bound}, $M=0$.
Since $\mu\ge0$, it follows that $\mu=0$ on $B_k$, and hence
$R=0$. Returning to \eqref{eq:flux-mean-zero}, we obtain
\[
 0=J_\theta(k)\ge A_{k,\theta}\|\mathcal{F}^\perp\|_2^2.
\]
Since $A_{k,\theta}>0$ and $\overline{\mathcal{F}}=0$, we conclude that $\mathcal{F}=0$.
In particular, by \eqref{eq:descendant-flux}, for every $x\in V_j$,
$1\le j\le k$,
\[
 u(p(x))-u(x)
 =\sum_{y\in T(x)\cap V_{k+1}}\mathcal{F}(y)
 -\sum_{z\in T(x)\cap B_k}\mu(z)=0.
\]
Together with $\mathcal{F}=0$, this shows that the flux across every edge
with both endpoints in $B_{k+1}$ vanishes, and
therefore $u$ is constant on $B_{k+1}$. Conversely, if $u$ is constant on $B_{k+1}$, then $D(k)=0$ and $N(k)=0$, so $J_\theta(k)=0$ by \eqref{weissincrement}.
\end{proof}

We are now in a position to prove Theorem \ref{T:weiss}. 

\begin{proof}[Proof of Theorem \ref{T:weiss}]
Part (i) follows from Lemma \ref{L:weissfirststep},
and part (ii) from Proposition \ref{P:universalweiss}.
The last assertion in (ii) follows by observing that
\[
 \theta_*=\frac{d-2}{2}\le\Theta_d.
\]

To prove (iii), recall that, by Lemma \ref{L:weissfirststep},
\[
 \theta_d\le\Theta_d.
\]
Thus, for $0<\theta\le\theta_d$, Proposition
\ref{P:universalweiss} gives
$W_\theta(k+1)\ge W_\theta(k)$ for every $k\ge2$.
Together with (i), this establishes the monotonicity
of $W_\theta$ for $k\ge1$. The optimality of the range
$0<\theta\le\theta_d$ follows from part (i), since for
every $\theta>\theta_d$ there exists a finitely supported
obstacle whose minimizer satisfies
$W_\theta(2)<W_\theta(1)$.

Finally, by Remark \ref{R:weiss-classical-parameter}, we have
$\theta_d\ge\theta_*$ if and only if $3\le d\le5$.
Part (iv) therefore follows from (iii), with the finitely supported
counterexamples in Lemma \ref{L:weissfirststep}(b) when $d\ge6$.
\end{proof}

\section{Quantitative estimates and asymptotic behavior}\label{S:quantitative}
In this section, we use the quantitative Weiss estimate to
control the Laplacian mass in $B_k$ and the distance of the
minimizer to a function that is harmonic on $B_k$.
Additionally, we characterize the asymptotic growth
of the Weiss energies in terms of the rescaled values of the
minimizer along the ends of the tree.

Throughout this section, $u$ is the minimizer from Theorem
\ref{T:posedness}, $\mu=\Delta u$, and $\theta_*=\frac{d-2}{2}$.
As before, for $z\in V$ and $k\ge0$, we write
$M_z(k)=\sum_{x\in B_k(z)}\mu(x).$ 
Since $\mu\ge0$, $M_z(k)$ is nondecreasing in $k$. We omit the
subscript $z$ from $D_z$, $H_z$ and $N_z$ when $z=x_0$, and write
$J_\theta(k)=J_\theta(k,u)$ as in \eqref{weissincrement}.

The following corollary shows that a small Weiss increment forces
the minimizer to be close, both in $H$ and uniformly on $V$, to a
function that is harmonic on $B_k$. The idea is to remove the
Green potential of the Laplacian mass in $B_k$.

\begin{corollary}\label{C:weiss-rigidity}
Let $k\ge2$ and let $\delta_d=\frac{3d-8}{4d(d-2)}.$
Then
\begin{equation}\label{eq:strict-weiss}
 M_{x_0}(k)\le\sqrt{\frac{J_{\theta_*}(k)}{\delta_d}}.
\end{equation}
Moreover, there exists $0\le h_k\in H$ with $\Delta h_k=0$ on $B_k$ such that
\[
 \|u-h_k\|\le\sqrt{\frac{c_dJ_{\theta_*}(k)}{\delta_d}},
 \qquad
 \sup_{x\in V}|u(x)-h_k(x)|
 \le c_d\sqrt{\frac{J_{\theta_*}(k)}{\delta_d}}.
\]
If $u\not\equiv0$, then $J_{\theta_*}(k)>0$ for sufficiently large $k$.
\end{corollary}

\begin{proof}
Notice that the inequality \eqref{eq:strict-weiss} follows from \eqref{eq:universal-bound}. Define $h_k=u-\sum_{y\in B_k}\mu(y)G_y.$
By Theorem \ref{T:riesz}, given $x\in V$, 
$h_k(x)=\sum_{y\in V\setminus B_k}\mu(y)G(x,y)\ge0$.
Moreover, $h_k\in H$ and
$\Delta h_k=\mu\mathbf1_{V\setminus B_k}$, so $\Delta h_k=0$ in $B_k$. Since $\|G_y\|=\sqrt{c_d}$ and
$\sup_{x\in V}G_y(x)=c_d$, we obtain
\[
 \|u-h_k\|\le\sqrt{c_d}M_{x_0}(k),\qquad
 \sup_{x\in V}|u(x)-h_k(x)|\le c_dM_{x_0}(k).
\]
The desired bounds follow from \eqref{eq:strict-weiss}.
Finally, if $u\not\equiv0$, then $\mu\not\equiv0$ by Theorem
\ref{T:riesz}. Thus $M_{x_0}(k)>0$ for all sufficiently large
$k$, and the last claim follows from \eqref{eq:strict-weiss}.
\end{proof}

We next obtain lower bounds for $D_z(k)$ and $H_z(k)$ 
from the outward flux identity \eqref{eq:outward-flux}. 

\begin{proposition}\label{P:sharp-nonvanishing}
Let $z\in V$. Then
\begin{equation}\label{eq:energy-nonvanishing}
\begin{aligned}
 (d-1)^kD_z(k)&\ge\frac{M_z(k)^2}{d}, \ \ \  k\ge0,\\
 (d-1)^kH_z(k)&\ge\frac{d-1}{d(d-2)^2}M_z(k)^2,\ \ \ k\ge1.
\end{aligned}
\end{equation}
Both constants are sharp, and we have equality when $u=cG_z$, for $c>0$.
In particular, if $u\not\equiv0$, then
\[
 \liminf_{k\to\infty}(d-1)^kD_z(k)>0,\qquad
 \liminf_{k\to\infty}(d-1)^kH_z(k)>0.
\]
\end{proposition}

\begin{proof}
Here parents and children are taken with respect to $z$. By \eqref{eq:outward-flux} and Cauchy-Schwarz,
for every $k\ge0$,
\begin{align*}
 M_z(k)^2
 &=\left(\sum_{y\in V_{k+1}^z}(u(p(y))-u(y))\right)^2\le |V_{k+1}^z|\sum_{y\in V_{k+1}^z}(u(p(y))-u(y))^2=d(d-1)^kD_z(k).
\end{align*}
For $k\ge1$, Theorem \ref{T:regularity}(iii) gives
$u(y)\ge \frac{u(p(y))}{d-1}$ for every $y\in V_{k+1}^z$.
We obtain
\begin{align*}
 M_z(k)&\le\frac{d-2}{d-1}\sum_{y\in V_{k+1}^z}u(p(y))=(d-2)\sum_{x\in V_k^z}u(x)\le(d-2)\sqrt{d(d-1)^{k-1}H_z(k)}.
\end{align*}
This proves \eqref{eq:energy-nonvanishing}.

For $u=cG_z$, $c>0$, we have
$u|_{V_k^z}=cc_d(d-1)^{-k}$ for $k\ge0$. We have
\[
 u(y)=\frac{u(p(y))}{d-1},\qquad y\in V\setminus\{z\},
\]
hence both inequalities in \eqref{eq:energy-nonvanishing} are equalities in this case. Finally, if $u\not\equiv0$, then $\mu\not\equiv0$ and there exist $k_0\ge1$ and $m>0$ such that $M_z(k)\ge m$ for every $k\ge k_0$.
\end{proof}

We next use the Green representation to prove upper
bounds of order $(d-1)^{-k}$ for $u$ on $V_k^z$.
When $\mu$ is finitely supported, we obtain
formulas for $H_z(k)$ and $D_z(k)$, and hence for $J_\theta(k)$ when $z=x_0$.
\begin{proposition}\label{P:geometric-decay}
Let $z\in V$ and write
$A_z=\sum_{y\in V}(d-1)^{d(z,y)}\mu(y).$
If $A_z<\infty$, then, for every $k\ge0$ and $x\in V_k^z$,
\begin{equation}\label{eq:pointwise-decay}
 (d-1)^{-k}u(z)\le u(x)\le c_d A_z(d-1)^{-k}.
\end{equation}
Hence if $u\not\equiv0$, there exist $c,C>0$, $k_0\ge1$ (all
depending on $u$, $z$ and $d$) such that for every $k\ge k_0$,
\[
 c(d-1)^{-k}\le H_z(k)\le C(d-1)^{-k},\qquad
 c(d-1)^{-k}\le D_z(k)\le C(d-1)^{-k}.
\]

If, in addition, $\text{supp}\mu\subset B_R(z)$ for some
integer $R\ge1$ (as is the case if $\text{supp}\phi\subset
B_R(z)$), then for every $x\in V_R^z$ and every $y\in V$
such that $d(z,y)=d(z,x)+d(x,y)$, we have
\begin{equation}\label{eq:exact-descendant-decay}
 u(y)=(d-1)^{-d(x,y)}u(x).
\end{equation}
Consequently, for every $k\ge R$,
\begin{equation}\label{eq:exact-sphere-decay}
\begin{aligned}
 H_z(k)&=(d-1)^{-(k-R)}H_z(R),\\
 D_z(k)&=\frac{(d-2)^2}{d-1}(d-1)^{-(k-R)}H_z(R),\\
 N_z(k)&=-\frac{d(d-2)}{d-1}(d-1)^{-(k-R)}H_z(R).
\end{aligned}
\end{equation}
For $z=x_0$ and every $\theta>0$, we have
\begin{equation}\label{eq:weiss-slope}
 \lim_{k\to\infty}\frac{W_\theta(k)}{k}
 =(d-1)^{R-1}(d-2)^2H(R).
\end{equation}
More precisely, for every $k\ge R$,
\begin{equation}\label{eq:weiss-eventual-increments}
 J_\theta(k)=(d-1)^{R-1}H(R)
 \left((d-2)^2+\frac{\theta d(d-2)}{(d-1)^{2k}}\right).
\end{equation}
In particular, if $u\not\equiv0$, the limit in \eqref{eq:weiss-slope}
is positive, $W_\theta$ is eventually strictly increasing and strictly
concave, and its increments converge geometrically to this limit.
\end{proposition}

\begin{proof}
The lower bound in \eqref{eq:pointwise-decay} follows from Theorem
\ref{T:regularity}(iii). Given $x\in V_k^z$, we have $d(x,y)\ge k-d(z,y)$ for every $y\in V$. Hence, by Theorem
\ref{T:riesz},
\begin{align*}
 u(x)&=c_d\sum_{y\in V}(d-1)^{-d(x,y)}\mu(y)\le c_d(d-1)^{-k}\sum_{y\in V}(d-1)^{d(z,y)}\mu(y)=c_d A_z(d-1)^{-k}.
\end{align*}
Since $u\ge0$, the upper bound in \eqref{eq:pointwise-decay} and
the cardinalities of $V_k^z$ and $V_{k+1}^z$ give, for $k\ge1$,
\[
 H_z(k)\le\frac{d}{d-1}(c_d A_z)^2(d-1)^{-k},\qquad
 D_z(k)\le d(c_d A_z)^2(d-1)^{-k}.
\]
The corresponding lower bounds follow from Proposition
\ref{P:sharp-nonvanishing}.

Assume now that $\text{supp}\mu\subset B_R(z)$. If
$x\in V_R^z$ and $y$ is a descendant of $x$, then
\[
 d(y,w)=d(y,x)+d(x,w),\qquad w\in B_R(z).
\]
Consequently, by the Green representation,
\begin{align*}
 u(y)&=c_d\sum_{w\in B_R(z)}(d-1)^{-d(y,w)}\mu(w)\\
 &=(d-1)^{-d(x,y)}c_d\sum_{w\in B_R(z)}(d-1)^{-d(x,w)}\mu(w)\\
 &=(d-1)^{-d(x,y)}u(x),
\end{align*}
which proves \eqref{eq:exact-descendant-decay}. In particular, for
$k\ge R$, each $x\in V_k^z$ has $d-1$ children, all with value $\frac{u(x)}{d-1}$. Hence
\[
 H_z(k+1)=\frac{H_z(k)}{d-1},\qquad
 D_z(k)=\frac{(d-2)^2}{d-1}H_z(k).
\]
Iterating the first identity and using the definition of $N_z(k)$
yield \eqref{eq:exact-sphere-decay}.

When $z=x_0$, substituting \eqref{eq:exact-sphere-decay} into
\eqref{weissincrement} gives \eqref{eq:weiss-eventual-increments}.
Since
\[
 W_\theta(k)=W_\theta(R)+\sum_{j=R}^{k-1}J_\theta(j),\qquad k>R,
\]
taking Ces\`aro means yields \eqref{eq:weiss-slope}. If
$u\not\equiv0$, then $H(R)>0$ by Theorem \ref{T:riesz}. Therefore \eqref{eq:weiss-eventual-increments} also gives strict positivity
and strict decrease of $J_\theta(k)$ for $k\ge R$, with geometric convergence to the limit in \eqref{eq:weiss-slope}.
\end{proof}

\begin{remark}\label{R:no-universal-decay}
In the absence of a localization assumption on $\mu$, an exponential
upper bound for the decay of the minimizer need not hold. Indeed,
let $(v_n)_{n\ge0}$ be a geodesic ray starting at $x_0$ and define
\[
 \mu=\sum_{n=1}^{\infty}\frac{1}{n^2}\mathbf1_{\{v_n\}},\qquad
 u=\sum_{n=1}^{\infty}\frac{1}{n^2}G_{v_n},\qquad
 S=\{v_n:n\ge1\},\qquad \phi=u\mathbf1_S.
\]
Since $\|G_{v_n}\|=\sqrt{c_d}$ for every $n\ge1$ and
$\sum_{n=1}^{\infty}n^{-2}<\infty$, the series defining $u$ converges
in $H$. By Proposition \ref{P:hardy}, $u\in\ell^2(V)$, and therefore
$\phi\in\ell^2(V)\subset H$ by Remark \ref{R:ell2}. Theorem \ref{T:posedness} implies
that $u$ is the minimizer corresponding to $\phi$. However,
\[
 u(v_n)\ge c_d\mu(v_n)=\frac{c_d}{n^2},\qquad n\ge1.
\]
Since $v_n\in V_n$, this excludes an estimate of the form $\sup_{x\in V_k}u(x)=O((d-1)^{-\alpha k})$ for any $\alpha>0$, so exponential decay might not hold, even for a minimizer with finite total Laplacian mass.
\end{remark}

\begin{figure}[ht]
\centering
\begin{tikzpicture}[scale=0.95,
  v/.style={circle,fill=black!45,inner sep=0pt,minimum size=2.6pt},
  hv/.style={circle,fill=black,inner sep=0pt,minimum size=4pt},
  every node/.style={font=\small}]
\fill[black!7,rounded corners=3pt] (-0.720,-1.800) -- (-1.510,-5.050) -- (0.070,-5.050) -- cycle;
\node[black!60] at (-0.420,-4.750) {$T(x)$};
\draw[black!35] (0.000,0.000) -- (-2.880,-1.050);
\draw[black!35] (0.000,0.000) -- (0.000,-1.050);
\draw[black!35] (0.000,0.000) -- (2.880,-1.050);
\draw[black!35] (-2.880,-1.050) -- (-3.600,-2.100);
\draw[black!35] (-2.880,-1.050) -- (-2.160,-2.100);
\draw[black!35] (0.000,-1.050) -- (-0.720,-2.100);
\draw[black!35] (0.000,-1.050) -- (0.720,-2.100);
\draw[black!35] (2.880,-1.050) -- (2.160,-2.100);
\draw[black!35] (2.880,-1.050) -- (3.600,-2.100);
\draw[black!35] (-3.600,-2.100) -- (-3.960,-3.150);
\draw[black!35] (-3.600,-2.100) -- (-3.240,-3.150);
\draw[black!35] (-2.160,-2.100) -- (-2.520,-3.150);
\draw[black!35] (-2.160,-2.100) -- (-1.800,-3.150);
\draw[black!35] (-0.720,-2.100) -- (-1.080,-3.150);
\draw[black!35] (-0.720,-2.100) -- (-0.360,-3.150);
\draw[black!35] (0.720,-2.100) -- (0.360,-3.150);
\draw[black!35] (0.720,-2.100) -- (1.080,-3.150);
\draw[black!35] (2.160,-2.100) -- (1.800,-3.150);
\draw[black!35] (2.160,-2.100) -- (2.520,-3.150);
\draw[black!35] (3.600,-2.100) -- (3.240,-3.150);
\draw[black!35] (3.600,-2.100) -- (3.960,-3.150);
\draw[black!35] (-3.960,-3.150) -- (-4.140,-4.200);
\draw[black!35] (-3.960,-3.150) -- (-3.780,-4.200);
\draw[black!35] (-3.240,-3.150) -- (-3.420,-4.200);
\draw[black!35] (-3.240,-3.150) -- (-3.060,-4.200);
\draw[black!35] (-2.520,-3.150) -- (-2.700,-4.200);
\draw[black!35] (-2.520,-3.150) -- (-2.340,-4.200);
\draw[black!35] (-1.800,-3.150) -- (-1.980,-4.200);
\draw[black!35] (-1.800,-3.150) -- (-1.620,-4.200);
\draw[black!35] (-1.080,-3.150) -- (-1.260,-4.200);
\draw[black!35] (-1.080,-3.150) -- (-0.900,-4.200);
\draw[black!35] (-0.360,-3.150) -- (-0.540,-4.200);
\draw[black!35] (-0.360,-3.150) -- (-0.180,-4.200);
\draw[black!35] (0.360,-3.150) -- (0.180,-4.200);
\draw[black!35] (0.360,-3.150) -- (0.540,-4.200);
\draw[black!35] (1.080,-3.150) -- (0.900,-4.200);
\draw[black!35] (1.080,-3.150) -- (1.260,-4.200);
\draw[black!35] (1.800,-3.150) -- (1.620,-4.200);
\draw[black!35] (1.800,-3.150) -- (1.980,-4.200);
\draw[black!35] (2.520,-3.150) -- (2.340,-4.200);
\draw[black!35] (2.520,-3.150) -- (2.700,-4.200);
\draw[black!35] (3.240,-3.150) -- (3.060,-4.200);
\draw[black!35] (3.240,-3.150) -- (3.420,-4.200);
\draw[black!35] (3.960,-3.150) -- (3.780,-4.200);
\draw[black!35] (3.960,-3.150) -- (4.140,-4.200);
\draw[black!25,dotted] (-4.140,-4.200) -- (-4.140,-4.650);
\draw[black!25,dotted] (-3.780,-4.200) -- (-3.780,-4.650);
\draw[black!25,dotted] (-3.420,-4.200) -- (-3.420,-4.650);
\draw[black!25,dotted] (-3.060,-4.200) -- (-3.060,-4.650);
\draw[black!25,dotted] (-2.700,-4.200) -- (-2.700,-4.650);
\draw[black!25,dotted] (-2.340,-4.200) -- (-2.340,-4.650);
\draw[black!25,dotted] (-1.980,-4.200) -- (-1.980,-4.650);
\draw[black!25,dotted] (-1.620,-4.200) -- (-1.620,-4.650);
\draw[black!25,dotted] (-1.260,-4.200) -- (-1.260,-4.650);
\draw[black!25,dotted] (-0.900,-4.200) -- (-0.900,-4.650);
\draw[black!25,dotted] (-0.540,-4.200) -- (-0.540,-4.650);
\draw[black!25,dotted] (-0.180,-4.200) -- (-0.180,-4.650);
\draw[black!25,dotted] (0.180,-4.200) -- (0.180,-4.650);
\draw[black!25,dotted] (0.540,-4.200) -- (0.540,-4.650);
\draw[black!25,dotted] (0.900,-4.200) -- (0.900,-4.650);
\draw[black!25,dotted] (1.260,-4.200) -- (1.260,-4.650);
\draw[black!25,dotted] (1.620,-4.200) -- (1.620,-4.650);
\draw[black!25,dotted] (1.980,-4.200) -- (1.980,-4.650);
\draw[black!25,dotted] (2.340,-4.200) -- (2.340,-4.650);
\draw[black!25,dotted] (2.700,-4.200) -- (2.700,-4.650);
\draw[black!25,dotted] (3.060,-4.200) -- (3.060,-4.650);
\draw[black!25,dotted] (3.420,-4.200) -- (3.420,-4.650);
\draw[black!25,dotted] (3.780,-4.200) -- (3.780,-4.650);
\draw[black!25,dotted] (4.140,-4.200) -- (4.140,-4.650);
\draw[line width=1.3pt] (-0.720,-2.100) -- (-1.080,-3.150) -- (-1.260,-4.200);
\draw[line width=1.3pt,dash pattern=on 3pt off 2pt] (-0.720,-2.100) -- (-0.360,-3.150) -- (-0.180,-4.200);
\draw[line width=2.6pt] (0.000,0.000) -- (0.000,-1.050) -- (-0.720,-2.100);
\draw[line width=1.3pt,-{Stealth[length=5pt]}] (-1.260,-4.200) -- (-1.260,-4.700) node[left] {$\xi$};
\node[v] at (-4.140,-4.200) {};
\node[v] at (-3.780,-4.200) {};
\node[v] at (-3.420,-4.200) {};
\node[v] at (-3.060,-4.200) {};
\node[v] at (-2.700,-4.200) {};
\node[v] at (-2.340,-4.200) {};
\node[v] at (-1.980,-4.200) {};
\node[v] at (-1.620,-4.200) {};
\node[v] at (-1.260,-4.200) {};
\node[v] at (-0.900,-4.200) {};
\node[v] at (-0.540,-4.200) {};
\node[v] at (-0.180,-4.200) {};
\node[v] at (0.180,-4.200) {};
\node[v] at (0.540,-4.200) {};
\node[v] at (0.900,-4.200) {};
\node[v] at (1.260,-4.200) {};
\node[v] at (1.620,-4.200) {};
\node[v] at (1.980,-4.200) {};
\node[v] at (2.340,-4.200) {};
\node[v] at (2.700,-4.200) {};
\node[v] at (3.060,-4.200) {};
\node[v] at (3.420,-4.200) {};
\node[v] at (3.780,-4.200) {};
\node[v] at (4.140,-4.200) {};
\node[v] at (-3.960,-3.150) {};
\node[v] at (-3.240,-3.150) {};
\node[v] at (-2.520,-3.150) {};
\node[v] at (-1.800,-3.150) {};
\node[v] at (-1.080,-3.150) {};
\node[v] at (-0.360,-3.150) {};
\node[v] at (0.360,-3.150) {};
\node[v] at (1.080,-3.150) {};
\node[v] at (1.800,-3.150) {};
\node[v] at (2.520,-3.150) {};
\node[v] at (3.240,-3.150) {};
\node[v] at (3.960,-3.150) {};
\node[v] at (-3.600,-2.100) {};
\node[v] at (-2.160,-2.100) {};
\node[v] at (-0.720,-2.100) {};
\node[v] at (0.720,-2.100) {};
\node[v] at (2.160,-2.100) {};
\node[v] at (3.600,-2.100) {};
\node[v] at (-2.880,-1.050) {};
\node[v] at (0.000,-1.050) {};
\node[v] at (2.880,-1.050) {};
\node[v] at (0.000,0.000) {};
\node[hv] at (0.000,0.000) {};
\node[hv] at (0.000,-1.050) {};
\node[hv] at (-0.720,-2.100) {};
\node[hv] at (-1.080,-3.150) {};
\node[hv] at (-1.260,-4.200) {};
\node[hv] at (-0.360,-3.150) {};
\node[hv] at (-0.180,-4.200) {};
\node[above=1pt,fill=white,inner sep=1pt] at (0.000,0.000) {$x_0=\xi_0$};
\node[left=1pt,fill=white,inner sep=1pt] at (0.000,-1.050) {$\xi_1$};
\node[left=1pt,fill=white,inner sep=1pt] at (-0.720,-2.100) {$x=\xi_2$};
\node[left=1pt,fill=white,inner sep=1pt] at (-1.080,-3.150) {$\xi_3$};
\node[left=1pt,fill=white,inner sep=1pt] at (-1.260,-4.200) {$\xi_4$};
\node[right=2pt,fill=white,inner sep=1pt] at (-0.180,-4.200) {$y$};
\node[circle,draw,inner sep=0.8pt,font=\scriptsize,fill=white] at (0.320,-0.475) {1};
\node[circle,draw,inner sep=0.8pt,font=\scriptsize,fill=white] at (-0.040,-1.525) {2};
\draw[decorate,decoration={brace,amplitude=5pt,mirror}] (-1.410,-5.150) -- (-0.030,-5.150) node[midway,below=6pt] {$\partial T(x)$};
\end{tikzpicture}
\caption{The tree $T_3$, restricted to $B_4$. The end $\xi$ is drawn with thick edges, and the geodesic from $x_0$ to $y$ with thick dashed edges after it leaves $\xi$. The two geodesics share the edges labeled $1$ and $2$, so $(\xi\,|\,y)=2$. The subtree $T(x)$, $x=\xi_2$, is shaded, and $\partial T(x)$ consists of the ends passing through $x$.}
\label{fig:tree-ends}
\end{figure}
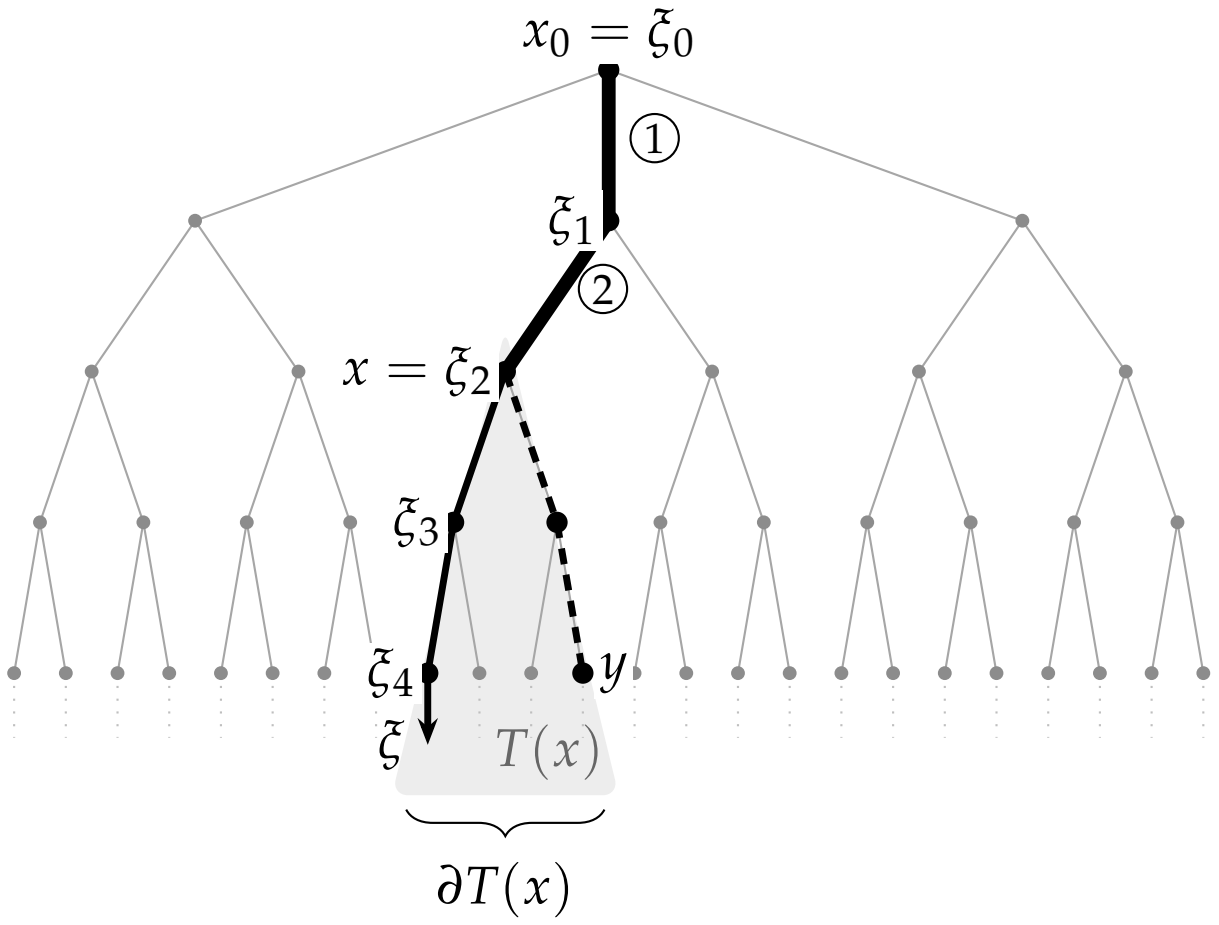

\begin{definition}
We call an \emph{end} of $T_d$ a geodesic ray
$\xi=(\xi_0,\xi_1,\ldots)$ with $\xi_0=x_0$. We denote the set of ends by $\partial T_d$. Given $x\in V_k$, $k\ge0$, let
\[
 \partial T(x)=\{\xi\in\partial T_d:\xi_k=x\}.
\]
See Figure \ref{fig:tree-ends}. The sets $\partial T(x)$, $x\in V$, form a basis for the topology on $\partial T_d$. We denote by $\nu_\partial$ the Borel probability measure given by $\nu_\partial(\partial T(x))=\frac{1}{|V_k|}$ for $x\in V_k$, $k\ge0.$
Given $\xi\in\partial T_d$ and $y\in V$, let
$(\xi|y):=\max\{j\ge0:y\in T(\xi_j)\}, \ |y|:=d(x_0,y).$
\end{definition}
We next characterize the asymptotic growth of $W_\theta$
for arbitrary sources $\mu=\Delta u\ge 0$.
By Theorem \ref{T:regularity}(iii), given $\xi\in\partial T_d$, 
$\{(d-1)^ku(\xi_k)\}_{k\ge0}$ is nondecreasing. 

\begin{proposition}\label{P:blowdown}
For $k\ge0$, define $F_k:\partial T_d\to[0,\infty)$ and $F:\partial T_d\to[0,+\infty]$ by
\[
 F_k(\xi)=(d-1)^ku(\xi_k),\qquad
 F(\xi)=c_d\sum_{y\in V}\mu(y)(d-1)^{2(\xi|y)-|y|},
 \qquad \xi\in\partial T_d.
\]
We call $F$ the
\emph{blow-down profile} of $u$. Then:
\begin{enumerate}
\item[(i)] For every $\xi\in\partial T_d$, $F_k(\xi)\nearrow F(\xi)$
as $k\to\infty$, and $
 \int_{\partial T_d}F\,d\nu_\partial=c_d\sum_{y\in V}\mu(y).$
If $A_{x_0}=\sum_{y\in V}(d-1)^{|y|}\mu(y)<\infty$, then
\[
 0\le F(\xi)-F_k(\xi)\le c_d\sum_{y\in V\setminus B_k}(d-1)^{|y|}\mu(y),
\]
so the convergence is uniform on $\partial T_d$. In particular,
if $\text{supp}\mu\subset B_R$, then $F_k=F$ for every
$k\ge R$.
\item[(ii)] The following limits exist in $[0,+\infty]$:
\begin{align*}
 \lim_{k\to\infty}(d-1)^kH(k)
 &=\frac{d}{d-1}\int_{\partial T_d}F^2\,d\nu_\partial,\\
 \lim_{k\to\infty}(d-1)^kD(k)
 &=\frac{d(d-2)^2}{(d-1)^2}\int_{\partial T_d}F^2\,d\nu_\partial.
\end{align*}
If $0<\int_{\partial T_d}F^2\,d\nu_\partial<\infty$, then
\[
 \lim_{k\to\infty}\frac{N(k)}{H(k)}=\frac{1}{d-1}-(d-1).
\]
\item[(iii)] For every $\theta>0$,
\[
\lim_{k\to\infty}J_\theta(k)
=\lim_{k\to\infty}\frac{W_\theta(k)}{k}
 =\frac{d(d-2)^2}{(d-1)^2}
 \int_{\partial T_d}F^2\,d\nu_\partial.
\]
\end{enumerate}
\end{proposition}

\begin{remark}

Notice that
\[
 K(y,\xi)=(d-1)^{2(\xi|y)-|y|}
\]
is the Martin kernel of $T_d$ normalized at $x_0$
(see \cite{Woe00,Woe09}). Hence our blow-down profile can be written as
\[
 F(\xi)=c_d\sum_{y\in V}\mu(y)K(y,\xi).
\]
\end{remark}

\begin{proof}
(i) Given $\xi\in\partial T_d$ and $y\in V$, let $(\xi_k|y)$ denote
the length of the common initial part of the geodesics from $x_0$
to $\xi_k$ and to $y$. Since
\[
 d(\xi_k,y)=k+|y|-2(\xi_k|y),\qquad
 (\xi_k|y)=\min\{k,(\xi|y)\},
\]
the Green representation gives
\[
 F_k(\xi)=c_d\sum_{y\in V}\mu(y)(d-1)^{2\min\{k,(\xi|y)\}-|y|}.
\]
Since $\mu\ge0$, using the monotone convergence theorem, we obtain 
$F_k(\xi)\nearrow F(\xi)$.
If $|y|\le k$, the corresponding summand in $F_k$ is  equal to that in $F$. Since $(\xi|y)\le |y|$, when $A_{x_0}<\infty$ we have
\[
 0\le F(\xi)-F_k(\xi)
 \le c_d\sum_{y\in V\setminus B_k}(d-1)^{|y|}\mu(y).
\]
The right-hand side tends to zero independently of $\xi$, and vanishes for $k\ge R$ if  $\text{supp}\mu\subset B_R$.

To compute the mean of $F$, fix $y\in V$ and
$k\ge\max\{1,|y|\}$. Since $\Delta G_y=\mathbf1_{\{y\}}$ and
$G_y$ decays by a factor of $\frac{1}{d-1}$ across each edge leaving $B_k$, \eqref{eq:outward-flux} gives
\[
 1=(d-2)\sum_{x\in V_k}G_y(x).
\]
It follows from the definition of $\nu_\partial$ that
\begin{align*}
 \int_{\partial T_d}(d-1)^{2(\xi|y)-|y|}\,d\nu_\partial
 =\frac{(d-1)^k}{c_d|V_k|}\sum_{x\in V_k}G_y(x)=\frac{d-1}{c_d d(d-2)}=1.
\end{align*}
Multiplying by $c_d\mu(y)$ and summing over $y\in V$, we obtain the identity for the mean of $F$.

(ii) Since $F_k$ is constant on each $\partial T(x)$ with $x\in V_k$,
and since $p(\xi_{k+1})=\xi_k$, the definitions of $H(k)$ and $D(k)$
give, for $k\ge1$,
\begin{equation}\label{eq:boundary-energy}
\begin{aligned}
 (d-1)^kH(k)&=\frac{d}{d-1}\int_{\partial T_d}F_k^2\,d\nu_\partial,\\
 (d-1)^kD(k)&=d\int_{\partial T_d}
 \left(F_k-\frac{F_{k+1}}{d-1}\right)^2\,d\nu_\partial.
\end{aligned}
\end{equation}
Since $0\le F_k\nearrow F$ by (i), the first identity in \eqref{eq:boundary-energy} gives 
the claimed limit for $(d-1)^kH(k)$. For the second limit, assume first that
$\int_{\partial T_d}F\,d\nu_\partial<\infty$. Then $F$ is finite
$\nu_\partial$-almost everywhere and, by (i),
\[
 F_k-\frac{F_{k+1}}{d-1}\longrightarrow\frac{d-2}{d-1}F
 \qquad\nu_\partial\text{-almost everywhere}.
\]
If $F\in L^2(\partial T_d,\nu_\partial)$, we use that
$0\le F_k\le F$ and $0\le F_{k+1}\le F$ to obtain
\[
 \left|F_k-\frac{F_{k+1}}{d-1}\right|^2\le F^2.
\]
Hence the second identity in \eqref{eq:boundary-energy} gives the desired limit. If
$F\notin L^2(\partial T_d,\nu_\partial)$, using Fatou's Lemma we get 
\[
 \liminf_{k\to\infty}(d-1)^kD(k)
 \ge\frac{d(d-2)^2}{(d-1)^2}\int_{\partial T_d}F^2\,d\nu_\partial
 =+\infty.
\]
Finally, if $\int_{\partial T_d}F\,d\nu_\partial=+\infty$, the
mean identity in (i) implies that $M_{x_0}(k)\to+\infty$.
In this case, \eqref{eq:energy-nonvanishing} gives
$(d-1)^kD(k)\to+\infty$. Since $\nu_\partial$ is a probability
measure, $\int_{\partial T_d}F^2\,d\nu_\partial=+\infty$ as well.

If $0<\int_{\partial T_d}F^2\,d\nu_\partial<\infty$, the first
limit in (ii) gives
\[
 \frac{H(k+1)}{H(k)}
 =\frac{1}{d-1}\frac{(d-1)^{k+1}H(k+1)}{(d-1)^kH(k)}
 \longrightarrow\frac{1}{d-1}.
\]
The claim for $N(k)/H(k)$ now follows from $N(k)=H(k+1)-(d-1)H(k)$ for $k\ge1$.

(iii) By Corollary \ref{C:almgren} (iv), $N(k)\to0$ as
$k\to\infty$. Hence \eqref{weissincrement} and (ii) give
\[
\lim_{k\to\infty}J_\theta(k)
 =\frac{d(d-2)^2}{(d-1)^2}
 \int_{\partial T_d}F^2\,d\nu_\partial.
\]
Since
\[
 W_\theta(k)=W_\theta(1)+\sum_{j=1}^{k-1}J_\theta(j),
\]
the second equality follows by taking Ces\`aro means, also when the limit is $+\infty$.
\end{proof}

\begin{corollary}\label{C:sharp-weiss-growth}
Given $\theta>0$,
\begin{equation}\label{eq:sharp-weiss-growth}
 \lim_{k\to\infty}\frac{W_\theta(k)}{k}
 \ge\frac{1}{d}\left(\sum_{y\in V}\mu(y)\right)^2.
\end{equation}
If $\mu(V)=\sum_{y\in V}\mu(y)<\infty$, equality holds if and only if $F= C$ $\nu_\partial$-almost everywhere. If $A_{x_0}<\infty$, this is equivalent to $F$ being constant on $\partial T_d$.
We have equality when $u=cG_{x_0}$ for $c>0$. In particular, if $W_\theta(k)=o(k)$, then $u\equiv0$.
\end{corollary}

\begin{proof}
By Proposition \ref{P:blowdown} and Cauchy-Schwarz,
\begin{align*}
 \lim_{k\to\infty}\frac{W_\theta(k)}{k}
 &=\frac{d(d-2)^2}{(d-1)^2}\int_{\partial T_d}F^2\,d\nu_\partial\ge\frac{d(d-2)^2}{(d-1)^2}
 \left(\int_{\partial T_d}F\,d\nu_\partial\right)^2=\frac1d\left(\sum_{y\in V}\mu(y)\right)^2.
\end{align*}
 
If $\mu(V)<\infty$,
equality is equivalent to equality in Cauchy-Schwarz,
that is, to $F=C$  $\nu_\partial$-a.e. 
If $A_{x_0}<\infty$, Proposition \ref{P:blowdown}(i) shows that $F$ is finite and is the uniform limit of the continuous functions $F_k$, so $F$ is continuous. Since every nonempty open set in $\partial T_d$ has positive $\nu_\partial$ measure, $F=C$ $\nu_\partial$-a.e. if and only if $F\equiv C$ on $\partial T_d$.

For $u=cG_{x_0}$, $c>0$, the profile is $F\equiv c c_d$, so equality
holds in \eqref{eq:sharp-weiss-growth}. Finally, if $W_\theta(k)=o(k)$,
then \eqref{eq:sharp-weiss-growth} implies that $\mu\equiv0$, and hence
$u\equiv0$ by Theorem \ref{T:riesz}.
\end{proof}

\section{Examples}\label{S:examples}

We give three examples illustrating the properties of minimizers proved in this paper. The first example gives equality in the asymptotic Weiss bound. The other two illustrate the possible geometry of coincidence sets
and the behavior of minimizers with infinite coincidence sets. Let $x_0$ be the root. We omit the subscript $x_0$ from $H$, $D$, $N$ and $C$.

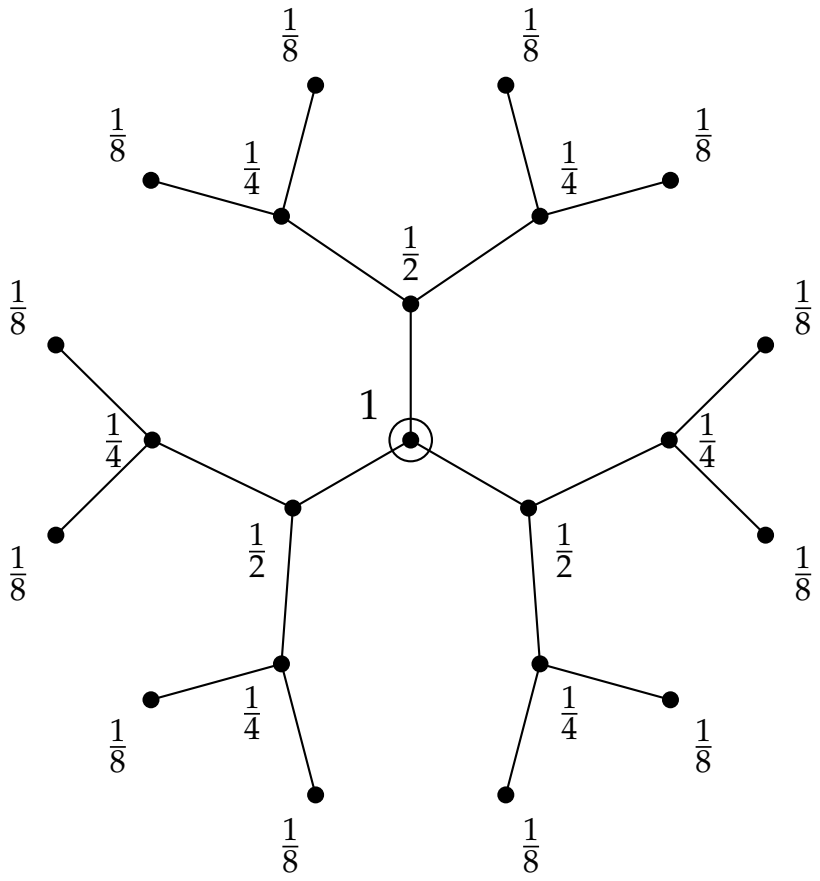
\begin{figure}[ht]
\centering
\begin{tikzpicture}[scale=0.9,
  dot/.style={circle,fill=black,inner sep=0pt,minimum size=3.2pt},
  ring/.style={circle,draw,thin,inner sep=0pt,minimum size=8pt},
  every label/.style={font=\scriptsize,inner sep=1pt}]
\draw[thin] (0.000,0.000) -- (0.000,1.000);
\draw[thin] (0.000,0.000) -- (-0.866,-0.500);
\draw[thin] (0.000,0.000) -- (0.866,-0.500);
\draw[thin] (0.000,1.000) -- (0.950,1.645);
\draw[thin] (0.000,1.000) -- (-0.950,1.645);
\draw[thin] (-0.866,-0.500) -- (-1.900,0.000);
\draw[thin] (-0.866,-0.500) -- (-0.950,-1.645);
\draw[thin] (0.866,-0.500) -- (0.950,-1.645);
\draw[thin] (0.866,-0.500) -- (1.900,-0.000);
\draw[thin] (0.950,1.645) -- (1.909,1.909);
\draw[thin] (0.950,1.645) -- (0.699,2.608);
\draw[thin] (-0.950,1.645) -- (-0.699,2.608);
\draw[thin] (-0.950,1.645) -- (-1.909,1.909);
\draw[thin] (-1.900,0.000) -- (-2.608,0.699);
\draw[thin] (-1.900,0.000) -- (-2.608,-0.699);
\draw[thin] (-0.950,-1.645) -- (-1.909,-1.909);
\draw[thin] (-0.950,-1.645) -- (-0.699,-2.608);
\draw[thin] (0.950,-1.645) -- (0.699,-2.608);
\draw[thin] (0.950,-1.645) -- (1.909,-1.909);
\draw[thin] (1.900,-0.000) -- (2.608,-0.699);
\draw[thin] (1.900,-0.000) -- (2.608,0.699);
\node[dot,label={[label distance=3.5pt]150:$1$}] at (0.000,0.000) {};
\node[ring] at (0.000,0.000) {};
\node[dot,label={[label distance=1.5pt]90:$\frac{1}{2}$}] at (0.000,1.000) {};
\node[dot,label={[label distance=1.5pt]210:$\frac{1}{2}$}] at (-0.866,-0.500) {};
\node[dot,label={[label distance=1.5pt]330:$\frac{1}{2}$}] at (0.866,-0.500) {};
\node[dot,label={[label distance=1.5pt]60:$\frac{1}{4}$}] at (0.950,1.645) {};
\node[dot,label={[label distance=1.5pt]120:$\frac{1}{4}$}] at (-0.950,1.645) {};
\node[dot,label={[label distance=1.5pt]180:$\frac{1}{4}$}] at (-1.900,0.000) {};
\node[dot,label={[label distance=1.5pt]240:$\frac{1}{4}$}] at (-0.950,-1.645) {};
\node[dot,label={[label distance=1.5pt]300:$\frac{1}{4}$}] at (0.950,-1.645) {};
\node[dot,label={[label distance=1.5pt]360:$\frac{1}{4}$}] at (1.900,-0.000) {};
\node[dot,label={[label distance=1.5pt]45:$\frac{1}{8}$}] at (1.909,1.909) {};
\node[dot,label={[label distance=1.5pt]75:$\frac{1}{8}$}] at (0.699,2.608) {};
\node[dot,label={[label distance=1.5pt]105:$\frac{1}{8}$}] at (-0.699,2.608) {};
\node[dot,label={[label distance=1.5pt]135:$\frac{1}{8}$}] at (-1.909,1.909) {};
\node[dot,label={[label distance=1.5pt]165:$\frac{1}{8}$}] at (-2.608,0.699) {};
\node[dot,label={[label distance=1.5pt]195:$\frac{1}{8}$}] at (-2.608,-0.699) {};
\node[dot,label={[label distance=1.5pt]225:$\frac{1}{8}$}] at (-1.909,-1.909) {};
\node[dot,label={[label distance=1.5pt]255:$\frac{1}{8}$}] at (-0.699,-2.608) {};
\node[dot,label={[label distance=1.5pt]285:$\frac{1}{8}$}] at (0.699,-2.608) {};
\node[dot,label={[label distance=1.5pt]315:$\frac{1}{8}$}] at (1.909,-1.909) {};
\node[dot,label={[label distance=1.5pt]345:$\frac{1}{8}$}] at (2.608,-0.699) {};
\node[dot,label={[label distance=1.5pt]375:$\frac{1}{8}$}] at (2.608,0.699) {};
\end{tikzpicture}
\caption{The minimizer in Example \ref{Ex:point} with $d=3$ and $a=1$, restricted to $B_3$. The coincidence set consists of the circled vertex $x_0$. The labels indicate the values of $u$.}\label{F:point}
\end{figure}

\begin{example}[One-point obstacle]\label{Ex:point}
Given $a>0$, let $\phi=a\mathbf1_{\{x_0\}}$. By the proof of
Theorem \ref{T:contact}, the corresponding minimizer is $ u(x)=a(d-1)^{-d(x_0,x)},$
with $ \Lambda=\{x_0\}$ and $
 \mu=\Delta u=\frac{ad(d-2)}{d-1}\mathbf1_{\{x_0\}}.$
A direct computation gives, for every $k\ge1$,
\begin{align*}
 H(k)&=\frac{da^2}{(d-1)^{k+1}},\\
 D(k)&=\frac{d(d-2)^2a^2}{(d-1)^{k+2}},\\
 N(k)&=-\frac{d^2(d-2)a^2}{(d-1)^{k+2}}.
\end{align*}
These formulas also follow from Proposition \ref{P:geometric-decay}
with $R=1$. Moreover,
\[
 2E(u)=a\mu(x_0)=\frac{a^2d(d-2)}{d-1}.
\]
Since $(d-1)^ku(\xi_k)=a$ for every $\xi\in\partial T_d$ and
$k\ge0$, the blow-down profile in Proposition \ref{P:blowdown}
is $F\equiv a$. Consequently, for every $\theta>0$,
\[
 \lim_{k\to\infty}\frac{W_\theta(k)}{k}
 =\frac{d(d-2)^2}{(d-1)^2}a^2.
\]
Hence equality holds in the estimates of Proposition
\ref{P:sharp-nonvanishing} (with $z=x_0$) and in
\eqref{eq:sharp-weiss-growth}. Since $\mu$ is supported on $\{x_0\}$, we have $C(0)=2a\mu(x_0)=4E(u)$ and $C(k)=0$ for $k\ge1$. 
In particular, the Almgren identity \eqref{identity} reduces to
\[
 N(k)-N(k-1)=D(k)+D(k-1),\qquad k\ge1.
\]
The above formulas for $H(k)$ and $N(k)$ also satisfy
\eqref{massformula}. See Figure \ref{F:point} when $d=3$
and $a=1$.
\end{example}

\begin{figure}[ht]
\centering
\begin{tikzpicture}[scale=0.9,
  dot/.style={circle,fill=black,inner sep=0pt,minimum size=3.2pt},
  ring/.style={circle,draw,thin,inner sep=0pt,minimum size=8pt},
  every label/.style={font=\scriptsize,inner sep=1pt}]
\draw[thin] (0.000,0.000) -- (0.000,1.000);
\draw[thin] (0.000,0.000) -- (-0.866,-0.500);
\draw[thin] (0.000,0.000) -- (0.866,-0.500);
\draw[thin] (0.000,1.000) -- (0.950,1.645);
\draw[thin] (0.000,1.000) -- (-0.950,1.645);
\draw[thin] (-0.866,-0.500) -- (-1.900,0.000);
\draw[thin] (-0.866,-0.500) -- (-0.950,-1.645);
\draw[thin] (0.866,-0.500) -- (0.950,-1.645);
\draw[thin] (0.866,-0.500) -- (1.900,-0.000);
\draw[thin] (0.950,1.645) -- (1.909,1.909);
\draw[thin] (0.950,1.645) -- (0.699,2.608);
\draw[thin] (-0.950,1.645) -- (-0.699,2.608);
\draw[thin] (-0.950,1.645) -- (-1.909,1.909);
\draw[thin] (-1.900,0.000) -- (-2.608,0.699);
\draw[thin] (-1.900,0.000) -- (-2.608,-0.699);
\draw[thin] (-0.950,-1.645) -- (-1.909,-1.909);
\draw[thin] (-0.950,-1.645) -- (-0.699,-2.608);
\draw[thin] (0.950,-1.645) -- (0.699,-2.608);
\draw[thin] (0.950,-1.645) -- (1.909,-1.909);
\draw[thin] (1.900,-0.000) -- (2.608,-0.699);
\draw[thin] (1.900,-0.000) -- (2.608,0.699);
\node[dot,label={[label distance=3.5pt]150:$\frac{5}{6}$}] at (0.000,0.000) {};
\node[ring] at (0.000,0.000) {};
\node[dot,label={[label distance=1.5pt]90:$\frac{2}{3}$}] at (0.000,1.000) {};
\node[dot,label={[label distance=1.5pt]210:$\frac{5}{12}$}] at (-0.866,-0.500) {};
\node[dot,label={[label distance=1.5pt]330:$\frac{5}{12}$}] at (0.866,-0.500) {};
\node[dot,label={[label distance=3.5pt]60:$\frac{5}{6}$}] at (0.950,1.645) {};
\node[ring] at (0.950,1.645) {};
\node[dot,label={[label distance=1.5pt]120:$\frac{1}{3}$}] at (-0.950,1.645) {};
\node[dot,label={[label distance=1.5pt]180:$\frac{5}{24}$}] at (-1.900,0.000) {};
\node[dot,label={[label distance=1.5pt]240:$\frac{5}{24}$}] at (-0.950,-1.645) {};
\node[dot,label={[label distance=1.5pt]300:$\frac{5}{24}$}] at (0.950,-1.645) {};
\node[dot,label={[label distance=1.5pt]360:$\frac{5}{24}$}] at (1.900,-0.000) {};
\node[dot,label={[label distance=1.5pt]45:$\frac{5}{12}$}] at (1.909,1.909) {};
\node[dot,label={[label distance=1.5pt]75:$\frac{5}{12}$}] at (0.699,2.608) {};
\node[dot,label={[label distance=1.5pt]105:$\frac{1}{6}$}] at (-0.699,2.608) {};
\node[dot,label={[label distance=1.5pt]135:$\frac{1}{6}$}] at (-1.909,1.909) {};
\node[dot,label={[label distance=1.5pt]165:$\frac{5}{48}$}] at (-2.608,0.699) {};
\node[dot,label={[label distance=1.5pt]195:$\frac{5}{48}$}] at (-2.608,-0.699) {};
\node[dot,label={[label distance=1.5pt]225:$\frac{5}{48}$}] at (-1.909,-1.909) {};
\node[dot,label={[label distance=1.5pt]255:$\frac{5}{48}$}] at (-0.699,-2.608) {};
\node[dot,label={[label distance=1.5pt]285:$\frac{5}{48}$}] at (0.699,-2.608) {};
\node[dot,label={[label distance=1.5pt]315:$\frac{5}{48}$}] at (1.909,-1.909) {};
\node[dot,label={[label distance=1.5pt]345:$\frac{5}{48}$}] at (2.608,-0.699) {};
\node[dot,label={[label distance=1.5pt]375:$\frac{5}{48}$}] at (2.608,0.699) {};
\end{tikzpicture}
\caption{The minimizer $u=G_{x_0}+G_z$ in Example \ref{Ex:disconnected}, with $d=3$ and $z\in V_2$, restricted to $B_3$. The coincidence set $\{x_0,z\}$ consists of the two circled vertices. The labels indicate the values of $u$.}\label{F:disconnected}
\end{figure}
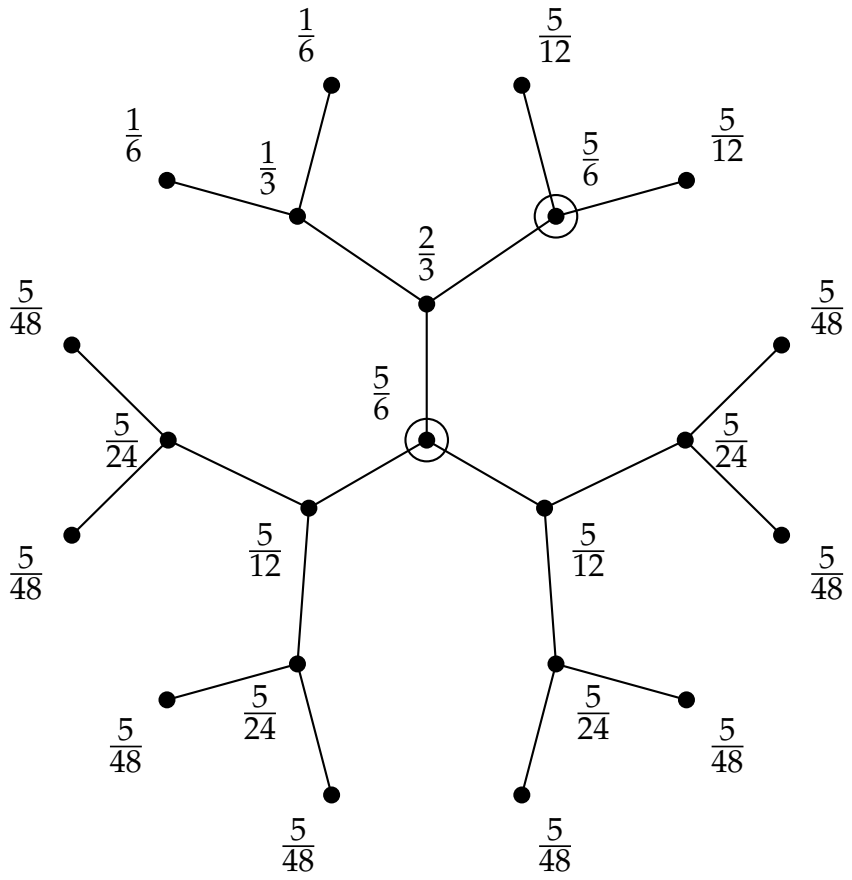

\begin{example}[Disconnected coincidence sets]\label{Ex:disconnected}
Let $z\in V_2$ and let $y=p(z)\in V_1$. Following the construction
in the proof of Theorem \ref{T:contact}, take
\[
 \mu=\mathbf1_{\{x_0,z\}},\qquad
 u=G_{x_0}+G_z,\qquad \phi=u\,\mathbf1_{\{x_0,z\}}.
\]
Then $u$ is the minimizer corresponding to $\phi$, with
$\Lambda=\{x_0,z\}$. In particular, $x_0,z\in\Lambda$ but
$y\notin\Lambda$, so $\Lambda$ is disconnected. By the same
construction, the vertices of the coincidence set may lie in
distinct branches of the tree. When $d=3$, the Green function gives
\[
 u(x_0)=u(z)=\phi(x_0)=\phi(z)=\frac56,\qquad
 u(y)=\frac23>\phi(y)=0.
\]
The values of $u$ on $B_3$ in this case are shown in
Figure \ref{F:disconnected}.
\end{example}

The previous examples have finitely supported Laplacian. We now construct a minimizer whose coincidence set is an infinite geodesic
ray and whose Laplacian is positive at every vertex of that ray. 

\begin{figure}[ht]
\centering
\begin{tikzpicture}[scale=0.9,
  dot/.style={circle,fill=black,inner sep=0pt,minimum size=3.2pt},
  ring/.style={circle,draw,thin,inner sep=0pt,minimum size=8pt},
  every label/.style={font=\scriptsize,inner sep=1pt}]
\draw[very thick] (0.000,0.000) -- (0.000,1.000);
\draw[thin] (0.000,0.000) -- (-0.866,-0.500);
\draw[thin] (0.000,0.000) -- (0.866,-0.500);
\draw[very thick] (0.000,1.000) -- (0.950,1.645);
\draw[thin] (0.000,1.000) -- (-0.950,1.645);
\draw[thin] (-0.866,-0.500) -- (-1.900,0.000);
\draw[thin] (-0.866,-0.500) -- (-0.950,-1.645);
\draw[thin] (0.866,-0.500) -- (0.950,-1.645);
\draw[thin] (0.866,-0.500) -- (1.900,-0.000);
\draw[very thick] (0.950,1.645) -- (1.909,1.909);
\draw[thin] (0.950,1.645) -- (0.699,2.608);
\draw[thin] (-0.950,1.645) -- (-0.699,2.608);
\draw[thin] (-0.950,1.645) -- (-1.909,1.909);
\draw[thin] (-1.900,0.000) -- (-2.608,0.699);
\draw[thin] (-1.900,0.000) -- (-2.608,-0.699);
\draw[thin] (-0.950,-1.645) -- (-1.909,-1.909);
\draw[thin] (-0.950,-1.645) -- (-0.699,-2.608);
\draw[thin] (0.950,-1.645) -- (0.699,-2.608);
\draw[thin] (0.950,-1.645) -- (1.909,-1.909);
\draw[thin] (1.900,-0.000) -- (2.608,-0.699);
\draw[thin] (1.900,-0.000) -- (2.608,0.699);
\node[dot,label={[label distance=3.5pt]150:$1$}] at (0.000,0.000) {};
\node[ring] at (0.000,0.000) {};
\node[dot,label={[label distance=3.5pt]90:$\frac{3}{4}$}] at (0.000,1.000) {};
\node[ring] at (0.000,1.000) {};
\node[dot,label={[label distance=1.5pt]210:$\frac{1}{2}$}] at (-0.866,-0.500) {};
\node[dot,label={[label distance=1.5pt]330:$\frac{1}{2}$}] at (0.866,-0.500) {};
\node[dot,label={[label distance=3.5pt]60:$\frac{9}{16}$}] at (0.950,1.645) {};
\node[ring] at (0.950,1.645) {};
\node[dot,label={[label distance=1.5pt]120:$\frac{3}{8}$}] at (-0.950,1.645) {};
\node[dot,label={[label distance=1.5pt]180:$\frac{1}{4}$}] at (-1.900,0.000) {};
\node[dot,label={[label distance=1.5pt]240:$\frac{1}{4}$}] at (-0.950,-1.645) {};
\node[dot,label={[label distance=1.5pt]300:$\frac{1}{4}$}] at (0.950,-1.645) {};
\node[dot,label={[label distance=1.5pt]360:$\frac{1}{4}$}] at (1.900,-0.000) {};
\node[dot,label={[label distance=3.5pt]45:$\frac{27}{64}$}] at (1.909,1.909) {};
\node[ring] at (1.909,1.909) {};
\node[dot,label={[label distance=1.5pt]75:$\frac{9}{32}$}] at (0.699,2.608) {};
\node[dot,label={[label distance=1.5pt]105:$\frac{3}{16}$}] at (-0.699,2.608) {};
\node[dot,label={[label distance=1.5pt]135:$\frac{3}{16}$}] at (-1.909,1.909) {};
\node[dot,label={[label distance=1.5pt]165:$\frac{1}{8}$}] at (-2.608,0.699) {};
\node[dot,label={[label distance=1.5pt]195:$\frac{1}{8}$}] at (-2.608,-0.699) {};
\node[dot,label={[label distance=1.5pt]225:$\frac{1}{8}$}] at (-1.909,-1.909) {};
\node[dot,label={[label distance=1.5pt]255:$\frac{1}{8}$}] at (-0.699,-2.608) {};
\node[dot,label={[label distance=1.5pt]285:$\frac{1}{8}$}] at (0.699,-2.608) {};
\node[dot,label={[label distance=1.5pt]315:$\frac{1}{8}$}] at (1.909,-1.909) {};
\node[dot,label={[label distance=1.5pt]345:$\frac{1}{8}$}] at (2.608,-0.699) {};
\node[dot,label={[label distance=1.5pt]375:$\frac{1}{8}$}] at (2.608,0.699) {};
\end{tikzpicture}
\caption{The minimizer in Example \ref{Ex:ray} with $d=3$ and $\sigma=3/4$, restricted to $B_3$. Thick edges indicate the initial segment of the ray, and circled vertices belong to the coincidence set. The labels indicate the values of $u$.}\label{F:ray}
\end{figure}
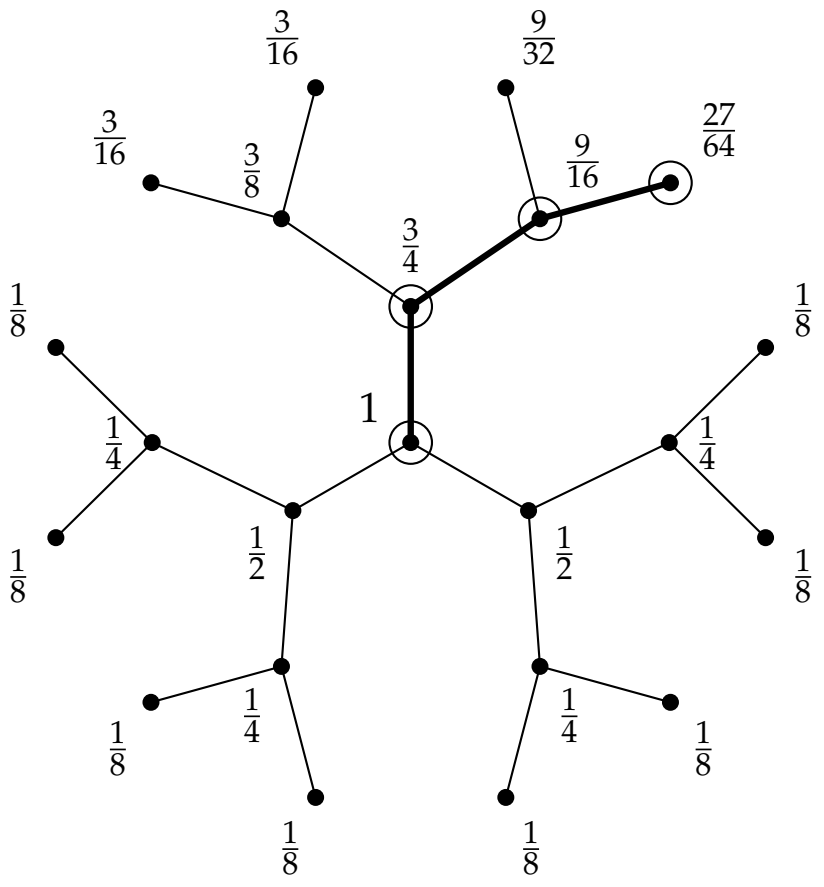

\begin{example}[An infinite coincidence set]\label{Ex:ray}
Let $\eta=(v_0,v_1,\ldots)\in\partial T_d$, where $v_0=x_0$, and
write $S=\{v_k:k\ge0\}$. Given
$x\in V$, let $k(x)=(\eta|x)$ and $m(x)=d(x,v_{k(x)})$. Hence $v_{k(x)}$ is the unique vertex of $S$ nearest to $x$, and
$|x|=k(x)+m(x)$. Given $\sigma\in(\rho,1)$, define
\[
 u(x)=\sigma^{k(x)}\rho^{m(x)},\qquad
 \phi=u\,\mathbf1_S.
\]
We claim that $u$ is the minimizer corresponding to $\phi$, with
$\Lambda=S$ and $\{x\in V:\Delta u(x)>0\}=S$.

We first verify that $u,\phi\in H$. For $k\ge0$, let $n_k$ be the
number of neighbors of $v_k$ outside $S$, so that $n_0=d-1$ and
$n_k=d-2$ for $k\ge1$. For every $m\ge1$,
\[
 \big|\{x\in V:k(x)=k,\ m(x)=m\}\big|
 =n_k(d-1)^{m-1}.
\]
Consequently,
\begin{align*}
 \sum_{x\in V}u(x)^2
 &=\sum_{k=0}^{\infty}\sigma^{2k}
 \left(1+n_k\sum_{m=1}^{\infty}(d-1)^{m-1}\rho^{2m}\right)=\sum_{k=0}^{\infty}\sigma^{2k}
 \left(1+\frac{n_k}{(d-1)(d-2)}\right)<\infty.
\end{align*}
Since $0\le\phi\le u$, we also have $\phi\in\ell^2(V)$.
Hence $u,\phi\in H$ by Remark \ref{R:ell2}. Since $u>0$ on $V$ and $\phi=u\mathbf1_S$, we have $u\ge\phi$ and
$\{u=\phi\}=S$. To apply Theorem \ref{T:posedness}, it remains to
compute $\Delta u$. If $x\notin S$, write $k=k(x)$ and $m=m(x)$.
The vertex $x$ has one neighbor at distance $m-1$ from $v_k$ and
$d-1$ neighbors at distance $m+1$ from $v_k$, all with the same
nearest vertex $v_k$ on $S$. Hence
\[
 \Delta u(x)=\sigma^k\rho^{m-1}
 \big(d\rho-1-(d-1)\rho^2\big)=0.
\]
Also, $ \Delta u(v_0)=d-\sigma-(d-1)\rho=d-1-\sigma>0.$ 
For $k\ge1$, the neighbors of $v_k$ are $v_{k-1}$, $v_{k+1}$ and
$d-2$ vertices outside $S$, at which $u$ has value $\sigma^k\rho$.
Since $d-(d-2)\rho=d-1+\rho$, we obtain
\begin{align*}
 \Delta u(v_k)
 &=\sigma^{k-1}\big(d\sigma-1-\sigma^2-(d-2)\rho\sigma\big)=\sigma^{k-1}(\sigma-\rho)(d-1-\sigma)>0.
\end{align*}
Theorem \ref{T:posedness} now gives the claim. Moreover, since
$S\cap V_k=\{v_k\}$ for every $k\ge0$,
\[
 C(0)=2(d-1-\sigma),\qquad
 C(k)=2\sigma^{2k-1}(\sigma-\rho)(d-1-\sigma),\quad k\ge1.
\]
In particular, $\sum_{k=0}^{\infty}C(k)<\infty$ and
$\mu(V)<\infty$, although $\Lambda$ is infinite.

We next compute the blow-down profile in Proposition
\ref{P:blowdown}. For $\xi\in\partial T_d\setminus\{\eta\}$, let
$\ell(\xi)=\max\{j\ge0:\xi_j=v_j\}$. For $n\ge\ell(\xi)$, we have
$k(\xi_n)=\ell(\xi)$ and $m(\xi_n)=n-\ell(\xi)$, so
\[
 F(\xi)=\big((d-1)\sigma\big)^{\ell(\xi)},\qquad
 F(\eta)=+\infty.
\]
By the definition of $\nu_\partial$, $\nu_\partial(\{\eta\})=0$ and
\[
 \nu_\partial(\{\ell=0\})=\frac{d-1}{d},\qquad
 \nu_\partial(\{\ell=j\})=\frac{d-2}{d(d-1)^j},\quad j\ge1,
\]
where the level sets of $\ell$ are taken in
$\partial T_d\setminus\{\eta\}$. Consequently,
\[
 \int_{\partial T_d}F^2\,d\nu_\partial
 =\frac{d-1}{d}+\frac{d-2}{d}
 \sum_{j=1}^{\infty}\big((d-1)\sigma^2\big)^j.
\]
It follows from Proposition \ref{P:blowdown} that, for every $\theta>0$,
\[
 \lim_{k\to\infty}\frac{W_\theta(k)}{k}<\infty
 \quad\Longleftrightarrow\quad
 \sigma<(d-1)^{-1/2}.
\]
Thus the choice of $\sigma$ determines whether the asymptotic Weiss
slope is finite or infinite, despite the finiteness of $\mu(V)$.

Finally, the construction also applies to $\sigma=\rho$. In this
case,
\[
 u(x)=\rho^{d(x_0,x)},\qquad \Lambda=S,\qquad
 \mu=\frac{d(d-2)}{d-1}\mathbf1_{\{x_0\}}.
\]

In particular,
\[
 \text{supp}\mu=\{x_0\}\subsetneq\Lambda,
\]
showing that the inclusion of $\text{supp}\mu$
in the coincidence set may be strict, even when the latter is infinite.

Figure \ref{F:ray} shows the case $d=3$ and $\sigma=3/4$, for which
$\lim_{k\to\infty}W_\theta(k)/k=+\infty$ for every $\theta>0$.
\end{example}

\appendix
\section{Proofs of preliminary results}\label{A:standard}

For completeness, we give proofs of the results in \S\ref{S:prelim}
and of Theorem \ref{T:posedness}. We fix $d\ge3$. We consider parents with respect to the root $x_0$.

\begin{proof}[Proof of Lemma \ref{L:sbp}]
For each $(x,y)\in E_M$, write
\[
 (u(x)-u(y))(g(x)-g(y))
 =u(x)(g(x)-g(y))+u(y)(g(y)-g(x)).
\]
Summing over $E_M$ and collecting the terms corresponding to each
vertex in $B_M$, we obtain
\begin{align*}
 &\sum_{(x,y)\in E_M}(u(x)-u(y))(g(x)-g(y))=\sum_{x\in B_M}u(x)
 \sum_{\substack{y\sim x\\y\in B_M}}(g(x)-g(y))\\
 &=\sum_{x\in B_M}u(x)\Delta g(x)
 -\sum_{x\in B_M}u(x)
 \sum_{\substack{y\sim x\\y\notin B_M}}(g(x)-g(y))\\
&=\sum_{x\in B_M}u(x)\Delta g(x)
 -\sum_{y\in V_{M+1}}u(p(y))(g(p(y))-g(y)).
\end{align*}
Sorting the boundary terms according to $p(y)\in V_M$ gives the claimed identity.
\end{proof}

\begin{proof}[Proof of Lemma \ref{L:green}]
Recall that $G_y(x)=c_d(d-1)^{-d(x,y)}$, where
$c_d=\frac{d-1}{d(d-2)}$. In particular, $G_y>0$ on $V$, and
$G_y(x)\to0$ as $d(x_0,x)\to\infty$, since
$d(x,y)\ge d(x_0,x)-d(x_0,y)$.

If $x\ne y$ and $j=d(x,y)$, then 
\[
 \Delta G_y(x)
 =c_d(d-1)^{-j}\big(d-(d-1)-1\big)=0.
\]
At $y$, we have
\[
 \Delta G_y(y)=dc_d\left(1-\frac1{d-1}\right)=1.
\]
Consequently, $\Delta G_y=\mathbf1_{\{y\}}$. To compute the energy, take $y$ as the root. For each $j\ge 0$, there are $d(d-1)^j$ edges joining $V_j^y$ and $V_{j+1}^y$, and 
\begin{align*}
 \|G_y\|^2
 &=dc_d^2\frac{(d-2)^2}{(d-1)^2}
 \sum_{j=0}^{\infty}(d-1)^{-j}=dc_d^2\frac{d-2}{d-1}=c_d.
\end{align*}
In particular, $G_y\in H$.
\end{proof}

\begin{proof}[Proof of Lemma \ref{L:point}]
Fix $y\in V$ and let $M>d(x_0,y)$. Applying Lemma \ref{L:sbp}
with $g=G_y$, and using $\Delta G_y=\mathbf1_{\{y\}}$, we obtain
\begin{equation}\label{sbpball}
\begin{aligned}
 \sum_{(x,w)\in E_M}&(u(x)-u(w))(G_y(x)-G_y(w))
 =u(y)-R_M,\\
 \text{ where } R_M&=\sum_{w\in V_{M+1}}u(p(w))
 \big(G_y(p(w))-G_y(w)\big).
\end{aligned}
\end{equation}
Given $w\in V_{M+1}$, the geodesic joining $w$ and $y$ passes
through $p(w)$. Thus $d(w,y)=d(p(w),y)+1$ and
\[
 G_y(w)=\frac{G_y(p(w))}{d-1}<G_y(p(w)).
\]
Moreover, by \eqref{eq:outward-flux} applied to $G_y$ with center $x_0$,
\[
 \sum_{w\in V_{M+1}}\big(G_y(p(w))-G_y(w)\big)
 =\sum_{x\in B_M}\Delta G_y(x)=1.
\]
It follows that
\[
 |R_M|\le\max_{x\in V_M}|u(x)|\longrightarrow0
 \qquad\text{as }M\to\infty.
\]
Since $\|u\|,\|G_y\|<\infty$, the series defining
$\langle u,G_y\rangle$ converges absolutely by Cauchy-Schwarz. Letting $M\to\infty$ in \eqref{sbpball} therefore gives
\eqref{reproducing}. Finally, by Lemma \ref{L:green},
\[
 |u(y)|=|\langle u,G_y\rangle|
 \le\|u\|\,\|G_y\|=\sqrt{c_d}\,\|u\|,
\]
which proves \eqref{pointbound}.
\end{proof}

\begin{proof}[Proof of Proposition \ref{P:hilbert}]
The space $H$ is a vector space, and $\langle\cdot,\cdot\rangle$ is a
symmetric, nonnegative bilinear form on $H$. If $\|u\|=0$, then $u$
is constant on $V$ by connectedness, and hence $u\equiv0$ since $u$
vanishes at infinity. Thus $\langle\cdot,\cdot\rangle$ is an inner
product on $H$. Moreover, by \eqref{pointbound},
\begin{equation}\label{uniform}
 \sup_{x\in V}|u(x)-v(x)|\le\sqrt{c_d}\,\|u-v\|,
 \qquad u,v\in H.
\end{equation}
In particular, convergence in $H$ implies uniform convergence on $V$.

To prove completeness, let $(u_n)_{n\ge1}$ be a Cauchy sequence in $H$.
By \eqref{uniform}, it converges uniformly on $V$ to a function
$u:V\to\R$. Since each $u_n$ vanishes at infinity, so does $u$.
By Fatou's lemma applied to the series over $E$,
\begin{align*}
 \|u\|^2
 &=\sum_{(x,y)\in E}(u(x)-u(y))^2\\
 &\le\liminf_{n\to\infty}\|u_n\|^2<\infty.
\end{align*}
Hence $u\in H$. Applying Fatou's lemma once more, for each $n\ge1$,
we obtain
\[
 \|u_n-u\|^2\le\liminf_{m\to\infty}\|u_n-u_m\|^2.
\]
Since $(u_n)_{n\ge1}$ is Cauchy in $H$, the right-hand side tends
to zero as $n\to\infty$, so $u_n\to u$ in $H$.
\end{proof}

\begin{proof}[Proof of Lemma \ref{L:density}]
Since $f$ vanishes at infinity, 
$\{x\in V:|f(x)|>1/N\}$ is finite for every $N\ge1$. Consequently,
$f_N\in C_0(V)$. The sign, size and monotonicity properties follow
directly from the definition of $\tau_N$.

Let $g_N=f-f_N$. Then for $x\in V$,
\[
 g_N(x)=\operatorname{sign}(f(x))\min\{|f(x)|,1/N\}.
\]
Since $t\mapsto\text{sign}(t)\min\{|t|,1/N\}$ is
$1$-Lipschitz, for every $(x,y)\in E$, $|g_N(x)-g_N(y)|^2\le |f(x)-f(y)|^2.$
Moreover, $|g_N(x)|\le1/N$ for every $x\in V$. Since $f\in H$,
the dominated convergence theorem gives
\[
 \lim_{N\to\infty}\|f-f_N\|^2
 =\lim_{N\to\infty}\sum_{(x,y)\in E}|g_N(x)-g_N(y)|^2=0.
\]
This also proves the density of $C_0(V)$ in $H$.
\end{proof}

To prove the Hardy inequality, we write the energy as the sum of a
multiple of the squared $\ell^2$ norm and two nonnegative terms.
The constant is shown to be optimal by considering radial functions
supported on balls of increasing radius.

\begin{proof}[Proof of Proposition \ref{P:hardy}] Given
$a,b\in\R$ and calling $\gamma=\sqrt{d-1}$, we have
\[
 (a-b)^2=(1-\gamma)a^2+(1-\gamma^{-1})b^2
 +\left(\sqrt{\gamma}\,a-\frac{b}{\sqrt{\gamma}}\right)^2.
\]
Given $u\in C_0(V)$, apply the above equation with $a=u(x)$ and $b=u(p(x))$ and sum over
$x\in V\setminus\{x_0\}$. This leads to
\begin{align*}
 2E(u)
 &=(1-\gamma)\sum_{x\in V\setminus\{x_0\}}u(x)^2
 +(1-\gamma^{-1})\sum_{x\in V\setminus\{x_0\}}u(p(x))^2\quad+\sum_{x\in V\setminus\{x_0\}}
 \left(\sqrt{\gamma}\,u(x)-\frac{u(p(x))}{\sqrt{\gamma}}\right)^2.
\end{align*}
Moreover,
\[
 \sum_{x\in V\setminus\{x_0\}}u(p(x))^2
 =d\,u(x_0)^2+(d-1)\sum_{x\in V\setminus\{x_0\}}u(x)^2.
\]
Using $\gamma^2=d-1$ and $\lambda_d=d-2\gamma$, we obtain
\begin{align*}
 2E(u)
 &=\lambda_d\sum_{x\in V}u(x)^2
 +\frac{d-2}{\sqrt{d-1}}u(x_0)^2\quad+\sum_{x\in V\setminus\{x_0\}}
 \left(\sqrt{\gamma}\,u(x)-\frac{u(p(x))}{\sqrt{\gamma}}\right)^2.
\end{align*}
In particular, $2E(u)\ge\lambda_d\sum_{x\in V}u(x)^2$. For $u\in H$, let $u_N=\tau_N\circ u$. By Lemma \ref{L:density},
$u_N\in C_0(V)$ and $u_N\to u$ in $H$ and pointwise on $V$.
We have
\[
 \lambda_d\sum_{x\in V}u(x)^2
 \le\liminf_{N\to\infty}\lambda_d\sum_{x\in V}u_N(x)^2
 \le\lim_{N\to\infty}\|u_N\|^2=2E(u).
\]

To see that the constant is optimal, for each $R\ge1$ let $u_R(x)=(d-1)^{-d(x_0,x)/2}\mathbf1_{B_R}(x)$ for $x\in V.$
Using the cardinalities of the spheres, we obtain
\[
 \sum_{x\in V}u_R(x)^2
 =1+\sum_{j=1}^R d(d-1)^{j-1}(d-1)^{-j}
 =1+\frac{dR}{d-1}.
\]
For the energy, we separate the edges in $E_R$ from those joining
$V_R$ and $V_{R+1}$. This gives
\begin{align*}
 2E(u_R)
 &=\sum_{j=0}^{R-1}d(d-1)^j(d-1)^{-j}
 \left(1-\frac1{\sqrt{d-1}}\right)^2
 +d(d-1)^R(d-1)^{-R}\\
 &=dR\left(1-\frac1{\sqrt{d-1}}\right)^2+d.
\end{align*}
Consequently,
\[
 \lim_{R\to\infty}\frac{2E(u_R)}{\sum_{x\in V}u_R(x)^2}
 =\big(\sqrt{d-1}-1\big)^2=\lambda_d,
\]
which proves optimality.
\end{proof}

We next prove a type of ``summation by parts'' result for finitely supported
test functions, which is used in the proof of the variational characterization of the minimizer.

\begin{lemma}\label{L:pairing}
Let $u:V\to\R$ with $\|u\|<\infty$ and let $f\in C_0(V)$. Then
$\langle u,f\rangle=\sum_{x\in V}f(x)\Delta u(x).$
\end{lemma}

\begin{proof}
Choose $M\ge1$ such that $\text{supp}f\subseteq B_{M-1}$. Notice that $\{e=(x,y)\in E \ : \ \text{supp f}\cap\{x,y\}\neq \emptyset\}\subset  E_M$. Applying Lemma \ref{L:sbp} to $f$ and $u$, and using
$f|_{V_M}=0$, we obtain
\begin{align*}
 \langle u,f\rangle
 &=\sum_{(x,y)\in E_M}(f(x)-f(y))(u(x)-u(y))=\sum_{x\in B_M}f(x)\Delta u(x)
 =\sum_{x\in V}f(x)\Delta u(x).
\end{align*}
\end{proof}

\begin{proof}[Proof of Theorem \ref{T:posedness}]
By Proposition \ref{P:hilbert}, $H$ is a Hilbert space. We have
$\mathcal K\neq\emptyset$, since $\phi\in\mathcal K$, and is convex.
It is also closed in $H$, since convergence in $H$ implies pointwise
convergence on $V$. As $E(v)=\frac12\|v\|^2$, the projection theorem
(see, for example, \cite[Section 5.1]{Bre11}) gives a unique minimizer
of $E$ over $\mathcal K$.

Let $u$ be this minimizer and $\Lambda=\{x\in V:u(x)=\phi(x)\}$.
Fix $x\in V$ and, for $\varepsilon\in\R$, set
$u^\varepsilon=u+\varepsilon\mathbf1_{\{x\}}$. We have
\begin{equation}\label{firstvariation}
\begin{aligned}
 E(u^\varepsilon)-E(u)
 &=\frac12\sum_{y\sim x}
 \big((u(x)+\varepsilon-u(y))^2-(u(x)-u(y))^2\big)=\varepsilon\Delta u(x)+\frac d2\varepsilon^2.
\end{aligned}
\end{equation}
If $x\in V\setminus\Lambda$, then $u^\varepsilon\in\mathcal K$ for
all $|\varepsilon|$ sufficiently small. If $x\in\Lambda$, then
$u^\varepsilon\in\mathcal K$ for every $\varepsilon\ge0$.
The minimality of $u$ and \eqref{firstvariation} therefore imply
$\Delta u(x)=0$ in the former case and $\Delta u(x)\ge0$ in the latter.
This proves \eqref{EL}.

Conversely, let $u\in\mathcal K$ satisfy \eqref{EL} and let
$v\in\mathcal K$. Write $f=v-u\in H$, so that
$f(x)=v(x)-\phi(x)\ge0$ for $x\in\Lambda$. Given $N\ge1$,
let $f_N=\tau_N\circ f$. By Lemma \ref{L:density},
$f_N\in C_0(V)$, $f_N\ge0$ on $\Lambda$, and $f_N\to f$ in $H$.
Hence Lemma \ref{L:pairing} and \eqref{EL} give
\[
 \langle u,f_N\rangle=\sum_{x\in V}f_N(x)\Delta u(x)
 =\sum_{x\in\Lambda}f_N(x)\Delta u(x)\ge0.
\]
Letting $N\to\infty$, we obtain $\langle u,f\rangle\ge0$.
Consequently,
\[
 E(v)-E(u)=\langle u,f\rangle+\frac12\|f\|^2\ge0.
\]
Since $v\in\mathcal K$ was arbitrary, $u$ is the minimizer.
\end{proof}

\section*{Acknowledgments}
This material is based upon work supported by the National Science Foundation under award DMS-2348739. M.S.V.G. was also partially supported by a Karen EDGE fellowship.

\vspace{1cm}
{\small \noindent{\bf AI disclosure.} The mathematical ideas, statements, and proofs were developed entirely by the author. Claude Opus 5.5 was used to find the root $\theta_d$ of $q_d$ in the proof of Lemma \ref{L:weissfirststep}, to bound the terms $A_{k,\theta}$ in the proof of Proposition \ref{P:universalweiss}, and to draw the figures in this paper.}

\printbibliography

\end{document}